\documentclass[a4paper,reqno,12pt]{amsart}
\usepackage[english]{babel}
\usepackage[T1]{fontenc}
\usepackage[utf8]{inputenc}
\usepackage{lmodern}
\usepackage{mathptmx,amsmath,amssymb,mathtools}
\usepackage{fullpage,microtype,needspace}
\usepackage[unicode,hidelinks,bookmarksnumbered=true]{hyperref}
\hypersetup{pdftitle={Monge-Ampere measures on analytic sets},
            pdfauthor={Thai Duong Do and Hoang Hiep Pham},
            pdfsubject={Pluripotential theory}}
\allowdisplaybreaks[1]
\newtheorem{theorem}{Theorem}[section]
\newtheorem{corollary}[theorem]{Corollary}
\newtheorem{lemma}[theorem]{Lemma}
\newtheorem{proposition}[theorem]{Proposition}
\theoremstyle{definition}
\newtheorem{definition}[theorem]{Definition}
\newtheorem{example}[theorem]{Example}
\theoremstyle{remark}
\newtheorem{remark}[theorem]{Remark}
\numberwithin{equation}{section}

\newcommand{\E}{\mathcal E}
\newcommand{\F}{\mathcal F}
\newcommand{\PSH}{\operatorname{PSH}}
\newcommand{\MA}{\operatorname{MA}}
\newcommand{\BTcap}{\operatorname{Cap}}
\newcommand{\supp}{\operatorname{supp}}
\newcommand{\ddc}{dd^c}
\newcommand{\dd}{\,d}
\newcommand{\eps}{\varepsilon}
\newcommand{\ind}{\mathbf{1}}

\newcommand{\D}{\Delta}
\newcommand{\R}{\mathcal R}
\newcommand{\id}{\operatorname{id}}
\newcommand{\A}{\mathcal U}
\newcommand{\Fp}{\mathcal F^{\mathrm p}}
\newcommand{\mapol}{\MA_p}
\newcommand{\mareg}{\MA_0}
\newcommand{\ddmu}{\,d\mu}
\newcommand{\C}{\mathbb C}
\newcommand{\diam}{\operatorname{diam}}
\newcommand{\dist}{\operatorname{dist}}

\makeatletter
\renewcommand{\l@section}{\@tocline{1}{.55\baselineskip}{1pc}{}{\bfseries}}
\renewcommand{\l@subsection}{\@tocline{2}{.1\baselineskip}{2.75pc}{3pc}{}}
\AddToHook{cmd/@settitle/before}{\topskip=20pt\relax}
\renewcommand{\subsection}{\@startsection{subsection}{2}%
  \z@{.95\linespacing\@plus.3\linespacing}{.4\linespacing}%
  {\normalfont\mdseries\itshape}}
\renewcommand{\@setauthors}{%
  \begingroup
  \author@andify\authors
  \centering
  \vspace{4pt}
  {\normalsize\bfseries\authors\par}
  \endgroup
}
\makeatother

\begin{document}
\title[Monge--Amp\`ere measures on analytic sets]{Monge--Amp\`ere measures on analytic sets}
\author[Thai Duong Do]{Thai Duong Do\textsuperscript{1,2}}
\author[Hoang Hiep Pham]{Hoang Hiep Pham\textsuperscript{1}}
\date{December 14, 2026}
\begin{abstract}
We study the complex Monge--Amp\`ere equation $(dd^c u)^n=\mu$
on a bounded hyperconvex domain $\Omega\subset\mathbb C^n$, $n\ge2$.
For a finite positive measure $\mu$ supported on a proper analytic
subset $E$ of $\Omega$, we give a necessary and sufficient condition
for solvability in Cegrell's class $\mathcal F(\Omega)$.
The equation is solvable for every such measure if and only if
$\dim E\le n-2$. For every $u\in\mathcal E(\Omega)$, the restriction of
$(dd^c u)^n$ to a smooth complex hypersurface is carried by a set
pluripolar in that hypersurface. On the unit polydisc $\Delta^n$,
this gives $\delta_0\otimes dV_{2n-2}\perp(dd^c u)^n$ for every
$u\in\mathcal E(\Delta^n)$. The equation with right-hand side
$\delta_0^{\otimes m}\otimes dV_{2(n-m)}$, $1\le m<n$, has a solution
in $\mathcal F(\Delta^n)$ if and only if $m\ge2$.
We also give criteria in terms of relative capacity, analytic discs
and, for plane curves, logarithmic potentials.
\end{abstract}
\maketitle
\setcounter{tocdepth}{2}
\begingroup
\setlength{\parskip}{0pt}
\tableofcontents
\endgroup
\clearpage

\section{Introduction}\label{sec:intro}

Let $\Omega$ be a bounded hyperconvex domain in $\mathbb C^n$, $n\geq 2$,
and let $\mu$ be a finite positive Borel measure on $\Omega$. We study the
complex Monge--Amp\`{e}re equation
\begin{equation}\label{eq:MA}
    (dd^c u)^n=\mu.
\end{equation}

The study of the complex Monge--Amp\`{e}re equation by pluripotential
methods was initiated by Bedford and Taylor \cite{BT76}. They proved that
on a smoothly bounded strictly pseudoconvex domain $D\subset\mathbb C^n$,
the Dirichlet problem
\[
  \begin{cases}
    (dd^c u)^n=f\,dV_{2n},\\
    u|_{\partial D}=\varphi
  \end{cases}
\]
admits a unique solution $u\in\operatorname{PSH}(D)\cap C(\overline D)$ for
every nonnegative function $f\in C(\overline D)$ and every $\varphi\in
C(\partial D)$. In \cite{BT82}, they developed the theory of the complex
Monge--Amp\`{e}re operator for locally bounded plurisubharmonic functions.

In the compact K\"{a}hler setting, Yau \cite{Ya78}, in his solution of the
Calabi conjecture, proved that on a compact K\"{a}hler manifold
$(X,\omega)$ of dimension $n$, the equation
\[
    (\omega+dd^c u)^n=f\omega^n
\]
admits a smooth solution $u$ with $\omega+dd^c u>0$ for every smooth
positive function $f$ satisfying
\[
    \int_X f\omega^n=\int_X\omega^n.
\]

Since the Monge--Amp\`{e}re measure of a locally bounded plurisubharmonic
function vanishes on pluripolar sets, the study of the complex
Monge--Amp\`{e}re equation for measures charging pluripolar sets requires
an extension of the operator to unbounded plurisubharmonic functions. In
\cite{De87}, Demailly proved that the complex Monge--Amp\`{e}re operator is
well defined for plurisubharmonic functions that are locally bounded
outside a compact subset of the domain and is continuous under decreasing
approximation within this class. He subsequently developed applications of
Monge--Amp\`{e}re operators to Lelong numbers and intersection theory
\cite{De93}.

In \cite{Ko98}, Ko{\l}odziej established a fundamental existence theorem
for the complex Monge--Amp\`{e}re equation with densities in $L^p$, $p>1$.
In particular, on a bounded strictly pseudoconvex domain $D\subset\mathbb
C^n$, the Dirichlet problem
\[
  \begin{cases}
    (dd^c u)^n=f\,dV_{2n},\\
    u|_{\partial D}=0
  \end{cases}
\]
admits a bounded plurisubharmonic solution for every nonnegative function
$f\in L^p(D)$, $p>1$.

In \cite{Ce98,Ce04}, Cegrell introduced the classes $\mathcal E_p(\Omega)$,
$\mathcal F(\Omega)$ and $\mathcal E(\Omega)$ and defined the complex
Monge--Amp\`{e}re operator on these classes. The class $\mathcal E(\Omega)$
is local and is the largest class of nonpositive plurisubharmonic functions
on which the complex Monge--Amp\`{e}re operator is well defined and
continuous under decreasing approximation (see B{\l}ocki \cite{Bl06}).
Cegrell \cite{Ce04} proved that for every finite positive measure $\mu$
vanishing on pluripolar sets, there exists a unique function $u\in\mathcal
F(\Omega)$ such that
\[
    (dd^c u)^n=\mu.
\]

In \cite{ACCH09}, \AA hag, Cegrell, Czy\.{z} and the second author proved that
\eqref{eq:MA} admits a solution in $\mathcal E(\Omega)$ whenever there
exists $v\in\mathcal E(\Omega)$ such that
\[
    \mu\leq(dd^c v)^n.
\]

Combining this result with Cegrell's existence and decomposition theorems,
we see that the problem of solvability of \eqref{eq:MA} in $\mathcal
E(\Omega)$ reduces to the case where $\mu$ is carried by a pluripolar set.

In this paper, we consider the case where $\mu$ is supported on a proper
analytic subset $E$ of $\Omega$. We give a necessary and sufficient
condition for \eqref{eq:MA} to admit a solution in $\mathcal F(\Omega)$. In
particular, we prove that \eqref{eq:MA} admits a solution in $\mathcal
F(\Omega)$ for every finite positive measure supported on $E$ if and only
if
\[
    \dim_{\mathbb C}E\leq n-2.
\]

We also prove that for every $u\in\mathcal E(\Omega)$, the restriction of
$(dd^c u)^n$ to a smooth complex hypersurface $H$ of $\Omega$ is carried by
a set that is pluripolar in $H$. As a consequence, on the unit polydisc
$\Delta^n$, we obtain
\[
    \delta_0\otimes dV_{2n-2}\perp(dd^c u)^n
\]
for every $u\in\mathcal E(\Delta^n)$. This answers in the negative a
question of \AA hag, Czy\.{z}, Lu and Rashkovskii~\cite{ACLR25}.

More generally, we prove that the equation
\[
    (dd^c u)^n=\delta_0^{\otimes m}\otimes dV_{2(n-m)},\qquad 1\leq m<n,
\]
admits a solution in $\mathcal F(\Delta^n)$ if and only if $m\geq 2$. We
also give criteria for solvability in terms of relative capacity, analytic
discs and, for plane curves, logarithmic potentials.

\subsection{Solution sets and the mass defect}\label{sec:introsplit}
We first ask how much mass must be removed from $\mu$ to obtain
a measure of the form $(\ddc u)^n$ with $u\in\F(\Omega)$.

We write $\PSH(\Omega)$ for the plurisubharmonic functions
$u\not\equiv-\infty$ on $\Omega$ and $\PSH^-(\Omega)$ for those
with $u\le0$. Hyperconvexity means that $\Omega$ admits a continuous
negative plurisubharmonic exhaustion $\rho$ with
$\{\rho<-a\}\Subset\Omega$ for every $a>0$. A pluripolar set is
locally contained in $\{v=-\infty\}$ for some plurisubharmonic
$v\not\equiv-\infty$. In one variable we say \emph{polar}.

We denote the unit disc by $\D$, the Euclidean norm by $|z|$ and
the maximum norm by $\|z\|_\infty=\max_j|z_j|$. We write $dV_l$
for Lebesgue measure on $\mathbb R^l$ or its restriction to a Borel set,
and $\delta_{z_0}$ for unit mass at $z_0\in\C^m$. To indicate the
dimension we write $\delta_{z_0}^{(m)}$, so $\delta_0^{(m)}=\delta_0^{\otimes m}$.

We set $d=\partial+\bar\partial$ and
$d^c=\frac{\mathrm i}{2\pi}(\bar\partial-\partial)$. Then
$\ddc=\frac{\mathrm i}{\pi}\partial\bar\partial$
and $(\ddc\log|z|)^n=\delta_0^{(n)}$ in $\C^n$.

We write $\MA(u)=(\ddc u)^n$ for $u\in\E(\Omega)$ or locally
bounded plurisubharmonic $u$, with $n$ the complex dimension.
Unless otherwise stated, measures are finite positive Borel
measures. The Radon measure $\MA(u)$ may have infinite mass.
A Borel set $A\subset X$ \emph{carries} a measure $\mu$ on $X$
if $\mu(A^c)=0$, where $A^c=X\setminus A$. We denote by $\ind_A\mu$
the extension of $\mu|_A$ by zero to $X$ and call it the
\emph{Borel restriction} of $\mu$ to $A$.
Supports and closures are relative to the space in question.

\Needspace{9\baselineskip}
\begin{definition}\label{def:defect}
Let $\mathcal K\subseteq\E(\Omega)$ and let $\mu$ be a positive
Radon measure on $\Omega$. We set
$$
 \mathcal K(\mu)=\{u\in\mathcal K:\MA(u)=\mu\}.
$$
We say that $\mu$ is \emph{solvable in $\mathcal K$} if
$\mathcal K(\mu)\ne\varnothing$.
If $\mu(\Omega)<\infty$, we set
\begin{equation}\label{eq:missing}
 \begin{aligned}
 \|\mu\|_{\mathcal K}
   &=\sup\left\{\int_\Omega(\ddc u)^n:u\in\mathcal K,\ \MA(u)\le\mu\right\},\\
 r_{\mathcal K}(\mu)
   &=\mu(\Omega)-\|\mu\|_{\mathcal K} .
 \end{aligned}
\end{equation}
If the family in~\eqref{eq:missing} is empty, we take its
supremum to be zero. We call $r_{\mathcal K}(\mu)$ the
\emph{mass defect of $\mu$ in $\mathcal K$}.
\end{definition}

When the domain is clear, we abbreviate $\E(\Omega)$ and $\F(\Omega)$
to $\E$ and $\F$, with corresponding solution sets $\E(\mu)$ and $\F(\mu)$.

For finite $\mu$, a minorant of full mass equals $\mu$. Thus
$\mathcal K(\mu)\ne\varnothing$ precisely when $r_{\mathcal K}(\mu)=0$
and the supremum in~\eqref{eq:missing} is attained.
For $\mu=\MA(u)\ne0$ with $u\in\F$ and $\mathcal K=\{tu:0<t<1\}$,
the defect is zero but the supremum is never attained.

We call $\mu$ \emph{solvable} if $\E(\mu)\ne\varnothing$.
For finite $\mu$ this is equivalent to $\F(\mu)\ne\varnothing$
by Hai and Hong \cite[Corollary~4.2]{HH} with $g=0$.
A \emph{solvable minorant} of $\mu$ is a solvable measure $\sigma\le\mu$.

\Needspace{15\baselineskip}
\begin{theorem}\label{thm:split}
Every finite positive measure $\mu$ on $\Omega$ admits a unique
decomposition $\mu=\mu_1+\mu_2$ into positive measures such that
$$
 \F(\mu_1)\ne\varnothing,\qquad
 \mu_2\perp\MA(u)\quad\text{for every }u\in\E(\Omega).
$$
The measure $\mu_1$ is the largest solvable minorant of $\mu$.
For every Borel set $B\subset\Omega$ we have
$(\ind_B\mu)_j=\ind_B\mu_j$ for $j=1,2$ and
\begin{equation}\label{eq:locald}
 \begin{aligned}
  \|\ind_B\mu\|_{\F}&=\mu_1(B)
       =\max\{\mu(A):A\subset B\text{ Borel},\ \F(\ind_A\mu)\ne\varnothing\},\\
  r_{\F}(\ind_B\mu)&=\mu_2(B).
 \end{aligned}
\end{equation}
\end{theorem}

We call $\mu_1$ the \emph{solvable part} of $\mu$ and $\mu_2$ its
\emph{Monge--Amp\`ere defect measure}.
The $\MA(u)$-null set carrying $\mu_2$ may depend on $u$.

By maximality, every $\MA(u)\le\mu$ with $u\in\mathcal K\subseteq\E$
is bounded by $\mu_1$. Hence
$$
 \|\mu\|_{\mathcal K}=\|\mu_1\|_{\mathcal K},\qquad
 r_{\mathcal K}(\mu)=\mu_2(\Omega)+r_{\mathcal K}(\mu_1).
$$
If $\F\subseteq\mathcal K\subseteq\E$, then $\mathcal K(\mu_1)\ne\varnothing$, so
$$
 \|\mu\|_{\mathcal K}=\mu_1(\Omega),\qquad
 r_{\mathcal K}(\mu)=\mu_2(\Omega),\qquad
 \mathcal K(\mu)\ne\varnothing\ \Longleftrightarrow\ \mu_2=0 .
$$

We call $\supp_\Omega\mu_2$ the \emph{obstruction set} of $\mu$.
Since $r_\F(\ind_B\mu)=\mu_2(B)$ by~\eqref{eq:locald},
\begin{equation}\label{smu:s}
 \supp_\Omega\mu_2
   =\{z\in\Omega:r_{\F}(\ind_V\mu)>0
                \text{ for every open } V\subset\Omega\text{ containing }z\}.
\end{equation}
Equivalently, for every open $V\subset\Omega$,
\begin{equation}\label{smu:local}
 V\cap\supp_\Omega\mu_2=\varnothing
    \quad\Longleftrightarrow\quad\F(\ind_V\mu)\ne\varnothing .
\end{equation}

Write $\mu=\mu_0+\mu_p$ as in Cegrell's decomposition
(Lemma~\ref{lem:decomposition}), where $\mu_0$ vanishes on pluripolar
sets and $\mu_p$ is carried by one. For $\MA(u)$ we denote these
parts by $\mareg(u)$ and $\mapol(u)$ (see~\eqref{eq:polar}) and set
$$
 \Fp(\Omega)=\{u\in\F(\Omega):\MA(u)=\mapol(u)\}.
$$

For finite $\mu$, we have $\mu_0\le\mu_1$ by \cite[Lemma~5.14]{Ce04}
and Theorem~\ref{thm:split}. Restricting to a pluripolar set carrying
$\mu_p$ gives the decomposition into mutually singular measures
$$
   (\mu_p)_1=(\mu_1)_p,\qquad (\mu_p)_2=\mu_2,\qquad
   \mu=\underbrace{\mu_0+(\mu_1)_p}_{\mu_1}+\mu_2 .
$$

\subsection{Measures on analytic sets}\label{sec:mainresults}
For $E=\{0\}\times\D^{n-1}$ in $\D^n$, the conclusion below was
proved in \cite[Theorem~5.1]{ACH} for $u$ invariant under rotations
of $z_1$. Pluripolarity in $E$ is understood in local holomorphic
coordinates on $E$.

\begin{theorem}\label{thm:hypersurface}
Let $\Omega\subset\C^n$ be a bounded hyperconvex domain, $n\ge2$,
and let $E$ be a complex submanifold of $\Omega$ of dimension $n-1$.
For every $u\in\E(\Omega)$ there exists a Borel set $P\subset E$,
pluripolar in $E$, such that
$$
                         (\ddc u)^n(E\setminus P)=0 .
$$
\end{theorem}

Here $E$ need not be closed in $\Omega$. The set $P$ cannot in general
be chosen independently of $u$, since every point mass on $E$ is
solvable by Theorem~\ref{thm:two}.

Let $E$ be a proper analytic subset of $\Omega$ supporting $\mu$.
We give $E$ its reduced structure and write $\dim E$ for its complex
dimension, with $\dim\varnothing=-\infty$. Let $E_{\mathrm{Reg}}$
and $E_{\mathrm{Sing}}$ denote its regular and singular parts. Set
$$
 E^{(1)}=\{z\in E_{\mathrm{Reg}}:\dim_z E=n-1\},\qquad
 \gamma=\ind_{E\setminus E^{(1)}}\mu .
$$
If $E$ has pure dimension $n-1$, then $\gamma=\ind_{E_{\mathrm{Sing}}}\mu$.

On $E^{(1)}$, Cegrell's decomposition theorem in local coordinates
(see \cite[Theorem~6.2]{Ce04} and Proposition~\ref{prop:intrinsic})
gives the unique \emph{intrinsic decomposition}
\begin{equation}\label{eq:intrinsic}
                  \mu|_{E^{(1)}}=\alpha+\beta ,
\end{equation}
where $\alpha$ vanishes on Borel pluripolar subsets of $E^{(1)}$ and
$\beta$ is carried by a Borel pluripolar subset of $E^{(1)}$.
Since $E$ is pluripolar in $\Omega$, we have $\mu_0=0$ even if
$\alpha\ne0$. Extending $\alpha$ and $\beta$ by zero to $\Omega$
gives the mutually singular decomposition $\mu=\alpha+\beta+\gamma$.

The condition on $\alpha$ is equivalent to absolute continuity with
respect to Bedford--Taylor capacity in each chart of $E^{(1)}$.
For an open set $D\subset\C^k$ and a Borel set $B\subset D$, recall that
$$
 \BTcap(B,D)=\sup_{\substack{u\in\PSH(D)\\-1\le u\le0}}\int_B(\ddc u)^k .
$$

We denote the image of $\mu$ under a Borel map $f$ by $f_*\mu$.
It suffices that $f$ be defined on a set carrying $\mu$.
Choose a countable cover of $E^{(1)}$ by open sets $\Omega_j\Subset\Omega$
with biholomorphisms $\Phi_j:\Omega_j\to\D^n$ taking $E\cap\Omega_j$
onto $\{0\}\times\D^{n-1}$. Define $\sigma^{(j)}$ on $\D^{n-1}$ by
\begin{equation}\label{eq:charts}
         (\Phi_j)_*(\beta|_{\Omega_j})=\delta_0\otimes\sigma^{(j)} .
\end{equation}

\Needspace{11\baselineskip}
The following theorem answers a question of \AA hag, Cegrell and
the second author \cite[Problem in Section~1]{ACH} for smooth subvarieties
and also covers singular analytic sets.
\begin{theorem}\label{thm:analytic}
Let $\Omega\subset\C^n$ be a bounded hyperconvex domain, $n\ge2$.
Let $\mu$ be a finite positive measure supported on a proper
analytic subset $E$ of $\Omega$. Write $\mu=\alpha+\beta+\gamma$
as above.
\begin{enumerate}
\item[\textup{(i)}] There exists $u\in\F(\Omega)$ with $(\ddc u)^n=\gamma$.
Here $\gamma=\mu$ if $\dim E\le n-2$.
\item[\textup{(ii)}] For every $v\in\E(\Omega)$ we have
$\alpha\perp(\ddc v)^n$. Consequently,
\begin{equation}\label{eq:reduction}
 \F(\mu)\ne\varnothing
 \quad\Longleftrightarrow\quad
 \alpha=0\quad\text{and}\quad\F(\beta)\ne\varnothing.
\end{equation}
\item[\textup{(iii)}] The measure $\beta$ is solvable if and only if
each nonzero $\sigma^{(j)}$ in~\eqref{eq:charts} satisfies the
capacity condition~\eqref{eq:fibertest} on $\D^n$ with $m=1$
and $z_0=0$ (see Section~\ref{sec:introcap}).
For $n=2$ every such $\beta$ is solvable.
\end{enumerate}
\end{theorem}

Write $\beta=\beta_1+\beta_2$ as in Theorem~\ref{thm:split} on
$\Omega$. The proof of Theorem~\ref{thm:analytic} gives
\begin{equation}\label{eq:analytic}
 \begin{aligned}
 \mu_1&=\gamma+\beta_1, &\mu_2&=\alpha+\beta_2,\\
 \|\mu\|_{\F}&=\gamma(\Omega)+\|\beta\|_{\F},&
 r_{\F}(\mu)&=\alpha(\Omega)+r_{\F}(\beta).
 \end{aligned}
\end{equation}
For $n=2$ we have $\mu_2=\alpha$. For $n\ge3$,
Proposition~\ref{prop:beta} compares $\beta_2$ with the intrinsic
defect of $\beta$ on $E^{(1)}$ and gives sufficient conditions for
$\beta_2=0$.

Although $\mu_2$ is carried by $E^{(1)}$, its support may still meet
$E_{\mathrm{Sing}}$. For instance, on $\D^2$ let $E=\{z_1z_2=0\}$ and
$\mu=\delta_0^{(2)}+\delta_0\otimes dV_2+dV_2\otimes\delta_0$.
By~\eqref{eq:analytic}, $\mu_1=\delta_0^{(2)}$ and $\supp\mu_2=E$,
while $\mu_2(\{0\})=0$.

For $1\le m<n$, let $\pi'$ and $\pi''$ be the coordinate projections
for $z=(z',z'')\in\C^m\times\C^{n-m}$. We identify
the fiber $z'=z_0$ with $\Omega_{z_0}=\{z'':(z_0,z'')\in\Omega\}$
and understand pluripolarity on each component. For a measure
$\sigma$ on $\Omega_{z_0}$, we denote its image under
$z''\mapsto(z_0,z'')$ by $\delta_{z_0}^{(m)}\otimes\sigma$.
For $\Omega=\D^n$, $z_0=0$ and a nonzero measure $\sigma$ vanishing
on pluripolar sets, \cite[Corollary~5.2]{ACH} rules out solutions
invariant under independent rotations of the first $m$ coordinates.

\Needspace{11\baselineskip}
\begin{corollary}\label{cor:fiber}
Let $1\le m<n$, $z_0\in\pi'(\Omega)$ and
$\mu=\delta_{z_0}^{(m)}\otimes\sigma$, where $\sigma$ is a finite positive
measure on $\Omega_{z_0}$.
\begin{enumerate}
\item[\textup{(i)}] If $m\ge2$, then $\F(\mu)\ne\varnothing$.
\item[\textup{(ii)}] If $m=1$, write $\sigma=\sigma_0+\sigma_p$ on $\Omega_{z_0}$. Then
$$
 r_{\F}(\mu)
   =\sigma_0(\Omega_{z_0})+r_{\F}(\delta_{z_0}\otimes\sigma_p).
$$
If $\sigma=\sigma_0$, then $\mu\perp\MA(u)$ for every $u\in\E(\Omega)$.
For $n=2$ we have
$\mu_1=\delta_{z_0}\otimes\sigma_p$ and $\mu_2=\delta_{z_0}\otimes\sigma_0$,
so $\mu$ is solvable if and only if $\sigma_0=0$.
\end{enumerate}
\end{corollary}

Let $B(z,r)$ denote the open ball of radius $r$ centered at $z$.
For a finite positive measure $\mu$ carried by a bounded Borel
set in $\C^k$, extend $\mu$ by zero and define
$$
 I_\mu(z)=\int_0^1\mu(B(z,r))\frac{\dd r}{r}
 ,\qquad F_\mu=\{I_\mu<\infty\}.
$$
The \emph{logarithmic integral} $I_\mu$ is lower semicontinuous
by Fatou's lemma. A local analytic curve is a one-dimensional
analytic subset of an open subdomain of $\Omega$. In the following
criterion $I_\mu$ takes account of all of $\mu$, including its mass
off the curves.
\Needspace{7\baselineskip}
\begin{proposition}\label{smu:curve}
Let $\mu$ be a finite positive measure on $\Omega$ and let
$A\subset\Omega$ be a Borel set contained in a countable union
of local analytic curves. Then
\begin{equation}\label{smu:oncurve}
 \ind_A\mu_2=
 \begin{cases}
  \ind_{A\cap F_\mu}\mu & \text{if }n=2,\\
  0 & \text{if }n\ge3 .
 \end{cases}
\end{equation}
If $n=2$ and $\ind_{\Omega\setminus A}\mu$ is solvable, then
$\mu_2=\ind_{A\cap F_\mu}\mu$. In particular, the obstruction set
is $\supp_\Omega(\ind_{A\cap F_\mu}\mu)$.
\end{proposition}

Thus a measure carried by a countable union of local analytic curves
in $\Omega\subset\C^2$ is solvable precisely when $I_\mu=\infty$ $\mu$-almost
everywhere. Corollary~\ref{smu:realize} characterizes the defect
measures supported on such a union that arise from probabilities
with prescribed compact support.

For $r>0$ and a finite positive measure $\mu$ carried by $(r\D)^k$,
$k\ge1$, we set
\begin{equation}\label{eq:logkernel}
 U_\mu(z)=\int\log\frac{4r}{\|z-w\|_\infty}\dd\mu(w),
                          \qquad z\in\overline{(r\D)^k}.
\end{equation}
Changing $r$ adds a constant on the common domain. Since the norms are
equivalent, $U_\mu$ and $I_\mu$ are infinite at the same points.
A Borel set $E\subset(r\D)^k$ has \emph{positive logarithmic capacity}
if it carries a probability measure $\mu$ of finite \emph{logarithmic energy}
$\int U_\mu\dd\mu$, and \emph{zero logarithmic capacity} otherwise.
For $\mu$ on $\Omega\subset(r\D)^n$, Proposition~\ref{prop:log}
gives $\mu_2\le\ind_{F_\mu}\mu$. Thus $\mu_2$ vanishes on all
Borel sets of zero logarithmic capacity.

\subsection{Capacity criteria and measures on fibers}\label{sec:introcap}
Since the fiber in~\eqref{eq:charts} has zero capacity in $\D^n$,
we compare the capacities of open sets approaching it with those
of their intersections with cylinders.

For an open set $D$ in Euclidean space, let $\R(D)$ consist of finite
unions of open balls $B(a,r)\Subset D$ with rational centers and radii,
including the empty union. Write $\R=\R(\Omega)$. For $B\subset\Omega$ its relative
extremal function is
$$
 h_B=\left(\sup\{u\in\PSH^-(\Omega):u\le-1\ \text{on }B\}\right)^*,
$$
where the star denotes upper semicontinuous regularization.
In particular, $h_\varnothing=0$. For $\varnothing\ne U\in\R$
the \emph{normalized relative extremal
function}
$$
             \tilde h_U=\frac{h_U}{\BTcap(U,\Omega)^{1/n}}
$$
satisfies $\int_\Omega(\ddc\tilde h_U)^n=1$ by Lemma~\ref{lem:open}.

\begin{definition}\label{def:sequence}
For nonempty $U,V\in\R$ we define the \emph{comparison coefficient}
$$
 a_{U,V}=\left(\frac{\BTcap(U,\Omega)}{\BTcap(V,\Omega)}
              \right)^{1/n}\inf_U(-h_V).
$$
Let $(D_j)_{j\ge1}$ be a sequence of open subsets of $\Omega$.
We say that $\A=(U_j)_{j\ge1}$ is an \emph{admissible sequence
of open sets for $(D_j)$} if $\varnothing\ne U_j\in\R$ for
every $j$ and
$$
 \overline U_j\subset D_j,\qquad \BTcap(U_j,\Omega)\longrightarrow0,\qquad
                  \prod_{j=1}^\infty a_{U_j,U_{j+1}}>0.
$$
For such a sequence and a Borel set $B\subset\Omega$, we define
the \emph{lower capacity ratio} $L_\A(B)$ and the tail products
$b_j$ by
$$
 L_{\A}(B)=\liminf_{j\to\infty}\frac{\BTcap(U_j\cap B,\Omega)}{\BTcap(U_j,\Omega)},
 \qquad b_j=\prod_{l\ge j}a_{U_l,U_{l+1}} .
$$
We call $u_\A=\lim_j b_j\tilde h_{U_j}$ the \emph{normalized
potential} of $\A$.
\end{definition}
We show in Section~\ref{sec:test} that $0<a_{U,V}\le1$ and hence
$b_j\uparrow1$. By~\eqref{eq:scale} and $b_j=a_{U_j,U_{j+1}}b_{j+1}$,
$b_j\tilde h_{U_j}$ decreases to $u_\A\in\Fp(\Omega)$ of unit
Monge--Amp\`ere mass.

Let $1\le m<n$ and $z_0\in\pi'(\Omega)$. For the fiber $z'=z_0$
we take
$$
 D_j=\{(z',z'')\in\Omega:\|z'-z_0\|_\infty<2^{-j}\}.
$$
Let $\sigma$ be a nonzero finite positive measure on $\Omega_{z_0}$.
We say that $\sigma$ satisfies the capacity condition on the
fiber $z'=z_0$ if there exists an admissible sequence $\A$ for $(D_j)$
such that
\begin{equation}\label{eq:fibertest}
 \sigma(V)\le\sigma(\Omega_{z_0})L_\A((\pi'')^{-1}V)
                     \qquad\big(V\in\R(\Omega_{z_0})\big).
\end{equation}
Here $(\pi'')^{-1}V=\{z\in\Omega:z''\in V\}$ and both capacities
are computed in $\Omega$. By Proposition~\ref{prop:fibertest},
this condition is equivalent to solvability for $\delta_{z_0}^{(m)}\otimes\sigma$.
In Theorem~\ref{thm:analytic}\textup{(iii)}, $\A$ may depend on the chart.

\Needspace{14\baselineskip}
\begin{theorem}\label{thm:test}
Let $\mu$ be a nonzero finite positive measure carried by a Borel
pluripolar set in $\Omega$. Let $D_j\subset\Omega$ be nonempty open sets
such that $\mu$-almost every point belongs to all but finitely many $D_j$.
The following assertions are equivalent.
\begin{enumerate}
\item[\textup{(i)}] $\E(\mu)\ne\varnothing$.
\item[\textup{(ii)}] $\F(\mu)\ne\varnothing$.
\item[\textup{(iii)}] There is an admissible sequence $\A$ for $(D_j)$
such that
\begin{equation}\label{eq:criterion}
                     \mu(V)\le \mu(\Omega)L_{\A}(V)\qquad(V\in\R).
\end{equation}
\end{enumerate}
For every sequence $\A$ satisfying \textup{(iii)} we have
\begin{equation}\label{eq:recovery}
      \mu(\Omega)^{1/n}b_j\tilde h_{U_j}
             \searrow \mu(\Omega)^{1/n}u_\A\in\F(\mu) .
\end{equation}
Every $u\in\F(\mu)$ arises in this way. For each such $\A$
and every Borel set $B\subset\Omega$ with $\mu(\partial B)=0$,
we have
\begin{equation}\label{eq:boundary}
              \lim_{j\to\infty}\frac{\BTcap(U_j\cap B,\Omega)}{\BTcap(U_j,\Omega)}
                               =\frac{\mu(B)}{\mu(\Omega)} .
\end{equation}
\end{theorem}

In~\eqref{eq:fibertest} and~\eqref{eq:criterion} it suffices to test
individual balls with rational centers and radii $2^{-k}$, $k\ge1$,
relatively compact in $\Omega_{z_0}$ and $\Omega$, respectively.
In Theorem~\ref{thm:test} one may take $D_j=\Omega$ or, if $\mu$
is carried by $E$, the $2^{-j}$-neighborhood of $E$ in $\Omega$.

For a regular, holomorphically convex compact set $K$ in a bounded
hyperconvex domain in $\C^n$, $n\ge2$, Nivoche \cite{Nivoche}
approximated the relative extremal function of $K$ by pluricomplex
Green functions with poles in $K$, locally uniformly outside $K$.
In~\eqref{eq:recovery} multiples of relative extremal functions
approximate the solution from above. Proposition~\ref{prop:equiv}
determines when two sequences give the same solution.

\Needspace{7\baselineskip}
\begin{corollary}\label{cor:minimal}
Under the hypotheses of Theorem~\ref{thm:test}, we have
\begin{equation}\label{eq:minimum}
 r_{\F}(\mu)
   =\min_{\A}\ \sup_{V\in\R}\big(\mu(V)-\mu(\Omega)L_{\A}(V)\big),
\end{equation}
where $\A$ ranges over all admissible sequences for $(D_j)$.
Such a sequence attains the minimum if and only if
$\mu(\Omega)\MA(u_\A)\ge\mu_1$.
\end{corollary}

For a formula in terms of total variation, see Corollary~\ref{cor:tv}.
Theorem~\ref{thm:radon} treats measures carried by pluripolar sets
with no assumption on the total mass.

For $u\in\Fp(\Omega)$ we use analytic discs to recover
$\{u<-2^j\}$ from $\{u<-2^{j+1}\}$.
\begin{definition}\label{def:discs}
Let $0<a<1$ and let $V\subset\Omega$ be open. We denote by
$\mathcal D_a(V)$ the set of centers $f(0)$ of continuous maps
$f:\overline\D\to\Omega$ which are holomorphic on $\D$ and satisfy
$$
     \frac1{2\pi}\int_0^{2\pi}\ind_V(f(e^{\mathrm i t}))\dd t>a .
$$
We call a sequence $\mathcal V=(V_j)_{j\ge0}$ of open subsets
of $\Omega$ an \emph{admissible disc sequence} if
$$
 \BTcap(V_0,\Omega)<\infty,\qquad V_j=\mathcal D_{1/2}(V_{j+1})\quad(j\ge0).
$$
For compact $K\Subset\Omega$, let $K_r=\{z\in\Omega:\dist(z,K)<r\}$,
where $\dist$ is Euclidean distance and $\dist(z,\varnothing)=+\infty$.
For $b>0$ the \emph{disc locus} $L_b(\mathcal V,K)$ is the union
of the open balls $B\Subset\Omega$ such that, for each $r>0$,
\begin{equation}\label{disc:fixed}
 B\subset\mathcal D_{b/2^j}(V_j\cap K_r)
       \qquad\text{for all sufficiently large }j\text{ with }2^j>b.
\end{equation}
\end{definition}
By monotonicity in $r$ and by shrinking balls, it suffices to take
$r=2^{-k}$ and balls with rational centers and radii $2^{-l}$, $k,l\ge1$.

For $u\in\Fp(\Omega)$ and a Borel set $A\subset\Omega$, let
$u_A\in\F(\Omega)$ be the unique function satisfying $u_A\ge u$
and $\MA(u_A)=\ind_A\MA(u)$ (see Lemma~\ref{lem:part}).
We reserve $u|_A$ for the ordinary restriction to $A$.

\Needspace{13\baselineskip}
\begin{theorem}\label{disc:main}
The map $u\mapsto(\{u<-2^j\})_{j\ge0}$ is a bijection from
$\Fp(\Omega)$ onto the set of admissible disc sequences.
If $\mathcal V$ corresponds to $u$, then for every compact
$K\Subset\Omega$ and $0<a<b$ we have
\begin{equation}\label{disc:mass}
 \begin{aligned}
 2^jh_{V_j}&=\max(u,-2^j),&
 a^n\BTcap(L_a(\mathcal V,K),\Omega)&=\MA(u)(K),\\
 a h_{L_a(\mathcal V,K)}&=\max(u_K,-a),&
 \mathcal D_{a/b}(L_b(\mathcal V,K))&=\{u_K<-a\}.
 \end{aligned}
\end{equation}
A finite positive measure $\mu$ is solvable if and only if
there exists a single admissible disc sequence $\mathcal V$ such that
$$
 L_1(\mathcal V,K)\ne\varnothing
 \quad\text{for every compact pluripolar }K\Subset\Omega
                  \text{ with }\mu(K)>0 .
$$
It suffices to test pluripolar Cantor sets of positive $\mu$-measure.
An equivalent condition is the existence of an admissible
$\mathcal V$ satisfying
$\mu_p(B)\le\BTcap(L_1(\mathcal V,\overline B),\Omega)$
for every ball $B\Subset\Omega$ with rational center and radius
$2^{-k}$, $k\ge1$.
\end{theorem}

In the nonemptiness test, no prescribed countable family of
nonempty compact sets $K_j$ suffices. Indeed, choose $z_j\in K_j$.
By Theorem~\ref{thm:two}, $\sum_{j\ge1}2^{-j}\delta_{z_j}$ has a
solution whose sequence passes all these tests by~\eqref{disc:mass}.
Corollary~\ref{disc:obstruction} recovers $\mu_2$ from
the capacities in~\eqref{disc:mass} on a fixed countable family.

We next compute $\mu_2$ on a dyadic grid. For each integer
$m\ge1$ we denote by $\mathcal Q_m$ the partition of $\Omega$
induced by the half-open
cubes of side $2^{-m}$ of a translated dyadic grid in $\mathbb R^{2n}$.
We choose one translation so that $\mu(\partial Q)=0$ for every
cell at every level, with boundaries taken in $\Omega$. This is
possible since each coordinate marginal has at most countably
many atoms. We set $a_+=\max\{a,0\}$.

\begin{definition}\label{def:graphcap}
We define the \emph{capacity graph} of $\mu$ for this grid as
follows. Its vertices are the triples $(m,j,V)$ with integers
$j\ge m\ge1$ and $V\in\R$ such that
\begin{equation}\label{disc:vertex}
 \sum_{Q\in\mathcal Q_m}
        \big(2^{jn} \BTcap(\overline V\cap Q,\Omega)-\mu(Q)\big)_+\le2^{-m}.
\end{equation}
There is an edge from $(m,j,V)$ to $(m+1,l,U)$ if
$l>j$ and $\overline V\subset\mathcal D_{2^{j-l}}(U)$.
We assign the mass $2^{jn}\BTcap(V,\Omega)$ to $(m,j,V)$.
\end{definition}

Theorem~\ref{disc:graph} recovers $\mu_2$ on each grid cell from
paths of maximal limiting mass. Their potentials form $\F((\mu_1)_p)$.
By Proposition~\ref{prop:pathspace}, these paths are precisely the
points of continuity of the potential map in $L^q(\Omega)$
for every $1\le q<\infty$.

To study the contribution of $\alpha$ to~\eqref{eq:analytic},
take $m=1$, write $z=(\zeta,z'')$ and put $k=n-1$. Choose $r>0$
with $\Omega\subset(r\D)^n$ and extend $\mu$ by zero to $(r\D)^n$.
For a Borel set $B\subset(r\D)^n$ let $B_\zeta=\{z'':(\zeta,z'')\in B\}$.
Disintegration with respect to $\sigma=(\pi')_*\mu$ gives a Borel
probability kernel $\kappa_\zeta$ on $(r\D)^k$, unique up to a
$\sigma$-null set, such that
$$
 \mu(B)=\int_{r\D}\kappa_\zeta(B_\zeta)\dd\sigma(\zeta).
$$
In particular, $\kappa_\zeta(\Omega_\zeta)=1$ for $\sigma$-almost
every $\zeta$. Using the decompositions of $\sigma$ and
$\kappa_\zeta$ in Lemma~\ref{lem:decomposition}, we define the
\emph{conditional defect measure for $\pi'$} by
$$
   \mathsf D_{\pi'}\mu(B)=\int_{r\D}(\kappa_\zeta)_0(B_\zeta)\dd\sigma_p(\zeta)
                                 \qquad(B\subset\Omega\text{ Borel}).
$$
Since $\sigma_p\ll\sigma$, changing the kernel on a $\sigma$-null
set does not affect this formula.

\Needspace{12\baselineskip}
\begin{theorem}\label{thm:cond}
Let $\mu$ be a finite positive measure on $\Omega$ with the disintegration above. The maps
$\zeta\mapsto(\kappa_\zeta)_0$ and $\zeta\mapsto(\kappa_\zeta)_p$ are Borel kernels.
There exists a Borel function $\varphi:(r\D)^n\to[-\infty,0]$
such that, for every $\zeta\in r\D$,
$$
 \varphi_\zeta:=\varphi(\zeta,\cdot)\in\F((r\D)^k),\qquad
 \int_{(r\D)^k}(\ddc \varphi_\zeta)^k\le1,\qquad
 (\kappa_\zeta)_p=\ind_{\{\varphi_\zeta=-\infty\}}\kappa_\zeta .
$$
For every Borel polar set $P$ carrying $\sigma_p$ we have
$$
     \mathsf D_{\pi'}\mu
        =\ind_{\{\zeta\in P,\ \varphi(\zeta,z'')>-\infty\}}\mu\le\mu_2 .
$$
Moreover, $\mathsf D_{\pi'}\mu$ is the largest measure $\nu\le\mu$
whose first marginal is carried by a polar set and which vanishes
on every Borel set $B\subset\Omega$ with all sections $B_\zeta$
pluripolar. For $0\le f\in L^1(\mu)$ we have
$\mathsf D_{\pi'}(f\mu)=f\mathsf D_{\pi'}\mu$.

If $\mu=\MA(u)$ for some $u\in\E(\Omega)$, then
$$
 \kappa_\zeta(\{z''\in\Omega_\zeta:\varphi_\zeta(z'')=-\infty\})=1
                         \quad\text{for }\sigma_p\text{-almost every }\zeta .
$$
\end{theorem}

For any $\mu$ and any fixed $z_0\in\pi'(\Omega)$, we may adjoin
$z_0$ to $P$ in Theorem~\ref{thm:cond}. Since $\mu_1\perp\mu_2$,
the restriction of $\mu_1$ to that fiber is carried by
$\{z_0\}\times(\Omega_{z_0}\cap\{\varphi_{z_0}=-\infty\})$.

Even if $\mu=\MA(u)$, the slice $u(\zeta,\cdot)$ may be identically
$-\infty$. We therefore construct $\varphi_\zeta$ from $\kappa_\zeta$
(see~\eqref{eq:series} in Lemma~\ref{aux:kernel}).

The sum $\mathsf D_{\rm lin}\mu$ over linear directions in
Corollary~\ref{cor:prod} can miss the entire defect, as on the
parabola in Example~\ref{ex:parabolic}. For an open $U\subset\Omega$
and a biholomorphism $\Phi=(F,H):U\to\D\times\D^{n-1}$, we call
$(U,F)$ a \emph{chart} and $F$ a \emph{local coordinate}. We set
$$
 \mathsf D_{U,F}\mu=(\Phi^{-1})_*\big(\mathsf D_{\pi'}(\Phi_*(\mu|_U))\big).
$$
Extended by zero to $\Omega$, this measure is independent of $H$.
The \emph{local conditional defect measure} $\mathsf D_{\rm loc}\mu$
is the least measure dominating all $\mathsf D_{U,F}\mu$.
For each $\mu$ a countable family of charts suffices
(Lemma~\ref{aux:union}), and
$\mathsf D_{\rm lin}\mu\le\mathsf D_{\rm loc}\mu\le\mu_2$.
Lemma~\ref{aux:field} gives a Borel field of \emph{conditional tangent
hyperplanes} $\mathcal H_\mu(z)$, unique $\mathsf D_{\rm loc}\mu$-almost
everywhere. Restricting $\mathsf D_{\rm loc}\mu$ to
$\{z\in U:\mathcal H_\mu(z)=\ker dF_z\}$ gives $\mathsf D_{U,F}\mu$.
If $\mu$ is carried by $E$, then $\mathsf D_{\rm loc}\mu=\alpha$
and $\mathcal H_\mu(z)=T_zE^{(1)}$ for $\alpha$-almost every $z$
(Theorem~\ref{thm:localcond}).

Let $G:\Omega\to D\subset\C^m$ be holomorphic, where $D$ is bounded
hyperconvex and $2\le m\le n$. The local conditional defect of
$G_*(\mathsf D_{\rm loc}\mu)$ is exactly the image of the part
where $dG_z$ has rank $m-1$ on $\mathcal H_\mu(z)$. This gives
the entire defect measure if $m=2$ or if the generic rank of $G$
differs from $m-1$ (Theorem~\ref{thm:tangentrank}).

\Needspace{10\baselineskip}
For a smooth subvariety $S$ of dimension $k$, \AA hag, Cegrell
and the second author \cite[Theorem~3.3]{ACH} obtained a solution
in $\E(\Omega)$ for data $(\ddc v)^k$ with $v\in\E(S)$
and $(\ddc v)^k$ carried by $\{v=-\infty\}$.
In codimension at least two, the next theorem allows arbitrary finite
positive measures. In particular, it applies to $\gamma$ in Theorem~\ref{thm:analytic}.
\begin{theorem}\label{thm:two}
Let $\Omega\subset\mathbb C^n$ be a bounded hyperconvex domain.
Every finite positive measure $\mu$ carried by a countable union of
complex submanifolds of codimension at least two in $\Omega$ is
equal to $(\ddc u)^n$ for some $u\in\F(\Omega)$.
In particular, if $2\le m<n$ and $P\subset\C^m$ is countable,
every finite positive measure carried by $\Omega\cap(P\times\C^{n-m})$
admits a solution in $\F(\Omega)$.
\end{theorem}

In Example~\ref{ex:two} we construct atomless probabilities
with the same support and the same two marginals for which
the mass defect takes every value in $[0,1]$.

To prove Theorem~\ref{thm:two}, we first consider how a holomorphic
map transports Monge--Amp\`ere measures carried by pluripolar sets.
For a holomorphic map $F:\Omega\to D$ of generic rank $n$ between
bounded hyperconvex domains in $\C^n$ and $u\in\F(\Omega)$ we set
$$
 P(F)u=\big(\sup\{v\in\PSH^-(D):v\circ F\le u\}\big)^* .
$$
When $\Omega\subset D$ and $F$ is the inclusion, $P(F)u$ is the
maximal subextension of $u$ to $D$ (see Lemma~\ref{rem:subextend}).
In general, Lemmas~\ref{lem:descent} and~\ref{aux:descentparts} give
$$
 P(F)u\in\F(D),\qquad \MA(P(F)u)\le F_*\MA(u).
$$
Moreover, $F_*\mapol(u)$ and $\mapol(P(F)u)$ have the same null
sets. Hence $F_*\mapol(u)$ is solvable by Lemma~\ref{lem:ac}.

For $k\ge1$, consider $F(\zeta,\xi,z)=(\zeta,\zeta\xi,z)$ on $\D^{k+2}$.
If $\mu$ is a finite positive measure on a compact polar set $K\Subset\D$
and $f:K\to\D^k$ is continuous, then
$$
 F_*\big(\delta_0\otimes(\id,f)_*\mu\big)=\delta_0^{(2)}\otimes f_*\mu ,
$$
where $\id$ is the identity on $K$. To construct a potential for
$(\id,f)_*\mu$ we control the oscillation of $f$. We write $\diam_\infty$
for diameter in the maximum norm.

\Needspace{10\baselineskip}
\begin{definition}\label{def:osc}
Let $K\Subset\D$ be compact and let $\mu$ be a nonzero
finite positive measure on $K$. Suppose that
$$
      \varphi(\xi)=\int_K\log\frac{|\xi-\eta|}{2}\dd\mu(\eta),\qquad
                     K=\{\xi\in\C:\varphi(\xi)=-\infty\}.
$$
We say that a continuous map $f:K\to\D^k$ satisfies the
\emph{oscillation condition on sublevel sets} for $\varphi$ if
there exists $t_0>0$ such that, for $t_j=2^jt_0$, $j\ge0$,
\begin{equation}\label{eq:osc}
   \diam_\infty f(K\cap C)\le e^{-12t_j}
   \quad\text{for each component }C\text{ of }\{\varphi<-t_j\}.
\end{equation}
In this case we call $(K,\mu,f)$ a \emph{polar representation}
of $\sigma=f_*\mu$.
\end{definition}
Lemma~\ref{lem:code} gives such a representation for every nonzero
finite positive measure $\sigma$ with compact support in $\D^k$.
We also use~\eqref{eq:osc} in the proof of Proposition~\ref{prop:log}.

Lemmas~\ref{lem:part} and~\ref{lem:graph} give a solution in
$\Fp(\D^{k+1})$ for $(\id,f)_*\mu$. By Proposition~\ref{prop:positive},
for each $a>0$ there is $u\in\Fp(\D^{k+2})$ with
$\MA(u)=a\delta_0\otimes(\id,f)_*\mu$.
Thus $F_*\MA(u)=a\delta_0^{(2)}\otimes\sigma$ is solvable.
For the choice of $u$ in Theorem~\ref{prop:both}, $\MA(P(F)u)$ and
$F_*\MA(u)$ agree off the atoms. At each atom $(0,0,z)$ the mass
drops from $a\,\sigma(\{z\})$ to
$$
               \frac{a^2\sigma(\{z\})}{a+\sigma(\{z\})}.
$$
Section~\ref{sec:graph} inverts this formula for $F$ and its iterates.

We prove Theorems~\ref{thm:split}, \ref{thm:test} and~\ref{disc:main}
in Section~\ref{sec:pre}, and Theorems~\ref{thm:hypersurface},
\ref{thm:cond} and~\ref{thm:two} in Section~\ref{sec:polar}.
The proof of Theorem~\ref{thm:analytic} is in Section~\ref{sec:log}.

\section{Cegrell classes and criteria for solvability}\label{sec:pre}
The construction of $\mu_1$ in Theorem~\ref{thm:split} rests on
the stability of solvability under countable sums of finite total mass.

\subsection{Cegrell classes and comparison principles}\label{sec:cegrell}

A function $u\in\PSH(\Omega)$ is maximal if for every open
set $U\Subset\Omega$ and every $v\in\PSH(U)$ we have
$$
 \limsup_{U\ni z\to\zeta}v(z)\le u(\zeta)\quad(\zeta\in\partial U)
            \quad\Longrightarrow\quad v\le u\ \text{on }U .
$$

For $u\in\E(\Omega)$ we define its \emph{pluricomplex energy} by
$$
                  e(u)=\int_\Omega(-u)\MA(u).
$$

\Needspace{8\baselineskip}
We recall Cegrell's definitions \cite[Section~2]{Ce98},
\cite[Definitions~4.1 and~4.6]{Ce04}. Part \textup{(iv)} uses
the second remark after Definition~4.6 in the latter paper.

\begin{definition}\label{def:cegrell}
Let $u\in\PSH^-(\Omega)$.
\begin{enumerate}
\item[\textup{(i)}] $u\in\E_0(\Omega)$ if $u$ is bounded,
$\lim_{z\to\partial\Omega}u(z)=0$ and $\int_\Omega(\ddc u)^n<\infty$.
\item[\textup{(ii)}] $u\in\F(\Omega)$ if $u_j\searrow u$ for some
$u_j\in\E_0(\Omega)$ with $\sup_j\int_\Omega(\ddc u_j)^n<\infty$.
\item[\textup{(iii)}] $u\in\E_1(\Omega)$ if $u_j\searrow u$ for some
$u_j\in\E_0(\Omega)$ with $\sup_j e(u_j)<\infty$.
\item[\textup{(iv)}] $u\in\E(\Omega)$ if for each open $U\Subset\Omega$
there is $v\in\F(\Omega)$ with $u=v$ on $U$.
\end{enumerate}
\end{definition}
Benelkourchi, Guedj and Zeriahi introduced weighted energy classes
\cite[Definition~3.1]{BGZ}, and Hai, the second author and Quy defined their
local counterparts \cite[Section~2.2]{HPQ}. We follow Quy
\cite[Section~2, p.~3]{Quy} for the sign and doubling condition
on the weight.

\begin{definition}\label{def:weight}
Let $\chi:(-\infty,0]\to[0,\infty)$ be nonincreasing,
$\chi\not\equiv0$, with $\chi(2t)\le a\chi(t)$ for some $a>0$
and every $t<0$.
The class $\E_\chi(\Omega)$ consists of the functions
$u\in\PSH^-(\Omega)$ for which there exist $u_j\in\E_0(\Omega)$ with
$$
 u_j\searrow u,\qquad
 \sup_j\int_\Omega\chi(u_j)\MA(u_j)<\infty .
$$
A function $u\in\PSH^-(\Omega)$ belongs to $\E_{\chi,\mathrm{loc}}(\Omega)$
if for every open $U\Subset\Omega$ there is $v\in\E_\chi(\Omega)$
with $v=u$ on $U$.
\end{definition}

For $\chi\equiv1$ we have $\E_\chi=\F$ and
$\E_{\chi,\mathrm{loc}}=\E$. For $\chi(t)=-t$ we have $\E_\chi=\E_1$.

Hai and the second author \cite[Theorem~3.1 and Remark~3.4]{HP} proved that
$\E_\chi\subseteq\E$ and, if $\chi(t)\to\infty$ as $t\to-\infty$,
$\MA(u)$ vanishes on pluripolar sets for every $u\in\E_\chi$.
Both assertions extend to $\E_{\chi,\mathrm{loc}}$ by locality.

Quy \cite[Theorems~3 and~4, \textup{(i)} and \textup{(iii)}, pp.~12, 14]{Quy}
gave a local criterion for $\E_\chi$ and $\E_{\chi,\mathrm{loc}}$.
For a positive Radon measure $\mu$ on $\Omega$, solvability in
either class is equivalent to solvability in that class on
$\Omega\cap D$ for some hyperconvex neighborhood $D$ of each
$z\in\overline\Omega$. For finite measures carried by pluripolar
sets, see Corollary~\ref{cor:weight}.

For $u_1,\ldots,u_n\in\E(\Omega)$ we use the mixed products
defined in \cite[Theorem~4.2 and Definition~4.3]{Ce04}.
In one variable, $\ddc$ is continuous under decreasing limits
in $L^1_{\rm loc}$. It follows from the maximality assertion in
\cite[Theorem~4.5]{Ce04} that $\E=\PSH^-$.

For $n\ge2$, B{\l}ocki's operator \cite[Theorems~1.1 and~2.4]{Bl06}
agrees with $\MA$ on $\E(\Omega)$ with our normalization of $d^c$.
This follows by smooth approximation \cite[Theorem~1.2]{Ceg09}
and passage to the limit \cite[Theorem~4.2]{Ce04}.
Thus $u\in\E(\Omega)$ is maximal if and only if $\MA(u)=0$
(see \cite[Proposition~2.2]{BlockiTwo}).
In one variable this is the characterization of harmonic functions.

Every function in $\F$ has zero as its smallest maximal
plurisubharmonic majorant (see \cite[Section~2, p.~133]{Ceg08}).

We write $C_c(\Omega)$ and $C_b(\Omega)$ for the continuous functions
with compact support and the bounded continuous functions, respectively.
Weak convergence is tested against $C_c(\Omega)$. If positive Radon
measures $\mu^{(j)}$ converge weakly to $\mu$ and $0\le f_j\uparrow f$
are lower semicontinuous, then
$$
        \int f\ddmu\le\liminf_j\int f_j\dd\mu^{(j)} .
$$
Indeed, approximate each $f_k$ from below by nonnegative functions
in $C_c(\Omega)$, use $f_k\le f_j$ for $j\ge k$ and let $k\to\infty$.

\Needspace{9\baselineskip}
\begin{lemma}\label{aux:balance}
Let $\mu^{(j)}$ and $\mu$ be finite positive measures on $\Omega$.
Suppose that
$$
 \liminf_j\int f\dd\mu^{(j)}\ge\int f\ddmu
 \quad(0\le f\in C_c(\Omega)),\qquad
 \limsup_j\mu^{(j)}(\Omega)\le\mu(\Omega).
$$
Then $\mu^{(j)}\to\mu$ against $C_b(\Omega)$.
\end{lemma}
\begin{proof}
Approximation from below by functions in $C_c(\Omega)$ gives
the lower bound for $0\le f\le1$ in $C_b(\Omega)$. Applying it to
$1-f$ and using the mass bound gives the upper bound for $f$.
The result follows by linearity.
\end{proof}

For finitely many sequences the upper bound on total mass need
only hold for their sum. The lower bound with $f=1$ then gives
the individual upper bounds.

We recall the basic properties of Cegrell's classes
\cite[Sections~3--5]{Ce04} and his smooth approximation theorem
\cite[Theorem~1.2]{Ceg09}. For the first bound in~\eqref{eq:mass}
we apply \cite[Corollary~4.3]{BT82} to ordered $\E_0$-approximants
and pass to the limit by \cite[Proposition~5.1]{Ce04}.
The second bound is due to Cegrell and Wiklund \cite[Lemma~2.5]{CW}.
For decreasing sequences we use \cite[Proposition~2.1]{BlockiTwo}
in dimension $n\ge2$. If the limit belongs to $\F$, the first
bound and Lemma~\ref{aux:balance} give convergence against $C_b(\Omega)$.

\begin{proposition}\label{prop:basic}
We have $\F,\E_1\subset\E$, and every bounded function in
$\PSH^-(\Omega)$ belongs to $\E$.
The classes $\E_0,\F,\E$ are convex cones stable under passage to larger functions
in $\PSH^-(\Omega)$. For every $u\in\PSH^-(\Omega)$ there exist
$u_j\in\E_0(\Omega)\cap C^\infty(\Omega)$ with $u_j\searrow u$.
For $u,v\in\F(\Omega)$ we have
\begin{equation}\label{eq:mass}
 \begin{aligned}
 u\le v&\ \Longrightarrow\ \int_\Omega(\ddc v)^n\le\int_\Omega(\ddc u)^n,\\
 \left(\int_\Omega(\ddc (u+v))^n\right)^{1/n}&\le\left(\int_\Omega(\ddc u)^n\right)^{1/n}+\left(\int_\Omega(\ddc v)^n\right)^{1/n}.
 \end{aligned}
\end{equation}
If $u_j\searrow u$ in $\E(\Omega)$, then $\MA(u_j)\to\MA(u)$
against $C_c(\Omega)$. If $u\in\F(\Omega)$, the convergence holds
against $C_b(\Omega)$ and
\begin{equation}\label{eq:narrow}
               \lim_{j\to\infty}\int_\Omega(\ddc u_j)^n=\int_\Omega(\ddc u)^n.
\end{equation}
\end{proposition}

Let $u\in\F(\Omega)$ and choose $a>\sup_{z\in\Omega}|z|^2$.
We apply B{\l}ocki's estimate \cite[Theorem~2.1]{Blocki93}
to decreasing $\E_0$-approximants of $u$, with $h=0$ and
$v_1=\cdots=v_n=|z|^2-a$. Since
$(\ddc|z|^2)^n=n!(2/\pi)^n\,dV_{2n}$, we obtain in the limit
\begin{equation}\label{eq:Ln}
 \int_\Omega(-u)^n\dd V_{2n}\le c_\Omega\int_\Omega(\ddc u)^n,
      \qquad c_\Omega=(\pi a/2)^n .
\end{equation}
The next two lemmas use the theorem of Nguyen and the second author
on regularized upper limits \cite[Theorem~3.7\textup{(i)}]{NP09}.
For decreasing sequences, Proposition~\ref{prop:basic} then gives
convergence against $C_b(\Omega)$. For~\eqref{eq:sum}, apply this
to the partial sums.
Their masses are bounded by~\eqref{eq:mass}, and the measure inequality
follows from positivity of the mixed products.

\begin{lemma}\label{lem:series}
If $u_j\in\F(\Omega)$ decrease with $\sup_j\int_\Omega(\ddc u_j)^n<\infty$, then
$$
 u_j\searrow u\in\F(\Omega),\qquad
 \MA(u_j)\longrightarrow\MA(u)\quad\text{against }C_b(\Omega).
$$
For any sequence $(u_j)$ in $\F(\Omega)$ we have
\begin{equation}\label{eq:sum}
 \sum_j\left(\int_\Omega(\ddc u_j)^n\right)^{1/n}<\infty
 \quad\Longrightarrow\quad
 \sum_j u_j\in\F(\Omega),\qquad
 \MA\Big(\sum_j u_j\Big)\ge\sum_j\MA(u_j).
\end{equation}
\end{lemma}

\Needspace{8\baselineskip}
\begin{lemma}\label{aux:tails}
Let $u_j\in\F(\Omega)$ with $\sup_j\int_\Omega(\ddc u_j)^n<\infty$.
Then
$$
 \Big(\sup_{k\ge j}u_k\Big)^*\searrow v\in\F(\Omega),\qquad
 \int_\Omega(\ddc v)^n\le\liminf_{j\to\infty}\int_\Omega(\ddc u_j)^n.
$$
The sequence $(u_j)$ is relatively compact in $L^1_{\rm loc}(\Omega)$.
If $\varphi\in\PSH^-(\Omega)$ bounds every cluster point of $(u_j)$
from above, then $v\le\varphi$. If $u_j\to\varphi$ in
$L^1_{\rm loc}(\Omega)$, then $v=\varphi$.
\end{lemma}
\begin{proof}
The theorem on regularized upper limits gives $v\in\F$.
Since $(\sup_{k\ge j}u_k)^*\ge u_l$ for $l\ge j$, the mass of
the regularized supremum is at most
$\inf_{l\ge j}\int_\Omega(\ddc u_l)^n$ by~\eqref{eq:mass}.
Passing to the limit by~\eqref{eq:narrow} gives the bound.

The uniform $L^n$ bound in~\eqref{eq:Ln} gives relative compactness
by the compactness theorem for plurisubharmonic functions.
If every cluster point is at most $\varphi$, fix $z\in\Omega$
and $a>\varphi(z)$. On a closed ball about $z$ where $\varphi<a$,
we have $u_j\le a$ for all large $j$, since otherwise a convergent
subsequence would contradict Hartogs' lemma. Thus $v(z)\le a$,
and hence $v\le\varphi$. If $u_j\to\varphi$ in $L^1_{\rm loc}$,
then passing to the limit in $u_j\le(\sup_{k\ge j}u_k)^*$
gives $\varphi\le v$ almost everywhere, hence everywhere.
\end{proof}

\Needspace{8\baselineskip}
Cegrell proved the decomposition for compactly supported measures
\cite[Theorem~6.3]{Ce98} and for arbitrary positive Radon measures
\cite[Theorem~5.11]{Ce04}. The latter theorem gives~\eqref{eq:polar}
for $u\in\F$, hence locally for $u\in\E$ by
Definition~\ref{def:cegrell}\textup{(iv)}.

\begin{lemma}\label{lem:decomposition}
Every positive Radon measure $\mu$ on $\Omega$ admits a unique
decomposition
$$
 \mu=\mu_0+\mu_p,\qquad
 \mu_0(B)=0\quad(B\text{ Borel pluripolar}),\qquad
 \mu_p=\ind_P\mu
$$
for some Borel pluripolar set $P$. For $u\in\E(\Omega)$ we have
\begin{equation}\label{eq:polar}
 \mapol(u)=\ind_{\{u=-\infty\}}\MA(u),\qquad
 \mareg(u)=\ind_{\{u>-\infty\}}\MA(u).
\end{equation}
\end{lemma}

In the charts of~\eqref{eq:charts}, set $H_j=E^{(1)}\cap\Omega_j$
and write $\Phi_j|_{H_j}=(0,\chi_j)$. We apply Cegrell's decomposition
\cite[Theorem~6.2]{Ce04} in the coordinates
$\chi_j:H_j\to\D^{n-1}$.

\begin{proposition}\label{prop:intrinsic}
Let $\mu$ be a finite positive measure on $E^{(1)}$. Then
$\mu$ admits a unique decomposition $\mu=\alpha+\beta$ as
in~\eqref{eq:intrinsic}. For each $j$ there exist
$u_j\in\E_0(\D^{n-1})$, $0\le f_j\in L^1((\ddc u_j)^{n-1})$
and a Borel pluripolar set $P_j\subset\D^{n-1}$ such that
\begin{equation}\label{eq:cegchart}
 \begin{aligned}
 (\chi_j)_*(\alpha|_{H_j})&=f_j(\ddc u_j)^{n-1},\\
 (\chi_j)_*(\beta|_{H_j})&=\sigma^{(j)},\qquad
       \sigma^{(j)}(\D^{n-1}\setminus P_j)=0 ,
 \end{aligned}
\end{equation}
where $\sigma^{(j)}$ is given by~\eqref{eq:charts} after extending
$\beta$ by zero to $\Omega$.
\end{proposition}
\begin{proof}
Cegrell's theorem decomposes $(\chi_j)_*(\mu|_{H_j})$ into
$f_j(\ddc u_j)^{n-1}$ and a measure carried by a Borel pluripolar
set $P_j$. Since transition maps preserve pluripolarity, uniqueness
in Lemma~\ref{lem:decomposition} gives agreement on overlaps. Put
$$
 P=\bigcup_j\chi_j^{-1}(P_j),\qquad
 \alpha=\ind_{E^{(1)}\setminus P}\mu,\qquad \beta=\ind_P\mu .
$$
Each $\chi_l(\chi_j^{-1}(P_j)\cap H_l)$ is locally pluripolar,
so $\chi_l(P\cap H_l)$ is pluripolar by Josefson's theorem
\cite{Josefson} and stability under countable unions. This gives
\eqref{eq:cegchart} and uniqueness.
Since $(\ddc u_j)^{n-1}$ is bounded above on Borel sets by
$\|u_j\|_\infty^{n-1}\BTcap(\cdot,\D^{n-1})$, integrability of $f_j$
gives absolute continuity of $(\chi_j)_*(\alpha|_{H_j})$ with respect
to capacity. Conversely, this absolute continuity implies that
$\alpha$ vanishes on pluripolar sets.
\end{proof}
The same argument in a countable atlas gives the decomposition
into a measure vanishing on pluripolar sets and one carried by
a pluripolar set on any second countable complex manifold of
positive dimension.

\Needspace{9\baselineskip}
For \textup{(i)} we use Demailly's comparison principle on pluripolar
sets in the form proved for Cegrell's classes in \cite[Lemma~4.1]{ACCH09}.
Part \textup{(ii)} follows from the comparison principle of Nguyen
and the second author \cite[Theorem~4.7]{NP09}.

\begin{proposition}\label{prop:comp}
Let $u,v\in\E(\Omega)$, $n\ge2$.
\begin{enumerate}
\item[\textup{(i)}] We have
\begin{equation}\label{eq:ord}
              u\le v\quad\Longrightarrow\quad\mapol(v)\le\mapol(u).
\end{equation}
\item[\textup{(ii)}] If $u,v\in\F(\Omega)\cap L^\infty(\Omega)$
and $\varphi\in\PSH(\Omega)$ with $-1\le\varphi\le0$, then
\begin{equation}\label{eq:xing}
 \frac{1}{n!}\int_{\{u<v\}}(v-u)^n\MA(\varphi)
 +\int_{\{u<v\}}(-\varphi)\MA(v)\le\int_{\{u<v\}}(-\varphi)\MA(u).
\end{equation}
\end{enumerate}
\end{proposition}

Let $u,v\in\F(\Omega)$ with $u\le v$ and $n\ge2$.
Taking $w_1=\cdots=w_n=|z|^2/a-1$ in
\cite[Proposition~3.4]{NP09}, with $a$ as in~\eqref{eq:Ln}, gives
$$
 \|v-u\|_{L^n}^n\le c_\Omega\int_\Omega
       \left(1-\frac{|z|^2}{a}\right)\big(\MA(u)-\MA(v)\big).
$$
On $\D$ the same estimate holds with equality for $a=1$ and
$c_\D=\pi/2$, by the Green representation following
Definition~\ref{def:Green}. In particular, if $u,v\in\F$, $u\le v$
and $\MA(u)\le\MA(v)$, then $u=v$. We call this \emph{ordered
comparison}.

If $u,v\in\F$ and $v\le u$ on an open set $U\subset\Omega$,
apply the estimate to $u\le\max(u,v)$. By locality the measures
agree on $U$, and the weight is at most one. Hence
$$
         \|(v-u)_+\|_{L^n}^n\le c_\Omega\MA(u)(\Omega\setminus U).
$$

We use the subsolution theorem in the following form
(see \cite[Theorem~4.14\textup{(3)}]{ACCH09} with $H=0$).

\begin{theorem}\label{thm:sub}
Let $\mu$ be a positive Radon measure on $\Omega$, $n\ge2$.
If $\mu\le\MA(u)$ for some $u\in\E(\Omega)$, then there exists
$v\in\E(\Omega)$ such that $u\le v\le0$ and $\MA(v)=\mu$.
\end{theorem}

For bounded densities we use Theorem~\ref{thm:sub} and
\cite[Corollary~4.2]{HH} with $g=0$.

\begin{lemma}\label{lem:ac}
Let $\mu$ be a finite positive measure on $\Omega$, $n\ge2$.
If $\mu\ll\MA(u)$ for some $u\in\E(\Omega)$, then
$\mu=\MA(v)$ for some $v\in\F(\Omega)$.
\end{lemma}

\begin{proof}
Write $\mu=f\MA(u)$ with $f$ a nonnegative finite Borel function.
Choose $0=a_0<a_1<\cdots\to\infty$ so that
$\mu(\{f>a_j\})\le2^{-jn}$ for $j\ge1$. By the bounded case
we can choose $v_j\in\F$ with
$$
 \MA(v_j)=\ind_{\{a_{j-1}<f\le a_j\}}\mu\le\MA(a_j^{1/n}u).
$$
For $j\ge2$ the mass of $\MA(v_j)$ is at most $2^{-(j-1)n}$,
so~\eqref{eq:sum} gives $\sum_jv_j\in\F$ with $\MA(\sum_jv_j)\ge\mu$.
Theorem~\ref{thm:sub} gives a solution dominating $\sum_jv_j$,
hence belonging to $\F$.
\end{proof}

\Needspace{9\baselineskip}
In part \textup{(ii)} and in Lemma~\ref{aux:contact} we use the
locality formula for maxima proved by Nguyen and the second author
\cite[Theorem~4.1]{NP09}.
\begin{lemma}\label{aux:cut}
\begin{enumerate}
\item[\textup{(i)}] Let $u,v$ be locally bounded plurisubharmonic
functions on a domain $D\subset\C^n$, agreeing outside a compact
subset of $D$. If $T=\ddc\varphi_1\wedge\cdots\wedge\ddc\varphi_{n-1}$
with $\varphi_1,\ldots,\varphi_{n-1}$ locally bounded and
plurisubharmonic on $D$, then
$$
                  \int_D\ddc u\wedge T=\int_D\ddc v\wedge T .
$$
In particular, $\int_D(\ddc u)^n=\int_D(\ddc v)^n$. For functions agreeing
off a compact set, this equality also holds for $u,v\in\E(D)$
on a bounded hyperconvex domain and for arbitrary subharmonic
functions on a plane domain.
\item[\textup{(ii)}] If $u\in\F(\Omega)$ and $t>0$, then
$\int_\Omega(\ddc \max(u,-t))^n=\int_\Omega(\ddc u)^n$. For $u\in\E(\Omega)$,
$$
   \ind_{\{u\le-t\}}\MA(\max(u,-t))\xrightarrow[t\to\infty]{}\mapol(u)
                     \quad\text{against }C_c(\Omega).
$$
For $u\in\F$ the convergence holds against $C_b(\Omega)$.
\end{enumerate}
\end{lemma}
\begin{proof}
Let $u=v$ off a compact set $K\Subset D$ and choose
$\chi\in C_c^\infty(D)$ with $0\le\chi\le1$ and $\chi=1$ near $K$.
For locally bounded potentials, integration by parts gives
$$
 \int_D\chi\,\ddc u\wedge T-\int_D\chi\,\ddc v\wedge T
               =\int_D(u-v)\ddc\chi\wedge T=0 .
$$
In one variable this holds for arbitrary subharmonic functions
by local integrability. Replacing one factor at a time gives
$\int_D\chi\,\MA(u)=\int_D\chi\,\MA(v)$. For $u,v\in\E(D)$ we
obtain the same equality by applying it to $\max(u,-s)$ and
$\max(v,-s)$ and letting $s\to\infty$. The integrals against
$1-\chi$ agree by locality, even if both are infinite.

For \textup{(ii)}, let $u_j\in\E_0$ decrease to $u\in\F$.
Since $\max(u_j,-t)=u_j$ near $\partial\Omega$, part \textup{(i)}
gives equality of the two total masses. Passing to the limit
by~\eqref{eq:narrow} proves the identity for $u$.
For $u\in\E$, locality for maxima applied to each factor gives
$$
 \ind_{\{u\le-t\}}\MA(\max(u,-t))
             =\MA(\max(u,-t))-\ind_{\{u>-t\}}\MA(u).
$$
The first term on the right converges to $\MA(u)$ by
Proposition~\ref{prop:basic}, and the second increases to
$\mareg(u)$ by~\eqref{eq:polar}. This gives the asserted limit
against $C_c(\Omega)$ and, for $u\in\F$, against $C_b(\Omega)$.
\end{proof}

For equal factors the next inequality follows locally from
Nguyen and the second author \cite[Proposition~4.3\textup{(a)}]{NP09}.
We use their locality formula to treat mixed products.

\begin{lemma}\label{aux:contact}
Let $u_1,\ldots,u_n,v$ be locally bounded plurisubharmonic
functions on $D\subset\C^n$ with $u_l\le v$. If $A$ is a Borel
subset of $\bigcap_l\{u_l=v\}$, then
$$
          \ind_A\left(\bigwedge_{l=1}^n\ddc u_l\right)\le\ind_A\MA(v).
$$
\end{lemma}
\begin{proof}
On a relatively compact ball we subtract a common constant so
that $u_l+\eps$ and $v$ are negative for $0<\eps<1$.
Let $T$ be a product of $n-1$ factors among $\ddc u_j$ and $\ddc v$.
Since $u_l+\eps>v$ on $A$, locality for maxima gives
$$
 \ind_A(\ddc u_l\wedge T)\le\ddc\max(u_l+\eps,v)\wedge T
             \longrightarrow\ddc v\wedge T\quad(\eps\downarrow0).
$$
The limit follows by continuity under decreasing limits.
Restricting the resulting inequality to $A$ allows us to replace
each factor $\ddc u_l$ in turn by $\ddc v$.
\end{proof}

\subsection{Local solvability and the defect measure}\label{sec:locfin}
We apply B{\l}ocki's characterization of the domain of definition
of the Monge--Amp\`ere operator
\cite[Theorems~1.1\textup{(i)} and~2.4]{Bl06}
to biholomorphic changes of coordinates.

\begin{lemma}\label{lem:pullback}
Let $\Omega,\Omega'$ be bounded hyperconvex domains in $\mathbb C^n$.
If $\Phi:\Omega\to\Omega'$ is biholomorphic onto its image and
$u\in\E(\Omega')$, then
$$
 u\circ\Phi\in\E(\Omega),\qquad
 \MA(u\circ\Phi)=(\Phi^{-1})_*\big(\MA(u)|_{\Phi(\Omega)}\big).
$$
If $\Phi(\Omega)=\Omega'$, composition with $\Phi$ also preserves
$\E_0$, $\F$, $\Fp$ and total Monge--Amp\`ere mass.
\end{lemma}
\begin{proof}
In one variable we use $\E=\PSH^-$ and distributional convergence
of $\ddc$. For $n\ge2$, smooth decreasing approximants to $u\circ\Phi$
on an open set $U\subset\Omega$ correspond under $\Phi^{-1}$ to
smooth decreasing approximants to $u$ on $\Phi(U)$. By change of
variables, their measures tested against $f\in C_c(U)$ converge to
$\int_{\Phi(U)}(f\circ\Phi^{-1})\MA(u)$. The limit is independent
of the approximants, so B{\l}ocki's characterization gives both
assertions. If $\Phi$ is onto, properness preserves zero boundary
values and the formula preserves total mass. The remaining
assertions follow by composing the defining approximants with
$\Phi$ and using invariance of pluripolar sets.
\end{proof}

\Needspace{11\baselineskip}
\begin{lemma}\label{aux:rank}
Let $F:\Omega\to D$ be a holomorphic map between domains in
$\C^m$ and $\C^n$, respectively. Every analytic subset $A$ of
$\Omega$, including $\Omega$ itself, admits a countable Borel
partition into pieces contained in complex submanifolds on which
$F$ has constant rank. If a piece lies in a $k$-dimensional
submanifold on which $F$ has rank $l$, its image is covered by
countably many $l$-dimensional complex submanifolds. If $l=k$
and $m=n$, the restriction of $F$ to the submanifold agrees
locally with a biholomorphism of the ambient spaces.
\end{lemma}
\begin{proof}
We take the connected components of the regular locus of $A$
and repeat this procedure on successive singular loci. On each
component $M$, let $l$ be the maximum rank of $F|_M$. If the
rank is not constant, the minors of order $l$ define a proper
analytic subset of $M$ where the rank drops. We repeat the
construction there. The dimension decreases at each step.

On each resulting submanifold $M$ of constant rank $l$, the
holomorphic constant rank theorem gives local images contained
in $l$-dimensional complex submanifolds. When $l=\dim M$ and
$m=n$, we choose local coordinates in which $M=\{z''=0\}$ and
$F(z',0)=(z',0)$. The identity in these coordinates gives the
required extension. We take countable subcovers and remove
from each piece the union of the preceding pieces.
\end{proof}

\Needspace{10\baselineskip}
The following maximal subextension theorem is due to the second
author \cite[Lemma~4.5, p.~680]{P10}.

\begin{lemma}\label{rem:subextend}
Let $D,\Omega$ be bounded hyperconvex domains in $\C^n$ such that
$D\subset\Omega$. For each $u\in\F(D)$, we set
$$
 h_{D,u}=\sup\{v\in\PSH^-(\Omega):v\le u\ \text{on }D\}.
$$
Then $h_{D,u}\in\F(\Omega)$, $(\ddc h_{D,u})^n\le\ind_D(\ddc u)^n$
and $(\ddc h_{D,u})^n=0$ on $\{h_{D,u}<u\}\cap D$.
\end{lemma}

For finite $\mu$, Hai and Hong \cite[Proposition~4.1]{HH} tested
solvability on all relatively compact hyperconvex subdomains.
By Quy's criterion \cite[Theorem~2, p.~9]{Quy}, $\F(\mu)\ne\varnothing$
if and only if each $z\in\Omega$ has a hyperconvex neighborhood
$D\subset\Omega$ with $\mu|_D\le\MA(u)$ for some $u\in\E(D)$.
Indeed, for $\chi\equiv1$ the required energy bound reduces to
$\int_\Omega\chi(u)\ddmu=\mu(\Omega)<\infty$ for $u\in\E_0$.

\Needspace{8\baselineskip}
For sums of measures on different subdomains we use the results
of Hai and Hong \cite[Corollary~4.2 and Theorem~3.4]{HH} with zero
boundary values.

\begin{corollary}\label{cor:glue}
Let $\mu$ be a finite positive measure on $\Omega$, $n\ge2$.
Each of the following conditions implies $\F(\mu)\ne\varnothing$.
\begin{enumerate}
\item[\textup{(i)}] $\mu\ll\sum_{j\ge1}\MA(u_j)$ for some $u_j\in\F(\Omega)$.
\item[\textup{(ii)}] $\mu=\sum_j\mu^{(j)}$, where each $\mu^{(j)}$ is
carried by a hyperconvex subdomain $\Omega_j\subset\Omega$ and
$\mu^{(j)}|_{\Omega_j}=\MA(u_j)$ for some $u_j\in\E(\Omega_j)$.
\end{enumerate}
\end{corollary}
\begin{proof}
To prove \textup{(i)}, we choose $a_j>0$ such that
$\sum_j a_j\left(\int_\Omega(\ddc u_j)^n\right)^{1/n}<\infty$.
Since all $a_j$ are positive, Lemma~\ref{lem:series} gives
$$
 \sum_j a_j u_j\in\F,\qquad
 \mu\ll\sum_j a_j^n\MA(u_j)\le\MA\Big(\sum_j a_j u_j\Big).
$$
Now apply Lemma~\ref{lem:ac}.

In \textup{(ii)}, the cited results of Hai and Hong give a potential
in $\F(\Omega_j)$ for each restriction and then one in $\F(\Omega)$
for its extension by zero. Apply \textup{(i)} to the sum.
\end{proof}

\begin{proof}[Proof of Theorem~\ref{thm:split}]
The Borel sets $B$ for which $\ind_B\mu$ is solvable form a
$\sigma$-ideal by Lemma~\ref{lem:ac} and Corollary~\ref{cor:glue}\textup{(i)},
since $\ind_{\bigcup_j B_j}\mu\ll\sum_j\ind_{B_j}\mu$.
Taking the union of a maximizing sequence gives a set $A$ of
maximal $\mu$-measure in this ideal. Put $\mu_1=\ind_A\mu$ and
$\mu_2=\ind_{A^c}\mu$.
For $u\in\E$, the absolutely continuous part of $\mu_2$ with
respect to $\MA(u)$ is $\ind_B\mu$ for some Borel $B\subset A^c$.
By Lemma~\ref{lem:ac}, $B$ belongs to the ideal. Applying maximality
to $A\cup B$ gives $\mu(B)=0$, hence $\mu_2\perp\MA(u)$.

In any such decomposition every solvable minorant is singular to
$\mu_2$ and hence dominated by $\mu_1$. This proves uniqueness of
the decomposition and determines $A$ up to a $\mu$-null set.
Both defining properties persist under Borel restriction. By uniqueness,
$(\ind_B\mu)_j=\ind_B\mu_j$ for $j=1,2$. Taking masses gives
\eqref{eq:locald}, with the maximum attained at $B\cap A$.
\end{proof}

\Needspace{8\baselineskip}
\begin{proposition}\label{smu:functor}
Let $\mu,\sigma$ be finite positive measures on $\Omega$. If
$f\ge0$ is Borel and $\int f\ddmu<\infty$, then, for $j=1,2$,
$$
 (f\mu)_j=f\mu_j,\qquad (\mu+\sigma)_j=\mu_j+\sigma_j.
$$
Consequently, we have
$$
 \sigma\ll\mu\ \Longrightarrow\ \supp\sigma_2\subset\supp\mu_2,\qquad
 \supp\big((\mu+\sigma)_2\big)=\supp\mu_2\cup\supp\sigma_2 .
$$
For $\mu$-almost every $z\in\Omega$ we have
\begin{equation}\label{smu:density}
 \lim_{r\downarrow0}\frac{r_{\F}(\ind_{B(z,r)}\mu)}{\mu(B(z,r))}
      =\frac{d\mu_2}{d\mu}(z)\in\{0,1\}.
\end{equation}
\end{proposition}
\begin{proof}
Lemma~\ref{lem:ac} and Corollary~\ref{cor:glue} give solvability
of $f\mu_1$ and $\mu_1+\sigma_1$. Since $f\mu_2$ and
$\mu_2+\sigma_2$ are singular to each $\MA(u)$, $u\in\E$,
uniqueness in Theorem~\ref{thm:split} gives both identities.
The support assertions follow by taking supports in these identities
and writing $\sigma=f\mu$ when $\sigma\ll\mu$.

By~\eqref{eq:locald} the numerator in~\eqref{smu:density} is
$\mu_2(B(z,r))$. Since $\mu_2$ is a restriction of $\mu$,
the result follows by differentiation of Radon measures.
\end{proof}

Thus $\mu_2$ is the restriction of $\mu$ to the points of $\supp\mu$
where the quotient in~\eqref{smu:density} tends to one along $r=2^{-k}$.
This set is Borel by lower semicontinuity of the two ball masses
and can be smaller than $\supp\mu_2$.

If $\mu=\sum_{l\ge1}\mu^{(l)}$ has finite mass, then
$\mu_j=\sum_{l\ge1}(\mu^{(l)})_j$ for $j=1,2$. Indeed, apply
Proposition~\ref{smu:functor} to the densities $d\mu^{(l)}/d\mu$,
whose sum is one $\mu$-almost everywhere.

\begin{proposition}\label{prop:local}
Let $\Omega,\Omega'$ be bounded hyperconvex domains in $\C^n$,
$n\ge2$, and let $\mu$ be a finite positive measure on $\Omega$.
If $\Phi:\Omega\to\Omega'$ is biholomorphic onto its image, then
\begin{equation}\label{eq:invariance}
 \|\Phi_*\mu\|_{\F(\Omega')}=\|\mu\|_{\F(\Omega)},\qquad
 r_{\F(\Omega')}(\Phi_*\mu)=r_{\F(\Omega)}(\mu).
\end{equation}
In particular, $\mu$ is solvable on $\Omega$ if and only if
$\Phi_*\mu$ is solvable on $\Omega'$.

More generally, let $B\subset\Omega$ be Borel and let $F:B\to\Omega'$.
Suppose $B$ admits a countable Borel partition such that on each
piece $F$ agrees with a biholomorphism from a neighborhood of the
piece onto an open subset of $\Omega'$. Then
\begin{equation}\label{smu:push}
       \big(F_*(\mu|_B)\big)_j=F_*(\mu_j|_B)\qquad(j=1,2).
\end{equation}
In particular, $r_{\F(\Omega')}(F_*(\mu|_B))=\mu_2(B)$.
\end{proposition}
\begin{proof}
First let $B=\Omega$ and $F=\Phi$. For $\sigma\le\mu$ with
$\sigma=\MA(u)$, $u\in\E(\Omega)$, Lemma~\ref{lem:pullback} gives
$$
 u\circ\Phi^{-1}\in\E(\Phi(\Omega)),\qquad
 (\Phi_*\sigma)|_{\Phi(\Omega)}=\MA(u\circ\Phi^{-1}).
$$
Since $\Phi(\Omega)$ is hyperconvex and carries $\Phi_*\sigma$,
Corollary~\ref{cor:glue}\textup{(ii)} gives solvability on $\Omega'$.
Conversely, if $\Phi_*\sigma=\MA(v)$ with $v\in\E(\Omega')$,
then $\sigma=\MA(v\circ\Phi)$ by Lemma~\ref{lem:pullback}.

Thus $\Phi_*$ is an order isomorphism between the solvable minorants
of $\mu$ and those of $\Phi_*\mu$. By Theorem~\ref{thm:split}, it
takes $\mu_1$ to $(\Phi_*\mu)_1$. Subtraction gives the identity
for $\mu_2$, and taking masses gives~\eqref{eq:invariance}.

For a hyperconvex subdomain $D\subset\Omega$, applying this
case to the inclusion and using Theorem~\ref{thm:split} gives
$(\mu|_D)_j=\mu_j|_D$ for $j=1,2$.

Refine the partition of $B$ so each piece $A$ lies in a polydisc
$D\subset\Omega$ where the corresponding biholomorphism is defined.
On $D$, the two parts of $\ind_A(\mu|_D)$ are $\ind_A(\mu_j|_D)$
by Theorem~\ref{thm:split}. Taking their images gives~\eqref{smu:push}
on $A$ by the first case. By the countable sum formula following
Proposition~\ref{smu:functor}, we can sum over the pieces even
when their images overlap. The mass formula follows
from~\eqref{eq:locald}.
\end{proof}

For the biholomorphism $\Phi$ and the subdomain $D$ above we have
$$
 \supp_{\Omega'}((\Phi_*\mu)_2)
     =\overline{\Phi(\supp_\Omega\mu_2)}^{\,\Omega'},\qquad
 \supp_D((\mu|_D)_2)=D\cap\supp_\Omega\mu_2 .
$$
By~\eqref{smu:local}, $z\notin\supp_\Omega\mu_2$ precisely when
$\mu|_B=\MA(u)$ for some ball $B\Subset\Omega$ centered at $z$
and some $u\in\F(B)$.

\Needspace{10\baselineskip}
We combine the inclusions following Definition~\ref{def:weight}
with the result of Hai and Hong \cite[Corollary~4.2]{HH} for $g=0$.

\begin{corollary}\label{cor:weight}
Let $\chi$ be as in Definition~\ref{def:weight} and let $\mu\ne0$
be a finite positive measure carried by a pluripolar
set. The following assertions are equivalent.
\begin{enumerate}
\item[\textup{(i)}] $\E_\chi(\mu)\ne\varnothing$.
\item[\textup{(ii)}] $\E_{\chi,\mathrm{loc}}(\mu)\ne\varnothing$.
\item[\textup{(iii)}] $\chi(-\infty):=\lim_{t\to-\infty}\chi(t)<\infty$
and $\F(\mu)\ne\varnothing$.
\end{enumerate}
Moreover,
$$
 r_{\E_\chi}(\mu)=r_{\E_{\chi,\mathrm{loc}}}(\mu)=
 \begin{cases}
 r_{\F}(\mu)&\text{if }\chi(-\infty)<\infty,\\
 \mu(\Omega)&\text{if }\chi(-\infty)=\infty .
 \end{cases}
$$
\end{corollary}
\begin{proof}
If $\chi(-\infty)<\infty$, bounding the weight on the defining
approximants gives
$\F\subseteq\E_\chi\subseteq\E_{\chi,\mathrm{loc}}\subseteq\E$.
The equivalence follows from the result of Hai and Hong and
the mass formula from Theorem~\ref{thm:split}.

If $\chi(-\infty)=\infty$, then $\MA(u)$ vanishes on pluripolar
sets for every $u\in\E_{\chi,\mathrm{loc}}$. Thus $\MA(u)\le\mu$
implies $\MA(u)=0$. Both defects equal $\mu(\Omega)>0$ and
none of the three conditions holds.
\end{proof}

\subsection{Envelopes and potentials}\label{sec:env}
Applying the mixed inequality of \AA hag, Cegrell, Czy\.z and the
second author \cite[Lemma~4.4]{ACCH09} to the binomial expansion
of $\MA(u+v)$ gives~\eqref{eq:polarmixed}. The density estimate
follows by applying the same inequality to $A\cap B(z,r)$ and
differentiating with respect to $\mu$.

\begin{lemma}\label{lem:polarmixed}
Let $u,v\in\E(\Omega)$ and let $A\subset\Omega$ be a Borel
pluripolar set. Then
\begin{equation}\label{eq:polarmixed}
 \MA(u+v)(A)^{1/n}\le\MA(u)(A)^{1/n}+\MA(v)(A)^{1/n}.
\end{equation}
If $\ind_A\MA(u)$ and $\ind_A\MA(v)$ are absolutely continuous
with respect to a finite measure $\mu$ on $\Omega$, then so is
$\ind_A\MA(u+v)$. Their densities satisfy the same inequality
$\mu$-almost everywhere.
\end{lemma}

For $u,v\in\E(\Omega)$ we use the rooftop envelope $P(u,v)$ and the
envelope $P(u-v,0)$ of $\min(u-v,0)$ off the poles
(see \cite[Definitions~2.3 and~2.8]{ACLR25}). More precisely,
$$
 \begin{aligned}
 P(u,v)&=\big(\sup\{\varphi\in\PSH^-(\Omega):\varphi\le\min(u,v)\}\big)^*,\\
 P(u-v,0)&=\big(\sup\{\varphi\in\PSH^-(\Omega):\varphi+v\le u\}\big)^* .
 \end{aligned}
$$
The condition $\varphi+v\le u$ avoids evaluating $u-v$ at common poles.
Since $P(u,v)\ge u+v$ and $P(u-v,0)\ge u$, both envelopes belong to $\E$.
By \cite[Theorem~7.1]{BT82}, regularization changes the suprema only
on a pluripolar set. Hence
$$
                 P(u,v)\le\min(u,v),\qquad P(u-v,0)+v\le u
$$
almost everywhere, and thus everywhere by plurisubharmonicity.

Following Rashkovskii \cite[(3.1)]{Rash}, we define the
\emph{residual function} of $u\in\E$ by
$$
 g_u=\big(\sup\{\varphi\in\PSH^-(\Omega):\varphi\le u+a
                              \text{ for some }a>0\}\big)^* .
$$
\Needspace{10\baselineskip}
For inequalities~\eqref{eq:roof} and~\eqref{eq:roofcommon} we use
\cite[Corollaries~2.9 and~2.10]{ACLR25}. The measure formula
in~\eqref{eq:res} follows from \cite[Theorem~4.2]{ACLR25} and the
last inequality from \cite[Proposition~3.3\textup{(iii)}]{Rash}.

\begin{proposition}\label{prop:envelopes}
For $u,v\in\E(\Omega)$ we have
\begin{equation}\label{eq:roof}
   \mareg(P(u,v))\le\mareg(u)+\mareg(v),\qquad
   \mareg(P(u-v,0))\le\mareg(u).
\end{equation}
For every positive measure $\mu$ we have
\begin{equation}\label{eq:roofcommon}
 \mareg(u),\mareg(v)\le\mu\quad\Longrightarrow\quad
                       \mareg(P(u,v))\le\mu.
\end{equation}
The residual functions satisfy
\begin{equation}\label{eq:res}
 g_u\ge u,\qquad \MA(g_u)=\mapol(u),\qquad
 g_{u+v}\ge g_u+g_v.
\end{equation}
\end{proposition}

By definition, $g_u\le g_v$ if $u\le v+b$ for some $b\ge0$. For $u\in\Fp$,
\eqref{eq:res} and ordered comparison after Proposition~\ref{prop:comp}
give $g_u=u$.

\Needspace{6\baselineskip}
\begin{lemma}\label{aux:roofparts}
Let $u,v\in\E(\Omega)$ and let $A\subset\Omega$ be Borel.
If $\ind_A\mapol(v)=0$, then
$$
 \ind_A\mapol(P(u,v))=\ind_A\mapol(u+v)=\ind_A\mapol(u).
$$
If $u,v\in\Fp(\Omega)$ and $\MA(u)\perp\MA(v)$, then
$$
        P(u,v)\in\Fp(\Omega),\qquad
        \MA(P(u,v))=\MA(u)+\MA(v).
$$
\end{lemma}
\begin{proof}
By~\eqref{eq:polar}, the three pluripolar parts are carried by
$\{u+v=-\infty\}$. For any Borel $B\subset A\cap\{u+v=-\infty\}$
we have $\MA(v)(B)=0$. Since $u+v\le P(u,v)\le u$,
\eqref{eq:ord} and~\eqref{eq:polarmixed} give
$$
 \MA(u)(B)\le\MA(P(u,v))(B)\le\MA(u+v)(B)\le\MA(u)(B).
$$
For the second assertion take $A$ with $\MA(u)(A^c)=\MA(v)(A)=0$.
Applying the first assertion on $A$ and $A^c$, with $u,v$ interchanged
on $A^c$, gives $\mapol(P(u,v))=\MA(u)+\MA(v)$. The bound
$P(u,v)\ge u+v$ gives $P(u,v)\in\F$, and~\eqref{eq:roof} gives
$\mareg(P(u,v))=0$.
\end{proof}

For weighted restrictions we follow
\cite[Definitions~4.2 and~4.6, pp.~620--621]{ACCH09}.

\begin{definition}\label{def:extraction}
Let $u\in\E(\Omega)$ and let $0\le f\le1$ be a Borel function
vanishing outside $\{u=-\infty\}$. We define the \emph{weighted
restriction} of $u$ by
\begin{equation}\label{eq:extraction}
 u^{[f]}=\inf_{\chi\le f}
 \left(\sup\{\varphi\in\PSH^-(\Omega):
          \varphi\le\tau^{1/n}u\text{ on }\{\tau>0\}
                  \text{ for some }\tau\ge\chi\}\right)^* .
\end{equation}
Here $\chi$ ranges over $0$ and finite sums $\sum_{j=1}^m a_j\ind_{A_j}$
with $a_j>0$ and pairwise disjoint compact sets $A_j\subset\{u=-\infty\}$.
The functions $\tau$ are bounded, nonnegative and lower semicontinuous on $\Omega$.
For a Borel set $A\subset\Omega$ we write
$$
                     u_A=u^{[\ind_{A\cap\{u=-\infty\}}]} .
$$
\end{definition}

Let $(K_j)$ be a compact exhaustion of $\Omega$ with
$K_j\subset K_{j+1}^\circ$. Since each $\chi$ in
formula~\eqref{eq:extraction} is supported in $K_j$ for all large $j$,
we have
$$
                  u^{[f\ind_{K_j}]}\searrow u^{[f]} .
$$
The order relations in Lemma~\ref{lem:weights} also follow from
formula~\eqref{eq:extraction}. For $a>0$ and $0<b\le1$, scaling $\chi,\tau$
by $b$ and $\varphi$ by $ab^{1/n}$ gives identity~\eqref{eq:weightscale}.

\Needspace{13\baselineskip}
We use \cite[Lemma~4.7, Theorem~4.8 and Corollary~4.9, p.~622]{ACCH09}.
The cited lemma applies to $\ind_{K_j\cap\{u=-\infty\}}$, so $u_{K_j}\in\F$.
Since $u^{[f\ind_{K_j}]}\ge u_{K_j}$, we obtain, using the measure formula
in the cited theorem,
$$
 u^{[f\ind_{K_j}]}\in\F,\qquad
 \int_\Omega\MA(u^{[f\ind_{K_j}]})=\int_{K_j} f\dd\mapol(u).
$$
If $f\mapol(u)$ is finite, it follows from Lemma~\ref{lem:series}
that $u^{[f]}\in\F$.

\begin{lemma}\label{lem:weights}
Let $u\in\E(\Omega)$ and let $f$ be as in Definition~\ref{def:extraction}.
Then
$$
 u^{[f]}\in\E,\qquad u\le u^{[f]}\le0,\qquad
 \MA(u^{[f]})=f\mapol(u).
$$
If $f\mapol(u)$ is finite, then $u^{[f]}\in\F$. Changing $f$
on a $\mapol(u)$-null subset of $\{u=-\infty\}$ leaves $u^{[f]}$
unchanged. For $v\in\E$ and another weight $h$ for $u$, we have
\begin{align}
 u\le v,\quad f=0\ \text{on }\{v>-\infty\}
               &\ \Longrightarrow\ u^{[f]}\le v^{[f]}, \label{eq:wbase}\\
 f\le h        &\ \Longrightarrow\ u^{[h]}\le u^{[f]}, \label{eq:weight}\\
 (au)^{[bf]}   &=a\,b^{1/n}u^{[f]}\quad(a>0,\ 0<b\le1). \label{eq:weightscale}
\end{align}
\end{lemma}

For $u\in\F$ and $A=\Omega$, uniqueness was proved in
\cite[Corollary~4.15, p.~626]{ACCH09}.

\begin{lemma}\label{lem:part}
Let $u\in\E(\Omega)$ and let $A\subset\Omega$ be Borel. Then
$$
 u_A\in\E,\qquad u\le u_A,\qquad \MA(u_A)=\ind_A\mapol(u).
$$
If $\mapol(u)(A)<\infty$, then $u_A$ is the unique function
in $\F$ satisfying the last two conditions.
\end{lemma}
\begin{proof}
By Lemma~\ref{lem:weights}, it remains to prove uniqueness.
Let $v\in\F$ satisfy $v\ge u$ and $\MA(v)=\ind_A\mapol(u)$.
Since $\MA(v)$ is carried by a pluripolar subset of $A$,
we have $\MA(v_A)=\MA(v)=\MA(u_A)$. As
$\{v=-\infty\}\subset\{u=-\infty\}$, inequalities~\eqref{eq:weight}
and~\eqref{eq:wbase} imply
$$
             u_A\le u_{A\cap\{v=-\infty\}}\le v_A .
$$
Since $v\le v_A$ as well, we obtain $u_A=v_A=v$ by ordered comparison in $\F$.
\end{proof}

For $u\in\F$, it follows from identity~\eqref{eq:res} and
Lemma~\ref{lem:part} that $u_\Omega=g_u$.

\Needspace{8\baselineskip}
Following the proof of \cite[Lemma~3.3, p.~3345]{ACLR25}, we show
that for $u,v\in\E$ with $u\le v$,
$$
                   \MA(P(u-v,0))+\mapol(v)\le\MA(u).
$$
Since $v-j\le\max(u,v-j)\le v$, inequality~\eqref{eq:ord} implies
$\mapol(\max(u,v-j))=\mapol(v)$. The envelope
$P(\max(u,v-j)-v,0)$ is bounded below by $-j$, so its measure
has no pluripolar part. By inequality~\eqref{eq:roof}, we obtain
$$
   \MA(P(\max(u,v-j)-v,0))+\mapol(v)\le\MA(\max(u,v-j)).
$$
The envelopes on the left decrease to $P(u-v,0)$ since their limit
dominates $P(u-v,0)$ and its sum with $v$ is at most $u$.
By Proposition~\ref{prop:basic}, we may pass to the limit on both sides.

For a Borel set $A$, take $v=u_A$. Then
\begin{equation}\label{eq:sand}
 u_A+P(u-u_A,0)\le u\le u_A,\qquad
 \mapol(P(u-u_A,0))=\ind_{A^c}\mapol(u).
\end{equation}
Indeed, taking pluripolar parts gives
$\mapol(P(u-u_A,0))+\ind_A\mapol(u)\le\mapol(u)$.
On $A^c$, $\mapol(u_A)$ vanishes, so by
inequality~\eqref{eq:ord} and Lemma~\ref{aux:roofparts},
$$
 \ind_{A^c}\mapol(u)\le\ind_{A^c}\mapol(u_A+P(u-u_A,0))
                      =\ind_{A^c}\mapol(P(u-u_A,0)).
$$
If $u\in\Fp$, then $P(u-u_A,0)\ge u$ belongs to $\F$ and its
measure is dominated by $\MA(u)$. By Lemma~\ref{lem:part},
$$
               P(u-u_A,0)=u_{A^c},\qquad u_A+u_{A^c}\le u .
$$

\Needspace{7\baselineskip}
We localize the comparison in \cite[Lemma~4.12, p.~623]{ACCH09}
and allow two different error terms.

\begin{lemma}\label{aux:zero}
Let $u,v,\varphi,\psi\in\E(\Omega)$, and let $A$ be Borel. If
$$
       u+\varphi\le v,\qquad v+\psi\le u,\qquad
       \ind_A\mapol(\varphi)=\ind_A\mapol(\psi)=0 ,
$$
then $\ind_A\mapol(u)=\ind_A\mapol(v)$ and $u_A=v_A$.
\end{lemma}
\begin{proof}
By inequality~\eqref{eq:ord} and Lemma~\ref{aux:roofparts},
$\ind_A\mapol(v)\le\ind_A\mapol(u+\varphi)=\ind_A\mapol(u)$.
Interchanging $(u,\varphi)$ and $(v,\psi)$ gives equality.
Take a compact exhaustion $(K_j)$ as in the paragraph following
Definition~\ref{def:extraction}. For each $j$, $u_{A\cap K_j}$ and
$v_{A\cap K_j}$ belong to $\F$, dominate $u+\varphi$ and have
the same finite measure $\ind_{A\cap K_j}\mapol(u+\varphi)$.
By Lemma~\ref{lem:part} applied to $u+\varphi$, $u_{A\cap K_j}=v_{A\cap K_j}$.
Letting $j\to\infty$, we obtain $u_A=v_A$.
\end{proof}

\Needspace{8\baselineskip}
\begin{definition}\label{def:Green}
Let $\mu$ be a finite positive measure on $\D$. We use
the following normalization of the Green kernel $g$ and the
\emph{Green potential} $G_\mu$.
\begin{equation}\label{eq:pot}
 g(\xi,\zeta)=\log\left|\frac{1-\overline\zeta\xi}{\xi-\zeta}\right|,\qquad
 G_\mu(\xi)=\int_\D g(\xi,\zeta)\dd\mu(\zeta),\qquad
 \ddc G_\mu=-\mu .
\end{equation}
\end{definition}

By symmetry, Tonelli's theorem and
$G_{dV_2}(\zeta)=\frac{\pi}{2}(1-|\zeta|^2)$, we have
$$
 \int_\D G_\mu\,dV_2=\frac{\pi}{2}\int_\D(1-|\zeta|^2)\dd\mu(\zeta)<\infty .
$$
For compactly supported $\mu$, $G_\mu$ tends uniformly to zero
at the boundary. Thus $\max(-G_\mu,-j)\in\E_0(\D)$ has mass
$\mu(\D)$ by Lemma~\ref{aux:cut}\textup{(i)}. Letting $j\to\infty$
gives $-G_\mu\in\F(\D)$. For general $\mu$ we apply
Lemma~\ref{lem:series} to the negative Green potentials of its
restrictions to concentric closed discs exhausting $\D$.

Conversely, for $u\in\F(\D)$ the least harmonic majorant belongs
to $\F$ by Proposition~\ref{prop:basic} and vanishes by~\eqref{eq:Ln}.
The Riesz decomposition gives $u=-G_{\ddc u}$. Applying the
integral formula above to $\ddc u$ and $\ddc v$ for $u\le v$
in $\F(\D)$ gives the equality after~\eqref{eq:xing}.

We write $\max(u,v)(z',z'')=\max\{u(z'),v(z'')\}$.
Wiklund's product property for $\F$ and the formula for the
pluripolar part are proved in \cite[Corollary~2.1 and Theorem~4.5]{Product},
respectively. When both measures are carried by pluripolar sets,
\cite[(4.2)]{Product} gives the full product formula.

\begin{proposition}\label{prop:positive}
Let $\Omega_1\subset\C^{n_1}$ and $\Omega_2\subset\C^{n_2}$
be bounded hyperconvex domains. If $u\in\F(\Omega_1)$ and
$v\in\F(\Omega_2)$, then $\max(u,v)\in\F(\Omega_1\times\Omega_2)$ and
$$
 \mapol(\max(u,v))=\mapol(u)\otimes\mapol(v),\qquad
 g_{\max(u,v)}=\max(g_u,g_v).
$$
If $u\in\Fp(\Omega_1)$ and $v\in\Fp(\Omega_2)$, then
$$
 \max(u,v)\in\Fp(\Omega_1\times\Omega_2),\qquad
 \MA(\max(u,v))=\MA(u)\otimes\MA(v).
$$
\end{proposition}
\begin{proof}
For the residual identity, $\max(g_u,g_v)$ belongs to $\F$,
dominates $\max(u,v)$ and has measure
$\mapol(u)\otimes\mapol(v)$ by the product formula and~\eqref{eq:res}.
Thus $\max(g_u,g_v)=g_{\max(u,v)}$ by Lemma~\ref{lem:part}.
\end{proof}

Iterating the product formula gives $\log\|z\|_\infty\in\F(\D^n)$
with measure $\delta_0^{(n)}$. Applying~\eqref{smu:push} to affine
embeddings of $\D^n$ into $\Omega$ gives solvability of every point mass.

For $r=1$ we extend the kernel in~\eqref{eq:logkernel} to $\C^k$ by
$$
         z\longmapsto\max\{\log 2,\log(4/\|z\|_\infty)\}.
$$
This leaves the kernel unchanged on differences of points of
$\overline\D^{\,k}$. Its closed superlevel sets above $\log 2$
are homothetic polydiscs, so Ninomiya's continuity principle
\cite[first corollary on p.~54]{Nino} applies.

\begin{lemma}\label{aux:log}
Let $\mu$ be a finite positive measure carried by a Borel set
$B\subset\D^k$, $k\ge1$. If $U_\mu$ in~\eqref{eq:logkernel} with
$r=1$ is finite $\mu$-almost everywhere, there exist increasing
compact sets $A_l\subset B$ such that
$\mu(B\setminus A_l)\to0$ and
$U_{\ind_{A_l}\mu}\in C(\overline\D^{\,k})$.
For $k=1$ the same assertion holds with $G$ in place of $U$.
\end{lemma}
\begin{proof}
By Lusin's theorem and inner regularity there are compact sets
$A_l\subset B$ with $\mu(B\setminus A_l)<2^{-l}$ on which $U_\mu$
is finite and continuous. Taking successive finite unions makes
them increasing. Both summands in
$$
 U_\mu=U_{\ind_{A_l}\mu}+U_{\ind_{B\setminus A_l}\mu}
$$
are lower semicontinuous. Since their sum is finite and continuous
on $A_l$, so is each summand.
The continuity principle gives the first assertion.

For $k=1$ the two kernels differ by $\log 4-\log|1-\overline w z|$,
bounded in $w$ for fixed $z\in\D$ and continuous on
$\overline\D\times A_l$. This proves the assertion for $G$.
\end{proof}

\Needspace{10\baselineskip}
To construct the graph potential in Section~\ref{sec:graph},
we will partition a compact polar set $K$ using sublevel sets.
A subset of $K$ is \emph{clopen} if it is both open and closed
in $K$. A sequence of partitions is \emph{refining} if each
cell lies in a cell of the preceding partition. The mesh of
a finite partition is the largest diameter of its cells.

\begin{lemma}\label{aux:clopen}
Let $K\Subset\D$ be nonempty, compact and polar. Let $\varphi$
be continuous in the extended sense on $\D$, harmonic off $K$,
with $\{\varphi=-\infty\}=K$. Let $t_j$ increase strictly to infinity.
Assume $\{\varphi<-t_0\}\Subset\D$. As $C$ ranges over the
components of $\{\varphi<-t_j\}$, the sets $K\cap C$ form finite
refining clopen partitions of $K$, and the maximum of $\diam C$
tends to zero as $j\to\infty$.
More generally, suppose a compact metric space $K$ admits
a refining sequence of finite clopen partitions with mesh tending
to zero. If $A\subset K$ is closed, every continuous $f:A\to\D^k$
extends continuously to $K$ with
$\diam_\infty f(B)\le\diam_\infty f(A\cap B)$ for every cell $B$
in the sequence. We take $\diam_\infty\varnothing=0$.
\end{lemma}
\begin{proof}
Each component meets $K$ by the minimum principle. The sets
$K\cap C$ form a disjoint open cover of $K$, hence a finite
clopen partition. The partitions refine one another since the
sublevel sets decrease. We claim that the maximum diameter of
the components tends to zero.

Otherwise, by compactness in the Hausdorff metric, some component
closures would converge to a nondegenerate continuum in $K$, since
$\varphi\le-t_j$ on each closure at level $j$. After a rotation
its real projection contains a nontrivial interval. Now $\varphi$
is subharmonic, since the submean inequality is automatic on $K$.
Its Riesz measure $\mu=\ddc\varphi$ is supported on $K$. For each
$x$ in the interval choose $z\in K$ with $\operatorname{Re}z=x$.
By Riesz decomposition,
$$
 \int_K\log\frac{2}{|x-\operatorname{Re}\zeta|}\dd\mu(\zeta)
 \ge\int_K\log\frac{2}{|z-\zeta|}\dd\mu(\zeta)=\infty ,
$$
contrary to local integrability in $x$ by Tonelli's theorem.

For the extension, make $f$ constant on each first cell disjoint
from $A$, choosing a value on the intersection of its parent with
$A$, or zero if the cell has no parent. These cells cover
$K\setminus A$ since the mesh tends to zero. For every cell $B$
meeting $A$ we have $f(B)=f(A\cap B)$. This gives the diameter
bound and continuity at points of $A$ by uniform continuity on $A$.
Elsewhere the extension is locally constant.
\end{proof}

\Needspace{6\baselineskip}
\begin{lemma}\label{aux:glue}
Let $\varphi,K,(t_j)$ be as in Lemma~\ref{aux:clopen} with
$t_{j+1}=2t_j$. We set $t=-\varphi$. On $(\D\setminus K)\times D$,
where $D$ is a domain, let $u$ and $v_j$ be plurisubharmonic
in neighborhoods of $\{t\le3t_0/2\}$ and $\{t_j<t\le3t_j\}$,
respectively. Suppose that on $t_0<t<3t_0/2$ we have $u\ge v_0$
near the lower endpoint and $u\le v_0$ near the upper endpoint.
Suppose also that on $2t_j<t<3t_j$ we have $v_j\ge v_{j+1}$
near the lower endpoint and $v_j\le v_{j+1}$ near the upper
endpoint. Then the function
$$
 \begin{cases}
 u&t\le t_0,\\
 \max(u,v_0)&t_0<t<3t_0/2,\\
 v_j&3t_j/2\le t\le2t_j,\\
 \max(v_j,v_{j+1})&2t_j<t<3t_j
 \end{cases}
$$
is plurisubharmonic on $(\D\setminus K)\times D$. If it is
locally bounded above near $K\times D$, it extends
plurisubharmonically across $K\times D$ by upper limits.
\end{lemma}
\begin{proof}
The endpoint inequalities make each maximum agree locally with
the adjacent function. Since $3t_j=3t_{j+1}/2$, the formulas
therefore give a plurisubharmonic function off $K\times D$. The last
assertion follows by removability across a relatively closed
pluripolar set.
\end{proof}

\Needspace{10\baselineskip}
We use the notation of
Section~\ref{sec:mainresults}, with $\log^+t=\max\{\log t,0\}$
for $t>0$, $\log^+0=0$ and $\log^+(1/0)=\infty$.

\begin{lemma}\label{aux:logsplit}
Let $\mu$ be a finite positive measure carried by a bounded
Borel set in $\C^k$, $k\ge1$. Then
$$
 I_\mu(z)=\int\log^+\frac1{|z-w|}\dd\mu(w).
$$
The set $\{I_\mu=\infty\}$ has zero logarithmic capacity, and
$\ind_{F_\mu}\mu$ vanishes on every Borel set of zero
logarithmic capacity. In dimension one we have
$\ind_{F_\mu}\mu=\mu_0$ and
$\ind_{\{I_\mu=\infty\}}\mu=\mu_p$.
In every dimension the decomposition commutes with restriction.
For each Borel set $A$ we have
$$
       \ind_{F_{\mu|_A}}(\mu|_A)=(\ind_{F_\mu}\mu)|_A .
$$
Let $f$ be a Borel map from the given bounded Borel set into
a bounded subset of a complex Euclidean space. Suppose the
domain of $f$ is a countable union of Borel sets on each of
which $f$ is H\"older continuous. Then
$$
       \ind_{F_{f_*\mu}} f_*\mu
                           \le f_*(\mu|_{F_\mu}).
$$
Equality holds if we can choose these sets so that each
restriction is injective and has a H\"older continuous inverse.
\end{lemma}
\begin{proof}
Tonelli's theorem gives the first identity since
$\int_0^1\ind_{\{|z-w|<r\}}\,dr/r=\log^+(1/|z-w|)$.
A dilation changes the kernel by a bounded term, so we may assume
$\supp\mu\Subset\D^k$. Then $I_\mu$ and $U_\mu$ in~\eqref{eq:logkernel}
with $r=1$ are finite at the same points of $\D^k$.

If $\{I_\mu=\infty\}$ carried a probability of finite logarithmic
energy, Lemma~\ref{aux:log} would give a nonzero restriction
$\sigma$ with bounded potential. This contradicts
$$
                \infty=\int U_\mu\dd\sigma=\int U_\sigma\dd\mu<\infty .
$$
Conversely, $\ind_{\{U_\mu\le j\}}\mu$ has energy at most
$j\mu(\D^k)$, so it vanishes on sets of zero logarithmic capacity.
Letting $j\to\infty$ gives the assertion for $\ind_{F_\mu}\mu$.
In one variable it suffices to apply~\eqref{eq:polar} to the
subharmonic function $-U_\mu$, since $\ddc(-U_\mu)=\mu$.

A probability of finite energy on a countable union has a nonzero
restriction of finite energy to some member. Thus sets of zero
logarithmic capacity form a $\sigma$-ideal. The decomposition is
therefore unique and commutes with restrictions and countable
sums of finite total mass.

Suppose first that $|f(z)-f(w)|\le b|z-w|^a$ on the entire
domain, with $a>0$ and $b\ge1$. Then
$$
        I_{f_*\mu}(f(z))\ge a I_\mu(z)-\mu(\C^k)\log b .
$$
Hence $f^{-1}(F_{f_*\mu})\subset F_\mu$, giving the claimed
inequality. A H\"older continuous inverse gives the reverse
inclusion. For a countable cover we first make the pieces
disjoint, then apply the argument to each restriction and sum.
The images may overlap.
\end{proof}

\begin{lemma}\label{aux:cantor}
Let $K\subset\C^k$ be a nonempty compact set without isolated
points. Every nonempty relatively open subset of $K$ contains
a compact set carrying an atomless probability measure $\mu$
such that $I_\mu=\infty$ on $\supp\mu$. There also exists an
atomless probability measure $\sigma$ with $\supp\sigma=K$
and $I_\sigma=\infty$ $\sigma$-almost everywhere.
\end{lemma}
\begin{proof}
Let $V\subset K$ be nonempty and relatively open. We choose
a closed ball centered in $V$ whose intersection with $K$ lies
in $V$. Since $K$ has no isolated points, at step $j\ge1$ we
can choose two disjoint closed balls of radii less than $e^{-4^j}$
in the interior of each preceding ball, with centers in $K$.
The limiting compact set lies in $V$. The probability $\mu$
assigning mass $2^{-j}$ to each ball at step $j$ is atomless.
For $z\in\supp\mu$, the ball containing $z$ has diameter at
most $2e^{-4^j}$, so
$$
 I_\mu(z)\ge 2^{-j}(4^j-\log 2)\longrightarrow\infty .
$$
Choose such a measure on each member of a countable base of
nonempty open sets in $K$. Let $\sigma$ be a convex combination
of these measures with all coefficients positive.
Then $\sigma$ is atomless with support $K$. Since $\sigma$ dominates
a positive multiple of each measure, $I_\sigma$ is infinite on
the union of their supports.
\end{proof}

\Needspace{8\baselineskip}
\begin{lemma}\label{aux:logproj}
Let $\mu$ be a finite positive measure carried by a bounded
Borel set in $\C^k$. For every complex linear form $\ell$ on $\C^k$,
$$
  (\ell_*\mu)_0\le \ell_*(\mu|_{F_\mu}).
$$
Identify $\ell$ with its coefficient vector in $\C^k$.
Equality holds outside a pluripolar cone. If $\mu$ has finite
logarithmic energy, so does $\ell_*\mu$ outside the same cone.
\end{lemma}
\begin{proof}
The inequality follows from Lemma~\ref{aux:logsplit} applied to
$\ell$. For the reverse inequality consider
$$
 J_\mu(\ell)=\iint_{z\ne w}\log
 \frac{|\ell(z-w)|}{\|z-w\|_\infty}\dd\mu(z)\dd\mu(w).
$$
Truncating the logarithm from below at $-j$ gives continuous
plurisubharmonic functions of $\ell$ decreasing to $J_\mu$.
On the unit torus in coefficient space the integrand is bounded
above by $\log k$. For fixed $z\ne w$, choose $l$ with
$|z_l-w_l|=\|z-w\|_\infty$. Averaging first in $\ell_l$ gives a
nonnegative mean by Jensen's formula, since
$$
       \frac1{2\pi}\int_0^{2\pi}\log|e^{it}+\xi|\,\dd t
           =\log^+|\xi|\qquad(\xi\in\C).
$$
Tonelli's theorem applied to $\log k$ minus the integrand shows
that $J_\mu$ is finite almost everywhere on the torus. Thus
$J_\mu$ is plurisubharmonic. Its pole set together with $\{0\}$
is a pluripolar cone by homogeneity of the linear forms.

Outside this cone the integrand is absolutely integrable off
the diagonal. There it agrees up to a bounded term with
$\log^+(1/|z-w|)-\log^+(1/|\ell(z-w)|)$ since the carrier is
bounded. At atoms both potentials are infinite. At all other
points the diagonal has zero mass in the inner integral. Hence
Fubini's theorem gives
$$
 z\in F_\mu\quad\Longleftrightarrow\quad\ell(z)\in F_{\ell_*\mu}
                 \qquad\text{for }\mu\text{-almost every }z.
$$
Taking images gives equality. For finite energy the diagonal is
$\mu\otimes\mu$-null, so integration of the same comparison
gives finite energy of $\ell_*\mu$.
\end{proof}

For relatively compact sets we use the capacity formula of
Bedford and Taylor \cite[Propositions~5.3, 6.4 and~6.5]{BT82}
in its hyperconvex form \cite[Proposition~2.17 and Theorem~2.20]{Lu15}
with $m=n$.
For the support of the measure we take $u=-1$ and $\tau=\ind_U$
in \cite[property~\textup{(4)} after Definition~4.2]{ACCH09}.
For the last limit in the proof we use
\cite[Theorem~2.4]{BT82} with fixed weight $1+h_U$.

\begin{lemma}\label{lem:open}
Let $U\subset\Omega$ be open and $\BTcap(U,\Omega)<\infty$.
Then $h_U\in\F$, $h_U=-1$ on $U$ and $\MA(h_U)$ is carried by
$\{h_U=-1\}$. If $U\Subset\Omega$, then $h_U\in\E_0$.
For every open $V\subset\Omega$, we have
\begin{equation}\label{eq:open}
 \int_\Omega(\ddc h_U)^n=\BTcap(U,\Omega),\qquad
 \MA(h_U)(V)\le\BTcap(U\cap V,\Omega).
\end{equation}
For compact $K\Subset\Omega$ we also have
$$
 \BTcap(K,\Omega)=\inf\{\BTcap(V,\Omega):K\subset V\Subset\Omega,\ V\text{ open}\}.
$$
\end{lemma}
\begin{proof}
The cited capacity formula gives the last assertion for compact
sets. For $U\Subset\Omega$ it gives finite mass, and the boundary
limit in Lu's Proposition~2.17 gives $h_U\in\E_0$.
In general, choose open sets $U_j\Subset U$ increasing to $U$. Since $U$ is
open, $h_U=-1$ on $U$, and $h_{U_j}\searrow h_U$ by the definition.
For each $j$ we have
$$
       \int_\Omega(\ddc h_{U_j})^n=\BTcap(U_j,\Omega),\qquad
       \supp_\Omega\MA(h_{U_j})\subset\overline{U_j}\subset U .
$$
Thus $\MA(h_{U_j})(V)\le\BTcap(U\cap V,\Omega)$ for every open $V$.
The masses increase to $\BTcap(U,\Omega)<\infty$. Hence
Lemma~\ref{lem:series} gives $h_U\in\F$ and convergence against
$C_b(\Omega)$. Testing against $1$ gives the mass formula.
For open $V$ we have $\MA(h_U)(V)\le\liminf_j\MA(h_{U_j})(V)$,
which proves~\eqref{eq:open}. Finally, weighted convergence gives
\begin{equation*}
        (1+h_U)\MA(h_U)=\lim_j(1+h_U)\MA(h_{U_j})=0 .\qedhere
\end{equation*}
\end{proof}

\Needspace{13\baselineskip}
For open $U\subset\Omega$, we define $h_{U,u}$ as in
Lemma~\ref{rem:subextend} and call it the \emph{sweeping of $u$
onto $\overline U$}. We use \cite[properties \textup{(2)} and
\textup{(4)} after Definition~4.2]{ACCH09} with $\tau=\ind_U$.
The assertions about $\E_0$ follow from Proposition~\ref{prop:basic}
and Lemma~\ref{lem:open} since $a h_U\le h_{U,u}$ if $u\ge-a$
on $U$ for some $a>0$.
\begin{lemma}\label{rem:sweep}
Let $u\in\E(\Omega)$ and let $U\subset\Omega$ be open. Then
$$
 h_{U,u}\in\E,\quad u\le h_{U,u},\quad h_{U,u}=u\text{ on }U,\quad
                 \supp_\Omega\MA(h_{U,u})\subset\overline U .
$$
If $u\in\F$ or $U\Subset\Omega$, then $h_{U,u}\in\F$.
If $u\in\E_0$, then $h_{U,u}\in\E_0$. When $U\Subset\Omega$ we have
$$
            h_{U,u}\in\E_0\quad\Longleftrightarrow\quad
                     u\text{ is bounded on }U .
$$
\end{lemma}

For $u(z)=\log\|z\|_\infty$ on $\D^2$ and a ball $U\Subset\D^2$
with $0\notin\overline U$, Lemma~\ref{lem:part} gives $u_U=0$
since $\MA(u)(U)=0$. The sweeping $h_{U,u}$ belongs to $\E_0$
and agrees with $u<0$ on $U$.

\subsection{Solvability in terms of relative capacity}\label{sec:test}
If $K\subset V\subset\Omega$,
with $K$ compact and $V$ open, finitely many rational balls give
$U\in\R$ with $K\subset U\subset\overline U\subset V$.

\Needspace{8\baselineskip}
For $u\in\F$, it follows from \cite[Corollary~2.5, (2.1), p.~63]{BGZ}
that $t^n\BTcap(\{u<-t\},\Omega)\to\mapol(u)(\Omega)$ as $t\to\infty$.
For $u\in\E$, we prove local bounds using the locality formula
in \cite[Theorem~4.1]{NP09}.

\begin{lemma}\label{lem:upper}
Let $u\in\E(\Omega)$ and let $t_j>0$ tend to infinity.
\begin{enumerate}
\item[\textup{(i)}] For every relatively compact Borel set $B\subset\Omega$,
\begin{align*}
 \mapol(u)(B^\circ)
 &\le\liminf_j t_j^n\BTcap(B\cap\{u<-t_j\},\Omega),\\
 \limsup_j t_j^n\BTcap(B\cap\{u\le-t_j\},\Omega)
 &\le\mapol(u)(\overline B).
\end{align*}
If $u\in\F$, both inequalities hold for every Borel set $B\subset\Omega$.
\item[\textup{(ii)}] Let $\mu^{(j)}$ and $\mu$ be positive Radon
measures with $\mu^{(j)}\to\mu$ weakly. Suppose
$\mu^{(j)}\le\MA(v_j)$, where $v_j\in\PSH(\Omega)$ and
$-r_j\le v_j\le0$ for some $r_j>0$. If $t_j/r_j\to a>0$ and
$\mu^{(j)}(\{u>-t_j\})\to0$, then $a^n\mu\le\mapol(u)$.
\end{enumerate}
\end{lemma}
\begin{proof}
For the lower bound in \textup{(i)}, use
$\max(u,-t_j-1)/(t_j+1)$ in the definition of capacity. Then
$$
 \int_{B^\circ\cap\{u\le-t_j-1\}}\MA(\max(u,-t_j-1))
       \le (t_j+1)^n\BTcap(B\cap\{u<-t_j\},\Omega).
$$
The lower bound follows from Lemma~\ref{aux:cut}\textup{(ii)}
since $B^\circ$ is open and $t_j/(t_j+1)\to1$.

For the upper bound fix $0<b<1/2$. Pass to a subsequence realizing
the upper limit and satisfying $bt_{j+1}>t_j$. Choose
$-1\le v_j\le0$ plurisubharmonic on $\Omega$ with
$$
 t_j^n\int_{B\cap\{u\le-t_j\}}\MA(v_j)
 \ge\min\{j,t_j^n\BTcap(B\cap\{u\le-t_j\},\Omega)\}-1/j .
$$
Locality on $\{u\le-t_j\}$ and $\{u>-bt_j\}$ gives
$$
 (1-2b)^nt_j^n\ind_{\{u\le-t_j\}}\MA(v_j)
 \le\MA\big(\max\{u,t_j((1-2b)v_j-b)\}\big)
             -\ind_{\{u>-bt_j\}}\MA(u).
$$
Since $-(1-b)t_j\le t_j((1-2b)v_j-b)\le-bt_j$ and
$bt_{j+1}>t_j$, the maximum decreases to $u$.
The right-hand side converges to $\MA(u)-\mareg(u)=\mapol(u)$
by Proposition~\ref{prop:basic} and~\eqref{eq:polar}. The convergence
holds against $C_c(\Omega)$ and, for $u\in\F$, against $C_b(\Omega)$
by~\eqref{eq:narrow}. Applying the upper bound for closed sets to
$\overline B$, compact in the first case, yields
$$
 (1-2b)^n\limsup_j t_j^n\BTcap(B\cap\{u\le-t_j\},\Omega)
                         \le\mapol(u)(\overline B).
$$
Let $b\downarrow0$.

For \textup{(ii)}, use $v_j/r_j$ in the definition of capacity.
For every open $U\Subset\Omega$,
$$
 \mu^{(j)}(U)\le r_j^n\BTcap(U\cap\{u\le-t_j\},\Omega)
                       +\mu^{(j)}(\{u>-t_j\}).
$$
Multiplying by $(t_j/r_j)^n$ and using
$\mu(U)\le\liminf_j\mu^{(j)}(U)$ and \textup{(i)}, we obtain
$a^n\mu(U)\le\mapol(u)(\overline U)$. The assertion follows by
shrinking $U$ to each compact set and using inner regularity.
\end{proof}

We say that $u_j\to u$ in capacity on $\Omega$ if
$\BTcap(\{|u_j-u|>\eps\},\Omega)\to0$ for every $\eps>0$,
omitting common poles from the sets in this formula.
We use the sublevel estimate of Benelkourchi, Jennane and Zeriahi
\cite[Lemma~4.4, (4.7)]{BJZ},
$$
      t^n\BTcap(\{u<-t\},\Omega)\le\int_\Omega(\ddc u)^n
                          \qquad(u\in\F,\ t>0).
$$

\begin{lemma}\label{aux:captop}
Suppose $u_j,v\in\F(\Omega)$, $\sup_j\int_\Omega(\ddc u_j)^n<\infty$
and every $L^1_{\rm loc}$ cluster point of $(u_j)$ is at most $v$.
Then $\BTcap(\{u_j>v+\eps\},\Omega)\to0$ for every $\eps>0$.
\end{lemma}
\begin{proof}
By Lemma~\ref{aux:tails}, $\limsup_j u_j\le\lim_j(\sup_{k\ge j}u_k)^*\le v$
pointwise.
For $a,\eps>0$, apply~\eqref{eq:xing} to $\max(v,-a)$ and
$\max(v,-a,u_j-\eps)$ and take the supremum over the test functions.
This gives
$$
 \eps^n\BTcap(\{u_j>\max(v,-a)+2\eps\},\Omega)
 \le n!\int_{\{u_j>\max(v,-a)+\eps\}}\MA(\max(v,-a)).
$$
The indicators on the right tend pointwise to zero and the measure
is finite. By dominated convergence and the sublevel estimate,
$$
 \limsup_j\BTcap(\{u_j>v+2\eps\},\Omega)
 \le\BTcap(\{v<-a\},\Omega)\le a^{-n}\int_\Omega(\ddc v)^n .
$$
Let $a\to\infty$.
\end{proof}

\Needspace{7\baselineskip}
\begin{proposition}\label{prop:limits}
Let $U_j\subset\Omega$ be open sets of finite capacity,
$t_j>0$, $t_j\to\infty$, and $t_jh_{U_j}\searrow u\in\E$.
Then $\MA(u)=\mapol(u)$ and
\begin{equation}\label{eq:limits}
 \MA(u)(B^\circ)\le\liminf_j t_j^n\BTcap(U_j\cap B,\Omega)
 \le\limsup_j t_j^n\BTcap(U_j\cap B,\Omega)\le\MA(u)(\overline B)
\end{equation}
for every relatively compact Borel set $B\subset\Omega$.
If $u\in\F$, the inequalities hold for every Borel set $B\subset\Omega$.
In this case, for any Borel set $A\subset\Omega$ put
$v_j=t_jh_{U_j\cap A}$. For every $\eps>0$ we have
$$
 \BTcap\big(\{v_j<u_{\overline A}-\eps\}
              \cup\{v_j>u_{A^\circ}+\eps\},\Omega\big)\longrightarrow0.
$$
If $\MA(u)(\partial A)=0$, then $v_j\to u_A$ in capacity on
$\Omega$ and in $L^n(\Omega)$.
\end{proposition}
\begin{proof}
By Lemma~\ref{lem:open}, $\MA(t_jh_{U_j})$ is carried by
$\{h_{U_j}=-1\}\subset\{u\le-t_j\}$. These measures converge weakly
to $\MA(u)$ by Proposition~\ref{prop:basic}. Since $-t_j\le t_jh_{U_j}\le0$,
Lemma~\ref{lem:upper}\textup{(ii)} with $r_j=t_j$ implies
$\MA(u)=\mapol(u)$. By inequality~\eqref{eq:open},
$$
 \MA(u)(B^\circ)\le\liminf_j\MA(t_jh_{U_j})(B^\circ)
                     \le\liminf_j t_j^n\BTcap(U_j\cap B,\Omega).
$$
The upper bound follows from $U_j\subset\{u\le-t_j\}$ and
Lemma~\ref{lem:upper}\textup{(i)}.

Suppose $u\in\F$. Then $u\in\Fp$ and $u\le t_jh_{U_j}\le v_j\le0$,
so $v_j\in\F$ with uniformly bounded masses by inequality~\eqref{eq:mass}.
For a relatively closed set $F\subset\Omega$ and $0<b<1$ put
$$
 F_j=\{z\in\Omega:\dist(z,F)<1/j,\ u_{F^c}(z)<-bt_j\}.
$$
By Lemma~\ref{lem:part}, $u_{F^c}\in\F$ and
$\MA(u_{F^c})=\ind_{F^c}\MA(u)$. The sublevel estimate gives
$\BTcap(F_j,\Omega)<\infty$. For fixed $r>0$, the set
$\{\dist(\cdot,F)<r\}$ contains $F_j$ for $j>1/r$.
Applying Lemma~\ref{lem:upper}\textup{(i)} to $u_{F^c}$ on this set, we obtain
$$
 \limsup_j(bt_j)^n\BTcap(F_j,\Omega)
       \le\MA(u)(\{0<\dist(\cdot,F)\le r\})\longrightarrow0
                                  \quad(r\downarrow0).
$$
By the mass formula~\eqref{eq:open}, $\int_\Omega\MA(t_jh_{F_j})\to0$.
Hence $t_jh_{F_j}\to0$ in capacity and in $L^n(\Omega)$ by the
sublevel estimate and inequality~\eqref{eq:Ln}.

On $U_j\cap F$ we have $u_F+u_{F^c}\le u\le-t_j$ by the identity
after~\eqref{eq:sand}. Hence either $u_F\le-(1-b)t_j$ or
$u_{F^c}<-bt_j$, in which case $h_{F_j}=-1$. Thus
$$
                \frac{u_F}{1-b}+t_jh_{F_j}\le-t_j
                                      \quad\text{on }U_j\cap F .
$$
Taking $F=\overline A$, we see that the left-hand side is at
most $v_j$ by the definition of $h_{U_j\cap A}$. Thus
$$
 \{v_j<u_F-\eps\}\subset
 \{t_jh_{F_j}<-\eps/2\}\cup\left\{u_F<-\frac{\eps(1-b)}{2b}\right\}.
$$
For fixed $b$ the capacity of the first set tends to zero as
$j\to\infty$. The capacity of the second tends to zero as
$b\downarrow0$ by the sublevel estimate.

For the upper bound, take $F=\Omega\setminus A^\circ$.
We have $v_j=-t_j$ on the open set $U_j\cap A^\circ$.
Together with the estimate on $U_j\cap F$, this gives
$$
             v_j+\frac{u_F}{1-b}+t_jh_{F_j}\le t_jh_{U_j},
$$
since the left-hand side is at most $-t_j$ on $U_j$.
Thus every $L^1_{\rm loc}$ cluster point $v$ of $(v_j)$ satisfies
$v+u_F/(1-b)\le u$ almost everywhere, hence everywhere.
Letting $b\downarrow0$ and using the identity after~\eqref{eq:sand},
we obtain $v\le P(u-u_F,0)=u_{A^\circ}$. The upper bound follows
from Lemma~\ref{aux:captop}.

If $\MA(u)(\partial A)=0$, then $u_{\overline A}=u_{A^\circ}=u_A$
by Lemma~\ref{lem:part}. Hence $v_j\to u_A$ in capacity on $\Omega$.
The test function $|z|^2/a-1$ with $a$ as in estimate~\eqref{eq:Ln}
gives convergence in volume. Since $|v_j-u_A|\le-u\in L^n$, we also have
convergence in $L^n(\Omega)$.
\end{proof}

The boundary hypothesis is essential. On the unit ball
$\mathbb B\subset\C^n$ let $u=\log|z|$, $t_j=2^{j^2}\log 2$ and
$U_j=\{u<-t_j\}$. Comparison on complex lines through $0$ gives
$t_jh_{U_j}=\max(u,-t_j)$. For
$$
             A=\bigcup_{k\ge1}(U_{2k}\setminus\overline U_{2k+1})
$$
we have $0\in\partial A$ and $\MA(u)=\delta_0^{(n)}$. For even $j$,
$U_j\cap A$ contains a shell adjacent to $\partial U_j$, so the
maximum principle gives $h_{U_j\cap A}=h_{U_j}$. For odd $j$,
$U_j\cap A=U_{j+1}\cap A$, hence $h_{U_j\cap A}=h_{U_{j+1}}$.
Since $t_j/t_{j+1}\to0$, the even and odd subsequences of $v_j$
converge in $L^n(\mathbb B)$ to $u$ and $0$, respectively.
It follows from~\eqref{eq:open} that the capacity ratios
$\BTcap(U_j\cap A,\mathbb B)/\BTcap(U_j,\mathbb B)$ tend to $1$
and $0$, respectively.

\begin{lemma}\label{aux:opencomparison}
Let $D$ be open in a Euclidean space and let $\mu,\sigma$
be positive Radon measures on $D$. Suppose
$L:\R(D)\to[0,\infty)$ satisfies
$\sigma(V)\le L(V)\le\sigma(\overline V)$ for every $V\in\R(D)$. Then
$$
 \sup_{V\in\R(D)}\big(\mu(V)-L(V)\big)
 =\sup_{K\subset D\ {\rm compact}}\big(\mu(K)-\sigma(K)\big).
$$
For finite measures the common value is $(\mu-\sigma)^+(D)$,
where $(\mu-\sigma)^+$ denotes the positive part of $\mu-\sigma$.
For arbitrary total masses, $\mu\le\sigma$ if
$\mu(B)\le\sigma(\overline B)$ for every ball $B=B(x,2^{-k})\Subset D$
with rational center and $k\ge1$.
\end{lemma}
\begin{proof}
For $V\in\R(D)$ choose compact sets $K_j\uparrow V$. Then
$\mu(V)-L(V)\le\mu(V)-\sigma(V)=\lim_j(\mu(K_j)-\sigma(K_j))$.
Conversely, for compact $K\subset D$ choose $V_j\in\R(D)$ with
$K\subset V_j$ and $\overline V_j\searrow K$. Both measures are
finite on $\overline V_1$, so $\mu(V_j)-L(V_j)\to\mu(K)-\sigma(K)$.
For finite measures use inner regularity on a positive set of a
Hahn decomposition.

Fix $r=2^{-k}$. Where $\overline B(x,r)\subset D$, the functions
$x\mapsto\mu(B(x,r))$ and $x\mapsto\sigma(\overline B(x,r))$ are
lower and upper semicontinuous, respectively. Thus the inequality
extends to all such centers. For $0\le f\in C_c(D)$ and large $k$,
integrate against $f(x)\,dx$. Since spheres have Lebesgue measure zero,
Fubini gives $\int f_r\dd\mu\le\int f_r\dd\sigma$ for the ball averages
$f_r$ of $f$. They converge uniformly to $f$ with common compact support,
so $\mu\le\sigma$.
\end{proof}

\Needspace{10\baselineskip}
Part \textup{(i)} below also holds for $n=1$ when $\Omega=\D$.

\begin{lemma}\label{lem:approx}
\begin{enumerate}
\item[\textup{(i)}] Let $0\ne u\in\Fp(\Omega)$ and let $D\subset\Omega$
be open with $\MA(u)(\Omega\setminus D)=0$. For all sufficiently large
$t$ one can choose nonempty $U_t\in\R$ with
$\overline U_t\subset D\cap\{u<-t\}$ and $u\le th_{U_t}$ such that
$$
 th_{U_t}\longrightarrow u\quad\text{in }L^n(\Omega),\qquad
 t^n\BTcap(U_t,\Omega)\longrightarrow\int_\Omega(\ddc u)^n .
$$
\item[\textup{(ii)}] Let $u\in\E(\Omega)$ and let $D_j\subset\Omega$
be open sets such that $\mapol(u)$-almost every point belongs to
all but finitely many $D_j$. There exist $U_j\in\R$ and
$0<t_j\uparrow\infty$ such that
$$
 \overline U_j\subset D_j,\qquad
 t_{j+1}h_{U_{j+1}}<-t_j\ \text{on }\overline U_j,\qquad
 t_jh_{U_j}\searrow u_\Omega .
$$
If $\mapol(u)\ne0$, then $U_j\ne\varnothing$ for all large $j$.
\end{enumerate}
\end{lemma}
\begin{proof}
For \textup{(i)}, put $v_t=\frac{t}{t+1}\max(u,-t-1)$.
Since $D$ is open and carries $\MA(u)=\mapol(u)$, Lemma~\ref{aux:cut}\textup{(ii)}
gives
$$
 \MA(v_t)(D\cap\{u\le-t-1\})\longrightarrow\int_\Omega(\ddc u)^n>0 .
$$
As the total masses have the same limit, inner regularity gives
$U_t\in\R$ with $\overline U_t\subset D\cap\{u<-t\}$ and
$\MA(v_t)(\Omega\setminus U_t)\to0$. By extremality $u\le th_{U_t}$.
Testing capacity with $v_t/t$ and using~\eqref{eq:open} and~\eqref{eq:mass}, we obtain
$$
 \MA(v_t)(U_t)\le t^n\BTcap(U_t,\Omega)\le\int_\Omega(\ddc u)^n .
$$
On $U_t$ we have $th_{U_t}=-t\le v_t$. The estimate after~\eqref{eq:xing} gives
$\|(th_{U_t}-v_t)_+\|_{L^n}^n\le c_\Omega\MA(v_t)(\Omega\setminus U_t)\to0$.
Since $0\le th_{U_t}-u\le(th_{U_t}-v_t)_++v_t-u$ and $v_t\searrow u$
in $L^n$ by~\eqref{eq:Ln} and dominated convergence, \textup{(i)} follows.

For \textup{(ii)}, put $\mu=\mapol(u)$ and take a compact exhaustion
$(K_j)$ of $\Omega$. Set $A_j=K_j\cap\bigcap_{k\ge j}D_k$.
The sets $A_j$ increase to a set carrying $\mu$. By~\eqref{eq:weight},
Lemma~\ref{lem:part} and Proposition~\ref{prop:basic},
$$
 \Fp\ni u_{A_j}\searrow v\ge u_\Omega,\qquad
 \MA(v)=\lim_j\ind_{A_j}\mu=\mu .
$$
Since $v\ge u$ and $\mapol(v)=\mu$, taking pluripolar parts in the
inequality preceding~\eqref{eq:sand} gives
$\mapol(P(u-v,0))+\mu\le\mu$. On each compact set $\mu$ is finite,
so $\mapol(P(u-v,0))=0$. Lemma~\ref{aux:zero} with error terms
$0$ and $P(u-v,0)$ gives $v\le v_\Omega=u_\Omega$.

When $\mu(A_j)=0$, take $U_j=\varnothing$ since $u_{A_j}=0$.
Otherwise apply \textup{(i)} to $u_{A_j}$ with $D=D_j$, which
carries $\ind_{A_j}\mu$. Choose $0<t_j\uparrow\infty$ and $U_j\in\R$
successively so that
$$
 \overline U_j\subset D_j\cap\{u_{A_j}<-t_j\},\qquad
 \|t_jh_{U_j}-u_{A_j}\|_{L^n}<1/j .
$$
 Since $u_{A_{j+1}}\le u_{A_j}<-t_j$ on $\overline U_j$,
Hartogs' lemma allows us to require $t_{j+1}h_{U_{j+1}}<-t_j$ there.
Thus $t_jh_{U_j}$ decreases by extremality and its $L^1_{\rm loc}$
limit is $u_\Omega$.
\end{proof}

For nonempty $U,V\in\R$, the comparison coefficient satisfies
\begin{equation}\label{eq:scale}
 a_{U,V}=\max\{a\ge0:\tilde h_V\le a\tilde h_U
                                     \text{ on }\Omega\}.
\end{equation}
By extremality it suffices to test the inequality on $U$, where $h_U=-1$.
Since $h_V<0$ on $\overline U$ and both normalized functions have
unit mass, Definition~\ref{def:sequence} and~\eqref{eq:mass} give $0<a_{U,V}\le1$.

If $0<c_j\le1$ and $c_j\tilde h_{U_j}$ decreases, then
$c_j\le a_{U_j,U_{j+1}}c_{j+1}$ by~\eqref{eq:scale}. Iteration gives
$c_j\le\prod_{k\ge j}a_{U_k,U_{k+1}}$. Thus for an admissible
sequence the tail products are the largest such weights.

\begin{proof}[Proof of Theorem~\ref{thm:test}]
Lemma~\ref{lem:ac} and $\F\subset\E$ give the equivalence of
\textup{(i)} and \textup{(ii)}. For any admissible $\A$, formula~\eqref{eq:scale}
and Lemma~\ref{lem:series} give $b_j\tilde h_{U_j}\searrow u_\A\in\F$
with masses $b_j^n\uparrow1$. Since $b_j\BTcap(U_j,\Omega)^{-1/n}\to\infty$,
Proposition~\ref{prop:limits} gives $u_\A\in\Fp$. For $V\in\R$,
the bounds in~\eqref{eq:limits} place $L_\A(V)$ between
$\MA(u_\A)(V)$ and $\MA(u_\A)(\overline V)$ since $b_j\to1$.
If~\eqref{eq:criterion} holds for the balls in Lemma~\ref{aux:opencomparison},
that lemma gives $\mu\le\mu(\Omega)\MA(u_\A)$, hence equality by the masses.
This equality gives~\eqref{eq:criterion} for all $V\in\R$ by the lower bound
and proves~\eqref{eq:recovery}. For $\mu(\partial B)=0$ the bounds
coincide, giving~\eqref{eq:boundary}.

Conversely, let $u\in\F(\mu)$. Then $u\in\Fp$ and $u_\Omega=u$ by
Lemma~\ref{lem:part}. Take $U_j,t_j$ as in Lemma~\ref{lem:approx}\textup{(ii)}.
By~\eqref{eq:open} and~\eqref{eq:narrow},
$$
 t_j^n\BTcap(U_j,\Omega)=\int_\Omega(\ddc(t_jh_{U_j}))^n\nearrow\mu(\Omega).
$$
Thus $\BTcap(U_j,\Omega)\to0$. For all large $j$, $U_j\ne\varnothing$.
On this tail take $c_j=t_j(\BTcap(U_j,\Omega)/\mu(\Omega))^{1/n}\uparrow1$.
Since $c_j\tilde h_{U_j}=\mu(\Omega)^{-1/n}t_jh_{U_j}$ decreases,
the tail products are positive. Replacing any empty initial sets
by nonempty $U_j\in\R$ with $\overline U_j\subset D_j$ gives an
admissible $\A$. As $b_j/c_j\to1$, we have
$\mu(\Omega)^{1/n}u_\A=u$. Thus \textup{(iii)} holds and every
solution in $\F$ is recovered.
\end{proof}

\begin{proposition}\label{prop:equiv}
Let $\A=(U_j)$ and $\A'=(U'_k)$ be admissible sequences
of open sets. Then
\begin{equation}\label{eq:equiv}
 \lim_{j\to\infty}\lim_{k\to\infty}a_{U_j,U'_k}
              =\max\{a\ge0:u_{\A'}\le a u_\A\}.
\end{equation}
The limit is one if and only if $u_\A=u_{\A'}$.
\end{proposition}
\begin{proof}
For nonempty $U\in\R$ and $v\in\PSH^-(\Omega)$, we have
$\sup_U v=\max_{\overline U}v$. Indeed, $U$ has positive lower volume
density at every boundary point, so a larger boundary value would
contradict upper semicontinuity and the submean inequality.

Let $b_j,b'_k$ be the respective tail products. For fixed $j$,
$b'_k\tilde h_{U'_k}\searrow u_{\A'}$, so the maxima on $\overline U_j$
decrease to the maximum of $u_{\A'}$ there by compactness.
Since $b'_k\to1$, Definition~\ref{def:sequence} and extremality give
$$
 \lim_k a_{U_j,U'_k}
 =-\BTcap(U_j,\Omega)^{1/n}\max_{\overline U_j}u_{\A'}
 =\max\{a\ge0:u_{\A'}\le a\tilde h_{U_j}\}.
$$
Dividing by $b_j$ gives the right endpoint of the closed interval
$\{a\ge0:u_{\A'}\le ab_j\tilde h_{U_j}\}$. These intervals decrease
to $\{a\ge0:u_{\A'}\le au_\A\}$ since $b_j\tilde h_{U_j}\searrow u_\A$.
As $b_j\to1$, this proves~\eqref{eq:equiv}.

If the limit is one, then $u_{\A'}\le u_\A$. Since both functions
belong to $\Fp$, \eqref{eq:ord} gives $\MA(u_\A)\le\MA(u_{\A'})$.
The measures have unit mass, hence coincide. Ordered comparison
gives $u_\A=u_{\A'}$. The converse follows from~\eqref{eq:equiv}.
\end{proof}

The order of the limits matters. For fixed $k$,
$a_{U_j,U'_k}\le(\BTcap(U_j,\Omega)/\BTcap(U'_k,\Omega))^{1/n}\to0$.
The diagonal can also give zero for equal potentials. On $\mathbb B$,
comparison on complex lines and Lemma~\ref{aux:cut}\textup{(ii)} give
$\tilde h_{B(0,2^{-l})}=\max(\log|z|,-l\log2)$.
Thus $U_j=B(0,2^{-j^2})$ and $U'_j=B(0,2^{-j})$ both give
$\log|z|$, but $a_{U_j,U'_j}=1/j\to0$.

For every finite positive measure $\mu$ and $u\in\F$,
Theorem~\ref{thm:split} gives $\mu_2\perp(\mu_1+\MA(u))$. Hence
$$
 (\mu-\MA(u))^+=\mu_2+(\mu_1-\MA(u))^+,\qquad
 |\mu-\MA(u)|=\mu_2+|\mu_1-\MA(u)|,
$$
where $|\cdot|$ denotes total variation.

\Needspace{7\baselineskip}
\begin{proof}[Proof of Corollary~\ref{cor:minimal}]
For any admissible $\A$, applying~\eqref{eq:limits} to
$b_j\tilde h_{U_j}$ as in Theorem~\ref{thm:test} gives
\begin{equation}\label{eq:sandwich}
 \MA(u_\A)(B^\circ)\le L_\A(B)\le\MA(u_\A)(\overline B)
                    \qquad(B\subset\Omega\text{ Borel}).
\end{equation}
Multiplying~\eqref{eq:sandwich} by $\mu(\Omega)$ and applying
Lemma~\ref{aux:opencomparison}, we obtain
\begin{equation}\label{eq:positivepart}
 \sup_{V\in\R}\big(\mu(V)-\mu(\Omega)L_\A(V)\big)
            =\big(\mu-\mu(\Omega)\MA(u_\A)\big)^+(\Omega).
\end{equation}
By the decomposition of the positive part above, the right-hand side
is at least $\mu_2(\Omega)=r_\F(\mu)$, with equality precisely when
$\mu(\Omega)\MA(u_\A)\ge\mu_1$.

Choose $z\in\liminf_j D_j$. By Corollary~\ref{cor:glue}\textup{(i)}
and the observation after Proposition~\ref{prop:positive},
$\mu_1+\mu_2(\Omega)\delta_z$ is solvable. It has mass $\mu(\Omega)$
and is carried by a pluripolar subset of $\liminf_j D_j$.
Theorem~\ref{thm:test} therefore gives an admissible $\A$ with
$\mu(\Omega)\MA(u_\A)=\mu_1+\mu_2(\Omega)\delta_z$, attaining the minimum.
\end{proof}

\Needspace{7\baselineskip}
\begin{corollary}\label{cor:tv}
For every finite positive measure $\mu$ on $\Omega$ and $a\ge0$,
$$
 \min_{\substack{u\in\F(\Omega)\\\int_\Omega(\ddc u)^n=a}}
   |\mu-\MA(u)|(\Omega)=\mu_2(\Omega)+|\mu_1(\Omega)-a|.
$$
A function of mass $a$ attains the minimum if and only if
$\MA(u)\le\mu_1$ or $\MA(u)\ge\mu_1$.
For $a=\mu(\Omega)$ the minimum is $2r_\F(\mu)$.
\end{corollary}
\begin{proof}
By the total variation identity above, it remains to minimize
$|\mu_1-\MA(u)|(\Omega)$. This is at least $|\mu_1(\Omega)-a|$,
with equality exactly when $\mu_1-\MA(u)$ has constant sign.
For $a=0$ take $u=0$. For $a>0$, scale a solution for $\mu_1$ to mass
$a$ if $\mu_1\ne0$. If $\mu_1=0$, take $\MA(u)=a\delta_z$ for any $z\in\Omega$.
\end{proof}

\Needspace{11\baselineskip}
\begin{proposition}\label{prop:fibertest}
Let $\mu=\delta_{z_0}^{(m)}\otimes\sigma$, where $1\le m<n$,
$z_0\in\pi'(\Omega)$ and $\sigma$ is a nonzero finite positive
measure on $\Omega_{z_0}$. For the neighborhoods $D_j$ of the
fiber $z'=z_0$ specified before~\eqref{eq:fibertest}, we have
\begin{equation}\label{eq:fibermin}
 r_{\F}(\mu)
 =\min_{\A}\ \sup_{V\in\R(\Omega_{z_0})}
       \big(\sigma(V)-\sigma(\Omega_{z_0})L_\A((\pi'')^{-1}V)\big),
\end{equation}
where $\A$ ranges over all admissible sequences for $(D_j)$.
For each such $\A$, conditions~\eqref{eq:fibertest} and~\eqref{eq:criterion}
are equivalent. In particular, $\F(\mu)\ne\varnothing$ if and only if
some $\A$ satisfies~\eqref{eq:fibertest}.
\end{proposition}

\begin{proof}
Fix an admissible $\A=(U_j)$. Since $U_j\subset D_l$ for $j\ge l$,
applying~\eqref{eq:sandwich} to $\Omega\setminus\overline D_l$ shows that
$\MA(u_\A)$ is carried by $\bigcap_l\overline D_l=\{z'=z_0\}$ in $\Omega$.
Write $\MA(u_\A)=\delta_{z_0}^{(m)}\otimes\nu$. Applying~\eqref{eq:sandwich}
to the open cylinders gives
$$
 \nu(V)\le L_\A((\pi'')^{-1}V)\le\nu(\overline V)
 \qquad(V\in\R(\Omega_{z_0})).
$$
By Lemma~\ref{aux:opencomparison}, the supremum in~\eqref{eq:fibermin} equals
$$
 (\sigma-\sigma(\Omega_{z_0})\nu)^+(\Omega_{z_0})
 =(\mu-\mu(\Omega)\MA(u_\A))^+(\Omega),
$$
since the fiber is identified with $\Omega_{z_0}$.
Thus the two suprema in~\eqref{eq:fibermin} and~\eqref{eq:minimum}
agree by~\eqref{eq:positivepart}. Taking minima proves~\eqref{eq:fibermin}.
Each condition says that the common supremum is zero.
Testing~\eqref{eq:fibertest} on the balls in Lemma~\ref{aux:opencomparison}
already gives
$\sigma\le\sigma(\Omega_{z_0})\nu$, hence equality since $\nu$ has unit mass.
The last assertion follows from Theorem~\ref{thm:test}.
\end{proof}

By Lemma~\ref{lem:part}, $\MA(u_\Omega)=\mapol(u)$ for $u\in\E$.
The proof of Lemma~\ref{lem:approx}\textup{(ii)} also gives $(u_\Omega)_\Omega=u_\Omega$.

\Needspace{17\baselineskip}
\begin{theorem}\label{thm:radon}
Let $\mu$ be a positive Radon measure carried by a Borel pluripolar
set in $\Omega$. Let $D_j\subset\Omega$ be open sets such that $\mu$-almost
every point belongs to all but finitely many $D_j$.
Then $\E(\mu)\ne\varnothing$ if and only
if there exist $U_j\in\R$ and $0<t_j\uparrow\infty$ such that
$$
 \overline U_j\subset D_j,\qquad
 t_{j+1}h_{U_{j+1}}\le-t_j\quad\text{on }U_j
$$
and, for every $V\in\R$,
\begin{equation}\label{eq:local}
 \mu(V)\le\liminf_j t_j^n\BTcap(U_j\cap V,\Omega),\qquad
 \sup_j \int_\Omega(\ddc h_{V,t_j h_{U_j}})^n<\infty.
\end{equation}
For each such choice, $t_jh_{U_j}$ decreases to a function
$v\in\E$ with $\MA(v)\ge\mu$. We have $\MA(v)=\mu$ if and only if
$$
     \limsup_j t_j^n\BTcap(U_j\cap V,\Omega)\le\mu(\overline V)
                                         \qquad(V\in\R).
$$
For every $u\in\E(\mu)$ we can choose the sequence so that
$v=u_\Omega$. In this case $t_j^n\BTcap(U_j\cap B,\Omega)\to\mu(B)$
for each relatively compact Borel set $B$ with $\mu(\partial B)=0$.
\end{theorem}
\begin{proof}
Given $u\in\E(\mu)$, we have $\mapol(u)=\MA(u)=\mu$.
Lemma~\ref{lem:approx}\textup{(ii)} gives $U_j,t_j$ with
$t_jh_{U_j}\searrow u_\Omega\ge u$. Since $\MA(u_\Omega)=\mu$,
both capacity bounds and the limit for $B$ follow from~\eqref{eq:limits}.
For $V\in\R$, Lemma~\ref{rem:sweep} gives
$h_{V,t_jh_{U_j}}\ge h_{V,u}\in\F$, so~\eqref{eq:mass} gives the
mass bound in~\eqref{eq:local}.

Conversely, the inequality on $U_j$ implies by extremality that
$t_{j+1}h_{U_{j+1}}\le t_jh_{U_j}$ on $\Omega$. Let $v$ be the limit.
For each $V\in\R$, the sweepings $h_{V,t_j h_{U_j}}$ decrease
and have uniformly bounded mass by condition~\eqref{eq:local}.
Their limit belongs to $\F$ by Lemma~\ref{lem:series} and equals $v$
on $V$ by Lemma~\ref{rem:sweep}. Every relatively compact open subset
of $\Omega$ lies in some such $V$, so $v\in\E$ by
Definition~\ref{def:cegrell}\textup{(iv)}.

For each $V\in\R$, condition~\eqref{eq:local} and the upper bound
in~\eqref{eq:limits} give $\mu(V)\le\MA(v)(\overline V)$.
Thus $\mu\le\MA(v)$ by Lemma~\ref{aux:opencomparison}, and
Theorem~\ref{thm:sub} gives a solution in $\E$.
Under the additional upper bound, the lower bound in~\eqref{eq:limits}
gives $\MA(v)(V)\le\mu(\overline V)$. Applying Lemma~\ref{aux:opencomparison}
again yields $\MA(v)\le\mu$. The converse follows from
Proposition~\ref{prop:limits}.
\end{proof}

The limit $u_\Omega$ may differ from $u\in\E(\mu)$ even for finite
$\mu$. On $\D^n$, take $u=\log\|z\|_\infty-1$. Proposition~\ref{prop:positive}
and Lemma~\ref{lem:part} give $\MA(u)=\delta_0^{(n)}$ and
$u_\Omega=u+1$.

The upper bound in Theorem~\ref{thm:radon} is essential. For
$D_j=\Omega$ and distinct $z_0,z_1\in\Omega$, a sequence recovering
$\delta_{z_0}+\delta_{z_1}$ also satisfies~\eqref{eq:local} for
$\delta_{z_0}$.

\subsection{Analytic discs and the capacity graph}\label{sec:discs}
Throughout this subsection we write $\BTcap(B)=\BTcap(B,\Omega)$.
For open $V\subset\Omega$, $-\ind_V$ is upper semicontinuous with
largest plurisubharmonic minorant $h_V$. Poletsky's formula
\cite{Poletsky91} gives
$$
 h_V(z)=-\sup_{f(0)=z}\frac1{2\pi}\int_0^{2\pi}
                 \ind_V(f(e^{\mathrm i t}))\dd t,
$$
where $f$ maps a neighborhood of $\overline\D$ holomorphically into $\Omega$.
Since $V$ is open, Fatou's lemma applied to $\ind_V(f(re^{\mathrm i t}))$
as $r\uparrow1$ gives the same supremum for the discs of
Definition~\ref{def:discs}. Thus
\begin{equation}\label{disc:poisson}
              \mathcal D_a(V)=\{h_V<-a\},\qquad 0<a<1.
\end{equation}

\Needspace{11\baselineskip}
The mass identity in~\eqref{disc:trunc} follows from
Benelkourchi, Guedj and Zeriahi \cite[Corollary~2.5, (2.1)--(2.2)]{BGZ}.

\begin{lemma}\label{disc:level}
Let $u\in\F$ and $a>0$. If $\MA(u)$ is carried by $\{u<-a\}$, then
\begin{equation}\label{disc:trunc}
 a h_{\{u<-a\}}=\max(u,-a),\qquad
 a^n\BTcap(\{u<-a\})=\int_\Omega(\ddc u)^n.
\end{equation}
For every open $V\subset\Omega$ and $0<a,b<1$, we have
\begin{equation}\label{disc:semi}
 h_{\mathcal D_a(V)}=\max(h_V/a,-1),\quad
 \BTcap(\mathcal D_a(V))=a^{-n}\BTcap(V),\quad
 \mathcal D_b(\mathcal D_a(V))=\mathcal D_{ab}(V).
\end{equation}
\end{lemma}
\begin{proof}
Put $V=\{u<-a\}$. The mass identity and Lemma~\ref{lem:open}
give $h_V\in\F$. By extremality $\max(u,-a)\le ah_V$.
For $t>a$, we have $th_V=-t$ on $V$, while
$\MA(\max(u,-t))=\MA(u)=0$ on $\Omega\setminus V\subset\{u>-t\}$
by locality. The positive part estimate after~\eqref{eq:xing}
therefore gives $th_V\le\max(u,-t)$ almost everywhere, hence
everywhere. Let $t\downarrow a$.

If $\BTcap(V)<\infty$, then $\MA(h_V)$ is carried by $\{h_V=-1\}$
by Lemma~\ref{lem:open}. Applying~\eqref{disc:trunc} to $h_V$ gives
the first two identities in~\eqref{disc:semi} by~\eqref{disc:poisson}.
For arbitrary open $V$, take open $V_j\Subset V$ increasing to $V$.
Then $h_{V_j}\searrow h_V$, so $\mathcal D_a(V_j)\nearrow\mathcal D_a(V)$
by~\eqref{disc:poisson}. Thus $h_{\mathcal D_a(V_j)}\searrow h_{\mathcal D_a(V)}$,
and both capacities converge by continuity from below.
Finally, $\max(h_V/a,-1)<-b$ exactly when $h_V<-ab$,
which proves the last identity by~\eqref{disc:poisson}.
\end{proof}

\begin{proof}[Proof of Theorem~\ref{disc:main}]
For $u\in\Fp$, \eqref{disc:trunc} gives
$2^jh_{V_j}=\max(u,-2^j)\searrow u$ and $\BTcap(V_0)<\infty$
for $V_j=\{u<-2^j\}$. By~\eqref{disc:poisson},
$\mathcal D_{1/2}(V_{j+1})=V_j$. This proves admissibility and injectivity.

Conversely, let $\mathcal V=(V_j)_{j\ge0}$ be admissible.
Iterating~\eqref{disc:semi} gives, for $l>j$,
$$
 2^jh_{V_j}=\max(2^lh_{V_l},-2^j),\qquad
 2^{jn}\BTcap(V_j)=\BTcap(V_0)<\infty.
$$
By~\eqref{eq:open}, Lemma~\ref{lem:series} and
Proposition~\ref{prop:limits}, $2^jh_{V_j}\searrow u\in\Fp$.
Letting $l\to\infty$ gives $2^jh_{V_j}=\max(u,-2^j)$, whence
$V_j=\{2^{j+1}h_{V_{j+1}}<-2^j\}=\{u<-2^j\}$.

Fix $K\Subset\Omega$ compact and $a>0$. We claim that
$$
      \{u_K<-a\}\subset L_a(\mathcal V,K)\subset\{u_K\le-a\}.
$$
The boundaries $\partial K_r$ are pairwise disjoint, so we can
test~\eqref{disc:fixed} along a sequence $r\downarrow0$ with
$\MA(u)(\partial K_r)=0$. By~\eqref{eq:weight}, $u_{K_r}\le u_K$.
Proposition~\ref{prop:limits} and the estimate after~\eqref{eq:xing} give
$$
 2^jh_{V_j\cap K_r}\xrightarrow[j\to\infty]{L^n}u_{K_r},\qquad
 \|u_{K_r}-u_K\|_{L^n}^n\le c_\Omega\MA(u)(K_r\setminus K)
                       \xrightarrow[r\downarrow0]{}0 .
$$

If $B\Subset\{u_K<-a\}$ is a ball, then $u_{K_r}<-a$ on $\overline B$.
For each such $r$, Hartogs' lemma and~\eqref{disc:poisson}
give~\eqref{disc:fixed}. Conversely, on any ball satisfying
\eqref{disc:fixed}, we have $2^jh_{V_j\cap K_r}<-a$ for all large $j$.
Letting first $j\to\infty$ and then $r\downarrow0$ gives $u_K\le-a$
almost everywhere on the ball, hence everywhere by the submean inequality.

The inclusions and~\eqref{disc:trunc} give
$$
 \max(u_K,-a)\le a h_{L_a(\mathcal V,K)}
        \le a h_{\{u_K<-a\}}=\max(u_K,-a).
$$
Since $L_a(\mathcal V,K)\subset\{u_K<-a/2\}$ has finite capacity,
\eqref{eq:open} and~\eqref{disc:trunc} give
$a^n\BTcap(L_a(\mathcal V,K))=\MA(u)(K)$.
For $b>a$, \eqref{disc:poisson} now yields
$\mathcal D_{a/b}(L_b(\mathcal V,K))=\{u_K<-a\}$.

If $\mu$ is solvable, take $u\in\F(\mu_p)$ by Lemma~\ref{lem:ac}.
Its sequence satisfies both tests by~\eqref{disc:mass}. Conversely,
the ball inequalities give $\mu_p\le\MA(u)$ by~\eqref{disc:mass}
and Lemma~\ref{aux:opencomparison}. Thus $\mu_2=0$ by
Theorem~\ref{thm:split}, since $\mu_2\le\mu_p$ and $\mu_2\perp\MA(u)$.

If $\mu_2\ne0$, take any admissible $\mathcal V$ with potential $u$
and any open $V$ meeting $\supp_\Omega\mu_2$. By Section~\ref{sec:introsplit},
$\mu_2\le\mu_p$, and by Theorem~\ref{thm:split}, $\mu_2$ is singular
to both $\MA(u)$ and $\mu_1$. Thus some Borel pluripolar $A\subset V$ has
$\mu_2(A)>0$ and $\MA(u)(A)=\mu_1(A)=0$.

In each real coordinate remove a countable dense family of
$\mu_2$-null levels. Take a compact $F$ of positive $\mu_2$-measure
in the remainder of $A$ and put $K=\supp(\ind_F\mu_2)$.
Boxes with endpoints at the removed levels give a clopen basis
on $K$. By the point mass construction after
Proposition~\ref{prop:positive}, $\mu_2$ has no atoms. Hence $K$
has no isolated points and is a Cantor set
with $\mu(K)=\mu_2(F)>0$, whereas
$L_1(\mathcal V,K)=\varnothing$ by~\eqref{disc:mass}.
\end{proof}

\begin{corollary}\label{disc:obstruction}
Let $\mu$ be a finite positive measure on $\Omega$. For every Borel
set $A\subset\Omega$ we have
$$
 \mu_2(A)=\min_{\mathcal V}\sup_{V\in\R}
 \big(\mu_p(A\cap V)-\BTcap(L_1(\mathcal V,\overline V))\big),
$$
where $\mathcal V$ ranges over the admissible disc sequences.
The sequence of $u\in\Fp$ minimizes for $A=\Omega$ if and only if
$(\mu_1)_p\le\MA(u)$, in which case it minimizes for every $A$.

For every admissible $\mathcal V$ with potential $u$,
$$
 \supp_\Omega\mu_2\subset
 \overline{\bigcup\{\supp(\ind_K\mu):K\Subset\Omega
   \text{ compact pluripolar},\ L_1(\mathcal V,K)=\varnothing\}}^{\,\Omega}.
$$
Equality holds whenever $(\mu_1)_p\le\MA(u)$. Thus the obstruction
set is the intersection of the sets on the right over all admissible
sequences. The same holds if the union is restricted to pluripolar
Cantor sets.
\end{corollary}
\begin{proof}
For the sequence of $u\in\Fp$, \eqref{disc:mass} and
Lemma~\ref{aux:opencomparison} identify the supremum with
$$
 (\ind_A\mu_p-\MA(u))^+(\Omega)
 =\mu_2(A)+(\ind_A(\mu_1)_p-\MA(u))^+(\Omega),
$$
since $\mu_p=(\mu_1)_p+\mu_2$ and $\mu_2\perp\MA(u)$ by
Theorem~\ref{thm:split} and Section~\ref{sec:introsplit}.
Lemma~\ref{lem:ac} allows us to take $\MA(u)=(\mu_1)_p$.
This proves the formula and the assertion about minimizers.

The Cantor sets constructed in the proof of Theorem~\ref{disc:main}
give the inclusion. If $(\mu_1)_p\le\MA(u)$, then for every $K$ in the union,
$\mu_1(K)=(\mu_1)_p(K)\le\MA(u)(K)=0$ by~\eqref{disc:mass}.
Hence $\ind_K\mu=\ind_K\mu_2$, proving equality.
\end{proof}

Write $\sigma=(\mu_p)_1=(\mu_1)_p$ as in Section~\ref{sec:introsplit}.
For $u\in\Fp$, $\MA(u)\le\mu$ is equivalent to $\MA(u)\le\sigma$
by Theorem~\ref{thm:split}. Since $\mu_p=\sigma+\mu_2$ and
$\F(\sigma)\subset\Fp$, we have
$$
 \|\mu\|_{\Fp}=\|\mu_p\|_{\F}=\sigma(\Omega),\qquad
 r_{\Fp}(\mu)=\mu_0(\Omega)+r_{\F}(\mu).
$$

Paths start at level one, and $V_m$ may be empty.
The \emph{potential} of an infinite path
$\Gamma=((m,j_m,V_m))_{m\ge1}$ is $u_\Gamma=\lim_m2^{j_m}h_{V_m}$.
We call $\Gamma$ \emph{maximizing} if its limiting vertex mass
is largest among all infinite paths.

\Needspace{6\baselineskip}
For the bounded weights below we use
\cite[Theorem~4.8, p.~622]{ACCH09}.

\begin{lemma}\label{aux:increasemeasure}
Let $\mu$ be a finite solvable measure carried by a pluripolar set.
If $u\in\Fp$ and $\MA(u)\le\mu$, then $\F(\mu)$ contains a function
bounded above by $u$.
\end{lemma}
\begin{proof}
Let $f\MA(u)$ be the absolutely continuous part of $\mu$ with
respect to $\MA(u)$. Since $\MA(u)\le\mu$, we can take $f$ finite
and Borel, with $f\ge1$ on $\{u=-\infty\}$ and $f=0$ elsewhere.
For $j\ge1$ set
$v_j=j^{1/n}u^{[\min(f/j,1)]}$. Lemmas~\ref{lem:weights}
and~\ref{lem:part} give $v_1=u$ and $\MA(v_j)=\min(f,j)\MA(u)$.
By~\eqref{eq:weightscale} and~\eqref{eq:weight},
$$
 v_j=(j+1)^{1/n}u^{[\min(f,j)/(j+1)]}\ge v_{j+1}.
$$
Thus $v_j\searrow v\in\F(f\MA(u))$ by Lemma~\ref{lem:series}.
Choose $\varphi\in\F(\mu-f\MA(u))$ by Lemma~\ref{lem:ac}.
Since $v,\varphi\in\Fp$ and $\MA(v)\perp\MA(\varphi)$,
Lemma~\ref{aux:roofparts} gives $\MA(P(v,\varphi))=\mu$
and $P(v,\varphi)\le v\le u$.
\end{proof}

\Needspace{17\baselineskip}
\begin{theorem}\label{disc:graph}
Let $\mu$ be a finite positive measure on $\Omega$ and
$\sigma=(\mu_1)_p$. Along any infinite path $\Gamma$ in the
capacity graph of $\mu$, the
potentials $2^{j_m}h_{V_m}$ decrease to $u_\Gamma\in\Fp$ and
the vertex masses increase to $\int_\Omega(\ddc u_\Gamma)^n$. We have
$$
 \{u_\Gamma:\Gamma\text{ an infinite path}\}
              =\{u\in\Fp:\MA(u)\le\mu\}.
$$
A finite path ending at $(k,j,V)$ extends to an infinite path with prescribed
potential $u$ in this set if and only if $\overline V\subset\{u<-2^j\}$.
Every finite initial segment of an infinite path extends to a maximizing path.
Moreover,
\begin{equation}\label{disc:optimal}
 \max_{\Gamma}\lim_m 2^{j_m n}\BTcap(V_m)=\|\mu\|_{\Fp},\qquad
 \lim_m\sup_{\substack{U\in\R\\\BTcap(U)<2^{-m}}}\mu(U)=\mu_p(\Omega).
\end{equation}
Let $\Gamma$ be a maximizing path and let $U_m\in\R$ satisfy
$\BTcap(U_m)<2^{-m}$ and $\mu(U_m)\to\mu_p(\Omega)$. For every
Borel set $A\subset\Omega$ with $\sigma(\partial A)=0$, in particular
for every grid cell, we have
\begin{equation}\label{disc:grid}
 \mu_2(A)=\lim_m\left(\mu(A\cap U_m)
                          -2^{j_m n} \BTcap(\overline V_m\cap A)\right).
\end{equation}
The difference between the second and first values in~\eqref{disc:optimal}
is $r_{\F}(\mu)$. They coincide exactly when $\F(\mu)\ne\varnothing$.
\end{theorem}
\begin{proof}
Along an infinite path $\Gamma$ put $u_m=2^{j_m}h_{V_m}$.
By~\eqref{disc:poisson}, the edge condition is
$$
           \overline V_m\subset\{u_{m+1}<-2^{j_m}\}.
$$
Hence $u_{m+1}\le u_m$ by extremality. By~\eqref{eq:open},
$\MA(u_m)$ is carried by $\overline V_m$, so
$\MA(u_m)(Q)\le2^{j_m n}\BTcap(\overline V_m\cap Q)$.
Thus~\eqref{disc:vertex} gives, for $0\le f\in C(\overline\Omega)$,
$$
 \int f\,\MA(u_m)\le\sum_{Q\in\mathcal Q_m}\mu(Q)\sup_Q f
                  +2^{-m}\|f\|_\infty\longrightarrow\int f\ddmu
$$
by uniform continuity. Taking $f=1$ bounds the masses, so
Lemma~\ref{lem:series} and Proposition~\ref{prop:limits} give
$$
 u_m\searrow u_\Gamma\in\Fp,\qquad
 2^{j_m n}\BTcap(V_m)=\int_\Omega(\ddc u_m)^n\uparrow\int_\Omega(\ddc u_\Gamma)^n.
$$
Testing with $0\le f\in C_c(\Omega)$ gives $\MA(u_\Gamma)\le\mu$,
hence $\MA(u_\Gamma)\le\sigma$.

Conversely, let $u\in\Fp$ with $\MA(u)\le\mu$. For an extension
with potential $u$, the edge after $(k,j,V)$ requires
$\overline V\subset\{u<-2^j\}$. Assume this if a finite initial
segment is prescribed.

\Needspace{8\baselineskip}
For $t=2^l$ take $U_t$ from Lemma~\ref{lem:approx}\textup{(i)}
with $D=\Omega$, or $U_t=\varnothing$ if $u=0$.
At each new level $m$, $\MA(u)(\partial Q)=0$ for $Q\in\mathcal Q_m$,
so Lemma~\ref{lem:upper}\textup{(i)} gives
$$
 t^n\BTcap(\overline U_t\cap Q)\le t^n\BTcap(\{u<-t\}\cap Q)
 \longrightarrow\MA(u)(Q)\le\mu(Q).
$$
Thus~\eqref{disc:vertex} holds for large $l$ since $\mathcal Q_m$
is finite. For $m>1$, $u<-2^{j_{m-1}}$ on $\overline V_{m-1}$
by hypothesis or construction. Since $th_{U_t}\to u$ in $L^n$,
Hartogs' lemma gives the edge for large $l$. Choosing $j_m=l\ge m$
strictly increasing and $V_m=U_t$ yields $u_\Gamma=u$.

Taking $u\in\F(\sigma)$ yields the first equality in~\eqref{disc:optimal}.
For any infinite path $\Gamma$, Lemma~\ref{aux:increasemeasure}
gives $v\in\F(\sigma)$ with $v\le u_\Gamma$. Thus each finite initial
segment extends to a maximizing path with this same potential $v$.

Whenever $\BTcap(U_m)<2^{-m}$ with $U_m\in\R$,
\eqref{eq:open} and~\eqref{eq:sum} give $\sum_m h_{U_m}\in\F$.
This sum equals $-\infty$ on $\limsup_m U_m$, so $\mu_0(U_m)\to0$
by dominated convergence. Taking $\mu(U_m)$ within $2^{-m}$ of the
supremum gives the upper bound in~\eqref{disc:optimal}.
The reverse bound follows by inner regularity of $\mu_p$ since
every compact pluripolar set has neighborhoods in $\R$ of arbitrarily
small capacity by Lemma~\ref{lem:open}. If $\mu(U_m)\to\mu_p(\Omega)$,
then $\mu_p(\Omega\setminus U_m)\to0$, so
$\mu(A\cap U_m)\to\mu_p(A)$ for every Borel set $A$.

For a maximizing path, $\MA(u_\Gamma)=\sigma$ by equality of masses.
For any Borel set $A$ with $\sigma(\partial A)=0$ we have
$$
 V_m\cap A\subset\overline V_m\cap A
             \subset\{u_\Gamma<-2^{j_m}\}\cap A .
$$
By Proposition~\ref{prop:limits} and Lemma~\ref{lem:upper}\textup{(i)},
the capacities of the outer sets multiplied by $2^{j_m n}$ both
tend to $\sigma(A)$. Since $\mu_p-\sigma=\mu_2$, this proves
\eqref{disc:grid} and the last assertion.
\end{proof}

The nested grids have mesh tending to zero, so the cell masses
determine $\mu_2$. In particular,
$$
 \supp_\Omega\mu_2=\bigcap_{l\ge1}\overline{\bigcup
           \{Q\in\mathcal Q_l:\mu_2(Q)>0\}}^{\,\Omega}.
$$

For paths with $k$ vertices, the last vertex masses are dense in
$[0,\mu(\Omega)+2^{-k}]$. The upper bound follows from~\eqref{disc:vertex}
and subadditivity of capacity. Fix $0<a<1$. Place an atom of mass
$a\mu(Q)$ in each $Q\in\mathcal Q_k$ of positive mass and add one of
mass $a2^{-k}$ in $\Omega$, avoiding all grid boundaries.
The resulting measure $\nu$ is solvable by Theorem~\ref{thm:two} and
$$
 \sum_{Q\in\mathcal Q_m}(\nu(Q)-\mu(Q))_+\le a2^{-k}<2^{-m}
                         \qquad(1\le m\le k).
$$
Take a maximizing path for $\nu$ on the same grid. Retain its vertices
at levels $l+1,\ldots,l+k$, changing only the level numbers to
$1,\ldots,k$. This preserves the edge conditions. For $Q\in\mathcal Q_m$,
$2^{j_{l+m}n}\BTcap(\overline V_{l+m}\cap Q)\to\nu(Q)$ by the proof
of Theorem~\ref{disc:graph}. Thus~\eqref{disc:vertex} holds for $\mu$
at all $k$ levels for large $l$, and the last mass tends to
$a(\mu(\Omega)+2^{-k})$. In particular, for every $k$ some such
paths have last mass above $\mu(\Omega)$ and hence no infinite extension.

For infinite paths $\Gamma$ and $\Gamma'$ with vertices
$(m,j_m,V_m)$ and $(k,j'_k,V'_k)$, respectively, and $a>0$, we have
$$
 u_{\Gamma'}\le a u_\Gamma\quad\Longleftrightarrow\quad
 \forall m\ \exists k:\quad 2^{j'_k}>a2^{j_m},\qquad
       \overline V_m\subset\mathcal D_{a2^{j_m-j'_k}}(V'_k).
$$
Indeed, if $u_{\Gamma'}\le a u_\Gamma$, then $u_{\Gamma'}<-a2^{j_m}$
on $\overline V_m$ by the next edge. Since $2^{j'_k}h_{V'_k}\searrow
u_{\Gamma'}$, compactness and~\eqref{disc:poisson} give the inclusion
for all large $k$. Conversely, the inclusion gives
$u_{\Gamma'}\le a2^{j_m}h_{V_m}$ by extremality. Let $m\to\infty$.
For maximizing paths, $u_{\Gamma'}\le u_\Gamma$ implies equality
by ordered comparison since both measures equal $\sigma$.

\Needspace{10\baselineskip}
We give the vertices the discrete topology and infinite paths the
induced product topology. A \emph{cylinder} consists of all paths
with a prescribed finite initial segment. We use the sublevel
estimate of Benelkourchi, Jennane and Zeriahi
\cite[Theorem~4.3, (4.5), p.~100]{BJZ}.

\begin{proposition}\label{prop:pathspace}
Let $\sigma=(\mu_1)_p$ and $1\le q<\infty$. The maximizing paths
form a dense $G_\delta$ in the space of infinite paths and are
precisely the points of continuity of $\Gamma\mapsto u_\Gamma$
in $L^q(\Omega)$. This map is open onto its image and restricts
to an open surjection from the maximizing paths onto $\F(\sigma)$.

The $L^q(\Omega)$ and $L^1_{\rm loc}(\Omega)$ topologies agree on
$$
          \{u\in\F:\int_\Omega(\ddc u)^n\le\sigma(\Omega)\}.
$$
This set is compact and contains $\F(\sigma)$ as a $G_\delta$ subset.
\end{proposition}
\begin{proof}
By Lemma~\ref{aux:tails} the displayed set is compact in $L^1_{\rm loc}$.
Integrating the exponential sublevel estimate for
$u/(1+\sigma(\Omega))^{1/n}$ gives a uniform $L^{2q}$ bound.
Since $\Omega$ has finite volume, local $L^1$ convergence implies
convergence in measure, hence in $L^q$ by uniform integrability.

The limiting mass is lower semicontinuous as the supremum of the
continuous vertex masses. Its maximizers form a $G_\delta$ and meet
every nonempty cylinder by Theorem~\ref{disc:graph}.
A cylinder ending at $(k,j,V)$ maps onto the potentials $u$ with
$\overline V\subset\{u<-2^j\}$, an open condition by Hartogs' lemma.
The image of its maximizing paths is the intersection of this open
set with $\F(\sigma)$.

Let $\Gamma_l\to\Gamma$ with $\Gamma$ maximizing. All path potentials
belong to the compact set above. Since the first $m$ vertices
eventually agree for each $m$, any cluster point $v$ of $u_{\Gamma_l}$
satisfies $v\le2^{j_m}h_{V_m}$ for all $m$, hence $v\le u_\Gamma$.
By~\eqref{eq:ord},
$$
 \sigma=\mapol(u_\Gamma)\le\mapol(v)\le\MA(v).
$$
The mass bound gives equality, so $v=u_\Gamma$ by ordered comparison
after~\eqref{eq:xing}. This proves continuity at $\Gamma$.
If $\Gamma$ is not maximizing, the proof of Theorem~\ref{disc:graph}
gives a single $v\in\F(\sigma)$ realized by extensions of every
finite initial segment. Since $v\ne u_\Gamma$, continuity fails at $\Gamma$.

Finally, let $u$ belong to the compact set in the statement.
For every ball $B\Subset\Omega$ with rational center and radius
$2^{-k}$, $k\ge1$, Lemma~\ref{lem:upper}\textup{(i)} gives
$$
 \mapol(u)(B)\le\limsup_j 2^{jn}\BTcap(B\cap\{u<-2^j\})
                    \le\mapol(u)(\overline B).
$$
If $\MA(u)=\sigma$, then $\mapol(u)=\sigma$, so the upper limit
is at least $\sigma(B)$ for every such $B$. Conversely, these
inequalities imply $\sigma\le\mapol(u)\le\MA(u)$ by
Lemma~\ref{aux:opencomparison}, with equality by the mass bound.
Each scaled capacity is lower semicontinuous by inner regularity
and Hartogs' lemma. For each such $B$ and each integer $l\ge1$,
it must exceed $\sigma(B)-1/l$ for infinitely many $j$.
These countably many conditions define a $G_\delta$.
\end{proof}

\Needspace{21\baselineskip}
\section{One and two normal coordinates}\label{sec:polar}
\subsection{Slice energies and second moments}\label{sec:sliceenergy}
In Sections~\ref{sec:sliceenergy} and~\ref{sec:condmeasure} we write
$k=n-1$, $z=(\zeta,z'')$ and $w_\zeta=w(\zeta,\cdot)$ for any function $w$.
For $u\in\F(\D^n)$ and a compact polar set $K\subset\D$,
Proposition~\ref{thm:limit} recovers $\MA(u)|_{K\times\D^k}$ from
slice energies off $K$. If this restriction is nonzero, the
normalized second moments tend to infinity (Lemma~\ref{lem:small}).
When $\MA(u)$ is carried by $K\times\D^k$, the capacity
bound~\eqref{eq:bounded} rules out this growth
(Proposition~\ref{prop:exclude}).

\Needspace{12\baselineskip}
We use \cite[Lemma~2.2]{Partial} for the sublevel bound and
\cite[Theorem~3.1]{Partial} for the slice identity, interchanging
the factors and using the positive Green kernel in~\eqref{eq:pot}.

\begin{proposition}\label{prop:partial}
Let $u\in\F(\D^n)$ and $\sigma=(\pi')_*\MA(u)$.
For every $v\in\E_1(\D^k)$ we have
\begin{equation}\label{eq:eonet}
       t^{k+1}\BTcap(\{v<-t\},\D^k)\le e(v)
                                          \qquad(t>0).
\end{equation}
For the slices of $u$ we have
\begin{equation}\label{eq:partial}
 G_\sigma(\zeta)<\infty\quad\Longrightarrow\quad
 u_\zeta\in\E_1(\D^k),\qquad e(u_\zeta)=G_\sigma(\zeta).
\end{equation}
\end{proposition}

If $v_j\in\PSH^-(\D^k)$ decrease to $v\in\E_1(\D^k)$, then
$e(v_j)\uparrow e(v)<\infty$ by Cegrell's theorem
\cite[Theorem~3.8]{Ce98}. Thus $\mapol(v)=0$ by~\eqref{eq:polar}.

Let $\nu$ be a finite positive measure on $\D$ with bounded Green
potential. By symmetry,
$\int G_\sigma\dd\nu=\int G_\nu\dd\sigma<\infty$.
We set slice integrals equal to zero on the $\nu$-null set
$\{G_\sigma=\infty\}$. In particular, integrating~\eqref{eq:partial}
against $dV_2$ gives
\begin{equation}\label{eq:all-slices}
 \int_\D e(u_\zeta)\dd V_2(\zeta)
     =\frac{\pi}{2}\int_\D(1-|\zeta|^2)\dd\sigma(\zeta).
\end{equation}

For such $\nu$ we define the \emph{slice energy measure}
$\mathsf T_\nu u$ by
$$
 \int f\dd(\mathsf T_\nu u)
   =\int_\D\left(\int_{\D^k}(-u_\zeta)f_\zeta\MA(u_\zeta)\right)
                \dd\nu(\zeta)\qquad(f\ge0\text{ Borel}).
$$
Measurability follows from Lemma~\ref{lem:diag}.
A \emph{polar trace of the slice energies} is a limit of $\mathsf T_\nu u$
against $C_b(\D^n)$ along a sequence with $G_\nu\le1$ and $\nu(\D)\to0$.

\Needspace{7\baselineskip}
We deduce the following disc version of the Evans--Selberg theorem
\cite{Evans,Selberg} from Ninomiya's extension
\cite[pp.~55--56]{Nino}, applied to the kernel used in
Lemma~\ref{aux:log} in one complex variable.

\begin{lemma}\label{aux:evans}
Let $K\Subset\D$ be a nonempty compact polar set. There exists
a probability measure $\mu$ on $\D$ carried by $K$ such that
$G_\mu(\xi)=\infty$ for every $\xi\in K$.
\end{lemma}
\begin{proof}
By Lemma~\ref{aux:logsplit}, every probability $\sigma$ on $K$
satisfies $I_\sigma=\infty$ $\sigma$-almost everywhere, hence has
infinite logarithmic energy. Ninomiya's theorem gives a probability
$\mu$ on $K$ with $U_\mu=\infty$ throughout $K$. For $r=1$ the
two kernels differ by $\log4-\log|1-\overline\zeta\xi|$, bounded
on $K\times K$, so $G_\mu=\infty$ on $K$.
\end{proof}

Adding any finite positive measure carried by $K$ to the probability
in Lemma~\ref{aux:evans} gives a measure $\widetilde\sigma$ whose
Green potential is harmonic off $K$ and satisfies
\begin{equation}\label{eq:evans}
 \{G_{\widetilde\sigma}=\infty\}=K,\qquad
 G_{\widetilde\sigma}|_{\partial\D}=0 .
\end{equation}

Choose an even nonnegative $\chi_0\in C_c^\infty((-1,1))$ with
$\int\chi_0=1$. For $t>2$ we set
\begin{equation}\label{eq:truncG}
 G_t=\frac1t\int_{-1}^1\min\{G_{\widetilde\sigma},t+x\}\chi_0(x)\dd x,\quad
 \nu_t=-\ddc G_t,\quad U_t=\{|G_{\widetilde\sigma}-t|<1\}.
\end{equation}
We have $G_t=G_{\widetilde\sigma}/t$ on $\{G_{\widetilde\sigma}\le t-1\}$ and $G_t=1$
on $\{G_{\widetilde\sigma}\ge t+1\}$ since $\int x\chi_0(x)\dd x=0$.
The latter set contains a neighborhood of $K$ by lower
semicontinuity. Hence $G_t$ is smooth. Off $K$ we have
$$
        \nu_t=t^{-1}\chi_0(G_{\widetilde\sigma}-t)\,dG_{\widetilde\sigma}\wedge d^cG_{\widetilde\sigma} .
$$
Thus $\nu_t$ has a smooth nonnegative density with
$\supp\nu_t\Subset U_t$. Since $G_t=G_{\widetilde\sigma}/t$ near the boundary,
Lemma~\ref{aux:cut}\textup{(i)} applied to $-G_t$ and $-G_{\widetilde\sigma}/t$,
together with the Green representation, gives
\begin{equation}\label{eq:cut}
 G_{\nu_t}=G_t,\qquad \nu_t(\D)=\widetilde\sigma(\D)/t,\qquad
 0\le G_t\le1,\qquad G_t\longrightarrow\ind_K .
\end{equation}
On $\D^n$ we regard $G_\nu$ as a function of the first coordinate
and use $\nu$ also for the pullback of the $(1,1)$-current under $\pi'$.

Let $u\in\F(\D^n)$ and let $\sigma$ be as in Proposition~\ref{prop:partial}.
Choose smooth $u_j\in\E_0(\D^n)$ decreasing to $u$ and set
$S_j=(-u_j)(\ddc u_j)^k$. For $\pi_l(z)=z_l$ we have
$$
          \omega_0=\ddc|z|^2=\frac2\pi\sum_{l=1}^n\pi_l^*(dV_2).
$$
The subscript $l,\zeta$ denotes restriction to $z_l=\zeta$,
with exceptional set $\{G_{(\pi_l)_*\MA(u)}=\infty\}$.

If $(\kappa_\zeta)$ are positive
Radon measures on $\D^k$ and $\zeta\mapsto\int h\dd\kappa_\zeta$
is Borel for every $h\in C_c(\D^k)$, then
$\zeta\mapsto\int f_\zeta\dd\kappa_\zeta$ is Borel for every
nonnegative Borel $f$ on $\D^n$. This follows by the monotone
class theorem, first on $\D^k$ and then on rectangles, after
localizing by continuous compactly supported cutoffs increasing to one.

\Needspace{12\baselineskip}
\begin{lemma}\label{lem:diag}
For every finite positive measure $\nu$ on $\D$ with bounded
Green potential, the slice energy measures are well defined and
$$
  \mathsf T_\nu u_j\longrightarrow\mathsf T_\nu u
  \quad\text{against }C_b(\D^n),\qquad
  (\mathsf T_\nu u)(\D^n)=\int G_\nu\dd\sigma .
$$
Moreover, $\omega_0\wedge S_j\to\lambda$ against $C_b(\D^n)$, where
\begin{equation}\label{eq:diag}
 \int f\dd\lambda
   =\frac2\pi\sum_{l=1}^n\int_\D\left(\int_{\D^k}
        (-u_{l,\zeta})f_{l,\zeta}\MA(u_{l,\zeta})\right)\dd V_2(\zeta)
\end{equation}
for every nonnegative Borel function $f$. The convergence holds
term by term, and $\lambda$ vanishes on pluripolar sets.
\end{lemma}
\begin{proof}
Fix $\zeta$ with $G_\sigma(\zeta)<\infty$. Then
$(u_j)_\zeta\searrow u_\zeta\in\E_1$ and
$\MA((u_j)_\zeta)\to\MA(u_\zeta)$ weakly by Proposition~\ref{prop:basic}.
Testing against $C_c(\D^k)$ gives Borel functions of $\zeta$ by
smooth approximation, with value zero on the exceptional set.
The preceding observation therefore applies to $(-u_\zeta)f_\zeta$.

On each such slice, Fatou's lemma from Section~\ref{sec:cegrell}
with weights $(-(u_j)_\zeta)h$, $0\le h\in C_c(\D^k)$, gives the
lower bound in Lemma~\ref{aux:balance}. The masses converge since
$e((u_j)_\zeta)\uparrow e(u_\zeta)=G_\sigma(\zeta)$. Hence
$$
 (-(u_j)_\zeta)\MA((u_j)_\zeta)\longrightarrow
 (-u_\zeta)\MA(u_\zeta)\qquad\text{against }C_b(\D^k).
$$
For $f\in C_b(\D^n)$ the integrals of $f_\zeta$ are bounded in
absolute value by $\|f\|_\infty G_\sigma(\zeta)$. Since
$\int G_\sigma\dd\nu=\int G_\nu\dd\sigma<\infty$, dominated
convergence gives the assertion for $\mathsf T_\nu u$ and taking
$f=1$ gives its mass.

Taking $\nu=dV_2$ in each coordinate gives~\eqref{eq:diag} by Fubini.
For a Borel pluripolar set $E$, take a plurisubharmonic function equal to
$-\infty$ on $E$ and finite at some point. On the $l$-th coordinate
line through that point it is finite off a polar set. Thus $E$ has
pluripolar sections for $z_l=\zeta$ outside a polar set of parameters.
Since the Monge--Amp\`ere measure of an $\E_1$ function vanishes
on pluripolar sets, $\lambda(E)=0$.
\end{proof}

\begin{lemma}\label{aux:slicelower}
Let $S_j$ be smooth positive currents of bidegree $(n-1,n-1)$
on $\D^n$ with $-\ddc S_j\ge0$ and $-\ddc S_j\to\mu$ weakly,
where $\mu$ is a positive Radon measure, possibly of infinite mass.
Let $\lambda$ be a finite positive measure vanishing on pluripolar
sets such that
$$
 \limsup_j\int h\,\omega_0\wedge S_j\le\int h\dd\lambda
                   \qquad(0\le h\in C_c(\D^n)).
$$
For each finite positive measure $\nu$ on $\D$ with $G_\nu\le1$,
suppose $\nu\wedge S_j$ converges weakly to a Radon measure
$\mu_\nu$. Then for every
$\chi\in C_c^\infty(\D^n,\mathbb R)$ and $1<p\le2$ we have
$$
 \int\chi^2G_\nu^p\dd\mu\le p\int\chi^2\dd \mu_\nu+
                   \frac{c_\chi}{p-1}\int G_\nu^p\dd\lambda ,
$$
where $c_\chi$ is independent of $p$ and $\nu$.

Suppose also that $\mu$ is finite and that
$\mu_\nu(\D^n)=\int G_\nu\dd\mu$ for all such $\nu$. Then
$$
 \int h\dd \mu_\nu-\int hG_\nu\dd\mu\longrightarrow0
      \qquad(h\in C_b(\D^n),\ \nu(\D)\to0).
$$
Let $\sigma=(\pi')_*\mu$. Along any sequence with $G_\nu\le1$
and $\nu(\D)\to0$, the measures $\mu_\nu$ converge against $C_b(\D^n)$
if and only if $G_\nu$ converges weak star in $L^\infty(\sigma)$.
If $f$ is the weak star limit, then $0\le f\le1$,
$f=0$ $\sigma_0$-almost everywhere and $\mu_\nu\to(f\circ\pi')\mu$.
\end{lemma}
\begin{proof}
For smooth positive $G_\nu$, completing the square in $dG_\nu$ gives
\begin{align*}
 -\ddc(\chi^2G_\nu^p)
 &\le p\chi^2G_\nu^{p-1}\nu-G_\nu^p\ddc(\chi^2)
              +\frac{4p}{p-1}G_\nu^p\,d\chi\wedge d^c\chi\\
 &\le p\chi^2\nu+\frac{c_\chi}{p-1}\theta G_\nu^p\omega_0 ,
\end{align*}
where $0\le\theta\le1$ is smooth, compactly supported and equal to
one near $\supp\chi$. For continuous $G_\nu$ use local convolution
in the first variable. The potentials converge uniformly near
$\supp\chi$ and their Laplacians converge weakly, giving the last
inequality in the sense of currents. Pair it with $S_j$ and let
$j\to\infty$, using $\theta G_\nu^p\in C_c(\D^n)$.

In general, Lemma~\ref{aux:log} gives restrictions $\nu_l\uparrow\nu$
with continuous Green potentials. Positivity gives
$\nu_l\wedge S_j\le\nu\wedge S_j$, hence $\mu_{\nu_l}\le\mu_\nu$.
The estimate follows by monotone convergence of $G_{\nu_l}^p$.

Suppose now that $\mu$ is finite and the mass identity holds.
The measure $(\pi')_*\lambda+\sigma_0$ vanishes on polar sets.
For any $\eps>0$, Lemmas~\ref{aux:log} and~\ref{aux:logsplit}
give a restriction $\alpha$ of this measure with bounded Green
potential, omitting mass less than $\eps$. By symmetry and $G_\nu\le1$,
$$
 \int G_\nu\dd\lambda+\int G_\nu\dd\sigma_0
   \le\eps+\int G_\alpha\dd\nu
   \le\eps+\|G_\alpha\|_\infty\nu(\D).
$$
Thus both integrals tend to zero as $\nu(\D)\to0$.

Divide the estimate by $p$ and use $0\le x-x^p/p\le(p-1)/p$
for $0\le x\le1$. Letting $\nu(\D)\to0$ and then $p\downarrow1$ gives
$$
 \liminf_{\nu(\D)\to0}\int\chi^2\dd\big(\mu_\nu+(1-G_\nu)\mu\big)
                       \ge\int\chi^2\dd\mu .
$$
All measures on the left have mass $\mu(\D^n)$. For $0\le h\in C_c(\D^n)$,
approximate $\sqrt h$ uniformly by smooth compactly supported functions
to obtain the same bound for $h$. Lemma~\ref{aux:balance} gives
$\mu_\nu+(1-G_\nu)\mu\to\mu$ against $C_b(\D^n)$.

If $G_\nu\to f$ weak star, then $0\le f\le1$ and
$\int f\dd\sigma_0=0$. For $h\in C_b(\D^n)$, test against the density
of $(\pi')_*(h\mu)$ with respect to $\sigma$ to obtain
$\mu_\nu\to(f\circ\pi')\mu$.
Conversely, if $\mu_\nu$ converges, testing with $h=g\circ\pi'$
gives convergence of $\int gG_\nu\dd\sigma$ for all $g\in C_c(\D)$.
Density in $L^1(\sigma)$ and $0\le G_\nu\le1$ give weak star convergence.
\end{proof}

\Needspace{10\baselineskip}

\begin{proposition}\label{thm:limit}
Let $u\in\F(\D^n)$, $\mu=\MA(u)$ and $\sigma=(\pi')_*\mu$.
The polar traces of the slice energies of $u$ are precisely
$$
 (f\circ\pi')\mu,\qquad f:\D\to[0,1]\text{ Borel},\qquad
                      f=0\quad\sigma_0\text{-almost everywhere}.
$$
Every such trace can be obtained using measures with smooth
compactly supported densities on $\D$. Let $\nu$ run through
a sequence of finite positive measures on $\D$ with $G_\nu\le1$
and $\nu(\D)\to0$. For every $f\in L^\infty(\sigma)$ we have
$$
 G_\nu\to f\ \text{weak star in }L^\infty(\sigma)
 \quad\Longleftrightarrow\quad
 \mathsf T_\nu u\to(f\circ\pi')\mu\ \text{against }C_b(\D^n).
$$
In particular, for a nonempty compact polar set $K\Subset\D$
and the measures in~\eqref{eq:evans}--\eqref{eq:truncG},
\begin{equation}\label{eq:trace}
 \mathsf T_{\nu_t}u\longrightarrow\ind_{K\times\D^k}\mu
       \quad\text{against }C_b(\D^n)\quad(t\to\infty).
\end{equation}
The same limit holds with $\nu_t$ replaced by
$-t^{-1}\ddc\min(G_{\widetilde\sigma},t)$, which is carried by $\{G_{\widetilde\sigma}=t\}$.
\end{proposition}

\begin{proof}
For fixed $\nu$ with bounded Green potential, integration on the
slices and Lemma~\ref{lem:diag} give
\begin{equation}\label{eq:fixed}
 \nu\wedge S_j=\mathsf T_\nu u_j\longrightarrow\mathsf T_\nu u
       \quad\text{against }C_b(\D^n)\quad(j\to\infty).
\end{equation}
Since $-\ddc S_j=\MA(u_j)\to\mu$ weakly, Lemma~\ref{aux:slicelower}
applies with $\mu_\nu=\mathsf T_\nu u$ by~\eqref{eq:fixed}.
This proves the equivalence and necessity.

Both $G_t$ and $\min(G_{\widetilde\sigma},t)/t$ are bounded by one,
tend pointwise to $\ind_K$ and agree with $G_{\widetilde\sigma}/t$
near the boundary. Their measures have mass $\widetilde\sigma(\D)/t$,
the latter being carried by $\{G_{\widetilde\sigma}=t\}$ by harmonicity.
This gives~\eqref{eq:trace} for both truncations.

Finally, given $f$ as in the statement, take a representative
vanishing off a Borel polar carrier of $\sigma_p$. By inner regularity choose compact $K_l\subset\{f\ge l/j\}$
with $\sigma(\{f\ge l/j\}\setminus K_l)<1/j$ for $1\le l\le j$. Then
$$
 \left\|f-\frac1j\sum_{l=1}^j\ind_{K_l}\right\|_{L^1(\sigma)}
                  \le\frac{\sigma(\D)+1}{j}.
$$
For each nonempty $K_l$ take the probability from Lemma~\ref{aux:evans}
in~\eqref{eq:truncG} and replace $\ind_{K_l}$ by $G_t$, keeping
zero for empty sets.
By~\eqref{eq:cut}, for some common $t>j+2$ the average changes by
less than $1/j$ in $L^1(\sigma)$. It is the potential of a smooth
compactly supported density of mass at most $1/t$. The potentials
are bounded by one, so convergence in $L^1(\sigma)$ to $f$ gives
weak star convergence.
\end{proof}

If $G_\nu$ is bounded, then $\nu$ vanishes on polar sets by
symmetry, Lemma~\ref{aux:evans} and inner regularity.
Thus $\mathsf T_\nu u$ is singular to every polar trace, precluding
convergence in total variation to a nonzero trace.

We now consider $u_1,\ldots,u_n\in\F(\D^n)$. For $1\le m\le n$
and a finite positive measure $\nu$ on $\D$ with bounded Green
potential, we define the \emph{mixed slice energy measure with
weight $u_m$} by
$$
 \dd\mathsf T^m_\nu=(-(u_m)_\zeta)
     \left(\bigwedge_{l\ne m}\ddc_{z''}(u_l)_\zeta\right)\dd\nu(\zeta).
$$
We set the slice integrals equal to zero on
$\{G_{(\pi')_*\MA(\sum_l u_l)}=\infty\}$, a $\nu$-null set by
symmetry. Elsewhere all partial sums of the $(u_l)_\zeta$ belong
to $\E_1$ by~\eqref{eq:partial} and positivity of the mixed products.
Choose smooth $u_{l,j}\in\E_0$ decreasing to $u_l$ for each $l$.
On these slices the mixed products converge weakly by polarization
of Proposition~\ref{prop:basic}. This gives measurability as in
Lemma~\ref{lem:diag}.

\Needspace{9\baselineskip}
We use the mixed partial energy formula
\cite[Theorem~3.3]{Partial} and Cegrell's convergence theorem
with a plurisubharmonic weight \cite[Proposition~5.1]{Ce04}.

\begin{lemma}\label{aux:mixedtrace}
Let $\mu=\bigwedge_{l=1}^n\ddc u_l$ and $\sigma=(\pi')_*\mu$.
For each $f\in L^\infty(\sigma)$ and $1\le m\le n$ we have
$$
 G_\nu\to f\ \text{weak star in }L^\infty(\sigma)
 \quad\Longleftrightarrow\quad
 \mathsf T^m_\nu\to(f\circ\pi')\mu\ \text{against }C_b(\D^n)
$$
along any sequence of finite positive measures $\nu$ on $\D$
with $G_\nu\le1$ and $\nu(\D)\to0$.
\end{lemma}
\begin{proof}
Fix $m$ and put $S_j=(-u_{m,j})\bigwedge_{l\ne m}\ddc u_{l,j}$.
Then $-\ddc S_j=\bigwedge_l\ddc u_{l,j}\to\mu$ weakly. The bound
on $\omega_0\wedge S_j$ in Lemma~\ref{aux:slicelower} follows from
Lemma~\ref{lem:diag} for $\sum_lu_l$, since $S_j$ is a positive
term in $(-\sum_lu_{l,j})(\ddc\sum_lu_{l,j})^k$.

For fixed $\nu$ with $G_\nu\le1$, the mixed partial energy formula,
symmetry and Cegrell's theorem with weight $-G_\nu\circ\pi'$ give
$$
 \int_{\D^n}\nu\wedge S_j
 =\int_{\D^n}G_\nu\bigwedge_l\ddc u_{l,j}
 \longrightarrow\int_\D G_\nu\dd\sigma=\mathsf T^m_\nu(\D^n).
$$
On $\nu$-almost every slice the mixed products converge weakly.
For $0\le h\in C_c(\D^n)$ apply Fatou's lemma on these slices with
increasing weights $(-(u_{m,j})_\zeta)h_\zeta$, then with respect to
$\nu$. Lemma~\ref{aux:balance} gives $\nu\wedge S_j\to\mathsf T^m_\nu$
against $C_b(\D^n)$, so Lemma~\ref{aux:slicelower} applies.
\end{proof}

\Needspace{10\baselineskip}
For smooth $u$ and strictly positive $T$, the estimate below also
follows from the form bound of Stollmann and Voigt
\cite[Remarks~1.7\textup{(a)--(b)} and Theorem~3.1]{SV}.
We give a direct proof allowing degenerate $T$.
\begin{lemma}\label{lem:square}
Let $T$ be a smooth closed positive $(n-1,n-1)$-form on a domain
$\Omega\subset\C^n$. If $u\in\PSH(\Omega)\cap C^\infty(\Omega)$
and $-1\le u\le0$, then for every real compactly supported
$f\in W^{1,2}(\Omega)$ we have
\begin{equation}\label{eq:square}
      \int f^2\ddc u\wedge T\le\int df\wedge d^cf\wedge T .
\end{equation}
If $u\in\PSH(\Omega)$ and $-1\le u\le0$, the estimate still holds
whenever $f\in W^{1,2}(\Omega)$ has a lower semicontinuous
representative with compact support and values in $[0,\infty]$.
We use this representative on the left.
\end{lemma}
\begin{proof}
The case $u\equiv0$ is clear. For smooth $u,f$ with $u<0$,
integration by parts and completion of the square in $df-(f/u)\,du$
give
\begin{align*}
 \int f^2\ddc u\wedge T
 &\le\int\frac{f^2}{-u}\ddc u\wedge T\\
 &=\int\left(\frac{2f}{u}\,df-\frac{f^2}{u^2}\,du\right)\wedge d^cu\wedge T
 \le\int df\wedge d^cf\wedge T.
\end{align*}
Here we used $T\ge0$ and $dT=0$. Approximation of $f$ in
$W^{1,2}$ with supports in a fixed compact set gives~\eqref{eq:square}
for all smooth $u$, since $u<0$ unless $u\equiv0$.

For general $u$, regularize by convolution near $\supp f$.
Weak convergence of the measures and lower semicontinuity of
the specified representative of $f^2$ give the result.
\end{proof}

\Needspace{14\baselineskip}
\begin{lemma}\label{lem:small}
Let $\nu$ run through a sequence of nonzero finite positive measures
on $\D$ with $G_\nu\le1$ and $\nu(\D)\to0$. For $u\in\E(\D^n)$
and compact sets $L\Subset\D$, $B\Subset\D^k$ we have
$$
       \int_L\int_B|u|^n\dd V_{2k}\dd\nu\longrightarrow0.
$$
In particular, for the measures in~\eqref{eq:truncG},
\begin{equation}\label{eq:little}
 \lim_{t\to\infty}\int_{U_t}\int_B |u(\zeta,z'')|^n
                    \dd V_{2k}(z'')\dd\nu_t(\zeta)=0 .
\end{equation}
If $u\in\F(\D^n)$, then for every $a>0$,
$$
      (\mathsf T_\nu u)\big(\{u\ge-a\nu(\D)^{-1/n}\}\big)
                       \longrightarrow0 .
$$
If, in addition, $0\le\chi\in C_b(\D^n)$ and
$\liminf\int\chi\dd(\mathsf T_\nu u)>0$, then for every $b>0$
$$
   \lim\nu(\D)^{b/n}
                  \int\chi |u|^b\dd(\mathsf T_\nu u)=\infty .
$$
\end{lemma}
\begin{proof}
Since $u$ locally agrees with a function in $\F$, \eqref{eq:Ln}
gives $u\in L^n_{\rm loc}$. For smooth nonpositive plurisubharmonic
$u_j\searrow u$, B{\l}ocki's criterion
\cite[Theorems~1.1\textup{(iii)} and~2.4]{Bl06} with $p=0$ bounds
$$
 |\nabla(-u_j)^{n/2}|^2=(n^2/4)|u_j|^{n-2}|\nabla u_j|^2
$$
in $L^1_{\rm loc}$ uniformly in $j$. Thus $(-u)^{n/2}\in W^{1,2}_{\rm loc}$
by $L^2_{\rm loc}$ convergence and weak compactness.

Choose $0\le\theta\le1$ smooth with compact support in $\D^n$,
equal to one near $L\times B$. Set $f=\theta(-u)^{n/2}$, zero
where $\theta=0$. For $r>0$ apply Lemma~\ref{lem:square} to
the lower semicontinuous representative $(f-r)_+$ with
$-G_\nu\circ\pi'$ and $T=dV_{2k}$ in the last $k$ coordinates.
Since $f^2\le2(f-r)_+^2+2r^2$, the Sobolev chain rule gives
$$
 \int_L\int_B|u|^n\dd V_{2k}\dd\nu
 \le2\int_{\{f>r\}}df\wedge d^cf\wedge dV_{2k}
             +2r^2\nu(\D)\int_B\dd V_{2k}.
$$
Let $\nu(\D)\to0$ with $r$ fixed, then $r\to\infty$.
The first term tends to zero since $f\in W^{1,2}$.
Since $U_t\subset\{G_{\widetilde\sigma}\ge1\}\Subset\D$ for $t>2$,
\eqref{eq:little} follows from~\eqref{eq:cut}.

Let $u\in\F$ and fix $a>0$. Put $t=a\nu(\D)^{-1/n}$.
For $U\Subset B^\circ$ open and $v=u_\zeta\in\E_1$, locality on
$\{v>-2t\}$ \cite[Theorem~4.1]{NP09} and Demailly's $L^1$ estimate
\cite[Theorem~0.2\textup{(b)}]{Dem85} give
$$
 \int_{U\cap\{v\ge-t\}}(-v)\MA(v)
 \le\int_U|\max(v,-2t)|\,\MA(\max(v,-2t))
 \le c t^k\int_B |v|\dd V_{2k},
$$
where $c$ depends only on $U$ and $B$. Integrate over $L$ and
apply H\"older's inequality. Since $k=n-1$, the factor
$t^k\nu(\D)^{1-1/n}$ equals $a^k$. Hence
$$
 (\mathsf T_\nu u)\big((L\times U)\cap\{u\ge-t\}\big)
 \le ca^k\left(\int_B\dd V_{2k}\right)^{1-1/n}
        \left(\int_L\int_B |u|^n\dd V_{2k}\dd\nu\right)^{1/n}\longrightarrow0 .
$$
For $0\le h\le1$ in $C_c(\D^n)$, choose $L,U,B$ as above with
$\supp h\subset L\times U$. Apply Lemma~\ref{aux:slicelower}
to $1-h$ as in the proof of Proposition~\ref{thm:limit}. As $\nu(\D)\to0$,
\begin{align*}
 (\mathsf T_\nu u)(\{u\ge-t\})
 &\le\int(1-h)\dd(\mathsf T_\nu u)+o(1)\\
 &=\int(1-h)G_\nu\MA(u)+o(1)\le\int(1-h)\MA(u)+o(1).
\end{align*}
Let $\nu(\D)\to0$ and then $h\uparrow1$. Since $\chi$ is bounded and
$\nu(\D)^{b/n}|u|^b\ge a^b$ on $\{u<-t\}$, we obtain
\[
 \liminf\nu(\D)^{b/n}\int\chi |u|^b\dd(\mathsf T_\nu u)
 \ge a^b\liminf\int\chi\dd(\mathsf T_\nu u)
       \xrightarrow[a\to\infty]{}\infty .\qedhere
\]
\end{proof}

\Needspace{11\baselineskip}
We use the weighted comparison inequality
\cite[Lemma~3.3]{ACCH09} with $H=0$.

\begin{lemma}\label{aux:weightenergy}
Let $u,v\in\F(\D^n)$ with $u\le v$. For every finite positive
measure $\nu$ on $\D$ with $G_\nu\le1$, we have
$$
       \int_{\D^n}(-v)\dd(\mathsf T_\nu v)
           \le e(v)\le\int_{\D^n}(-v)\MA(u).
$$
For every $\varphi\in\PSH(\D^n)$ with $-1\le\varphi\le0$,
we also have
$$
        \int_{\D^n}v^2\ddc\varphi\wedge(\ddc v)^k\le e(v).
$$
\end{lemma}
\begin{proof}
If $\int(-v)\MA(u)<\infty$, comparison with weight $v$
replaces the factors $\ddc u$ successively by $\ddc v$ without
increasing the integral. This proves the upper bound for $e(v)$.
For the other bounds we may assume $e(v)<\infty$.

For smooth $v\in\E_0$, Lemma~\ref{lem:square} applied to the compactly
supported $(-v-\eps)_+$, $\eps>0$, and integration by parts give
\begin{align*}
 \int(-v-\eps)_+^2\ddc\varphi\wedge(\ddc v)^k
 &\le\int_{\{v<-\eps\}}dv\wedge d^cv\wedge(\ddc v)^k\\
 &=\int(-v-\eps)_+\MA(v)\le e(v).
\end{align*}
Let $\eps\downarrow0$. For $\varphi=-G_\nu\circ\pi'$ the left side
increases to $\int(-v)\dd(\mathsf T_\nu v)$ by~\eqref{eq:fixed}.

In general take smooth $v_j\in\E_0$ decreasing to $v$. The upper
bound just proved gives $e(v_j)\le\int(-v_j)\MA(v)\le e(v)$.
By Lemma~\ref{lem:diag} and polarization of Proposition~\ref{prop:basic},
respectively, we have weak convergence
$$
 \mathsf T_\nu v_j\to\mathsf T_\nu v,\qquad
 \ddc\varphi\wedge(\ddc v_j)^k\to\ddc\varphi\wedge(\ddc v)^k.
$$
Apply Fatou's lemma with the increasing weights $-v_j$ in the
first limit and $v_j^2$ in the second.
\end{proof}

\begin{proposition}\label{prop:exclude}
Let $\mu$ and $\sigma$ be finite positive measures on $\D^n$ and
$\D$, respectively, with
$$
       d\mu(\zeta,z'')=d\kappa_\zeta(z'')\,d\sigma(\zeta),
$$
where $(\kappa_\zeta)$ is a Borel kernel of finite positive
measures on $\D^k$. Suppose that $\sigma$ is carried by a Borel
polar set $P$ and that for some $a>0$ and $\sigma$-almost every
$\zeta$ we have
\begin{equation}\label{eq:bounded}
        \kappa_\zeta(B)\le a\BTcap(B,\D^k)
                     \qquad(B\subset\D^k\text{ Borel}).
\end{equation}
Then $\mu\perp\MA(u)$ for every $u\in\E(\D^n)$.
\end{proposition}

\begin{proof}
If the conclusion fails, $\mu_1\ne0$ by Theorem~\ref{thm:split}.
Since $\mu_1\perp\mu_2$, inner regularity
gives a compact $A\subset P\times\D^k$ with
$0\ne\ind_A\mu=\ind_A\mu_1$. Set $K=\pi'(A)$.
Restricting $\mu,\sigma,\kappa_\zeta$ to $A,K,A_\zeta$, respectively,
preserves~\eqref{eq:bounded}. We may thus assume that $\sigma$ is
carried by the compact polar set $K$ and $\mu=\MA(u)\ne0$
for some $u\in\F(\D^n)$.

Choose $\widetilde\sigma\ge\sigma$ as in~\eqref{eq:evans}. For $t>2$
put $v=h_{U_t\times\D^k,u}$. Lemma~\ref{rem:sweep} gives $u\le v\in\F$,
$v=u$ on $U_t\times\D^k$ and $\supp\MA(v)\subset\overline{U_t}\times\D^k$.
Since $\overline{U_t}$ is disjoint from $K$, the Green potential of
$(\pi')_*\MA(v)$ is finite on $K$. Thus $v_\zeta\in\E_1$ for every
$\zeta\in K$ by~\eqref{eq:partial}. By symmetry and~\eqref{eq:mass},
$$
 \int_K e(v_\zeta)\dd\sigma(\zeta)
 =\int_{\D^n}G_\sigma\MA(v)\le(t+1)\mu(\D^n),
$$
since $G_\sigma\le G_{\widetilde\sigma}\le t+1$ on $\overline{U_t}$.
For $r>0$, \eqref{eq:bounded} and~\eqref{eq:eonet} now give
\begin{equation}\label{eq:dual}
 \mu(\{v<-r\})=\int_K\kappa_\zeta(\{v_\zeta<-r\})\dd\sigma(\zeta)
 \le\frac{a}{r^n}\int_K e(v_\zeta)\dd\sigma(\zeta)
 \le\frac{a(t+1)}{r^n}\mu(\D^n).
\end{equation}

The slices of $u$ and $v$ agree on $\supp\nu_t\subset U_t$.
By Lemma~\ref{aux:weightenergy} and integration of~\eqref{eq:dual},
\begin{equation}\label{eq:sqbound}
 \begin{aligned}
 \int(-u)\dd(\mathsf T_{\nu_t}u)
 &=\int(-v)\dd(\mathsf T_{\nu_t}v)\le e(v)\le\int(-v)\ddmu\\
 &\le\mu(\D^n)\int_0^\infty\min\{1,a(t+1)r^{-n}\}\dd r\\
 &=\frac n{n-1}\big(a(t+1)\big)^{1/n}\mu(\D^n).
 \end{aligned}
\end{equation}
Since $(\pi')_*\mu$ is carried by $K$ and $G_{\nu_t}=1$ there,
Lemma~\ref{lem:diag} gives $(\mathsf T_{\nu_t}u)(\D^n)=\mu(\D^n)>0$.
Apply Lemma~\ref{lem:small} with $\chi=b=1$ to the fixed $u$.
As $\nu_t(\D)=\widetilde\sigma(\D)/t$, we obtain
$$
 t^{-1/n}\int(-u)\dd(\mathsf T_{\nu_t}u)\longrightarrow\infty,
$$
contrary to~\eqref{eq:sqbound}.
\end{proof}

\begin{proof}[Proof of Theorem~\ref{thm:hypersurface}]
Cover $E$ by countably many charts $\Phi_j:U_j\to\D^n$ with
$U_j\Subset\Omega$ and $\Phi_j(E\cap U_j)=\{0\}\times\D^k$.
In each chart, Lemma~\ref{lem:pullback} gives the finite measure
$$
 \mu=(\Phi_j)_*(\MA(u)|_{U_j})=\MA(u\circ\Phi_j^{-1}).
$$
Let $\sigma$ be the second marginal of $\mu|_{\{0\}\times\D^k}$.
As in Proposition~\ref{prop:intrinsic}, Cegrell's decomposition gives
$\sigma_0\ll\MA(v)$ for some
$v\in\E_0(\D^k)$. Testing with $v/a$ for $a>\|v\|_\infty$ gives
$\MA(v)(B)\le a^k\BTcap(B,\D^k)$ for every Borel set $B$.
Hence by Proposition~\ref{prop:exclude},
$$
 \delta_0\otimes\sigma_0\ll\delta_0\otimes\MA(v)\perp\mu .
$$
Since $\delta_0\otimes\sigma_0\le\mu$, we have $\sigma_0=0$.

Thus $\MA(u)|_{E\cap U_j}$ has a Borel carrier $P_j$ pluripolar
in $E\cap U_j$. Put $P=E\setminus\bigcup_j((E\cap U_j)\setminus P_j)$.
Then $P\cap U_j\subset P_j$ and $\MA(u)(E\setminus P)=0$.
\end{proof}

\subsection{Conditional measures and products}\label{sec:condmeasure}
We now approximate the parts $(\kappa_\zeta)_0$ in Theorem~\ref{thm:cond}
by restrictions satisfying~\eqref{eq:bounded} uniformly in $\zeta$.

\begin{lemma}\label{aux:kernel}
Let $(\kappa_\zeta)_{\zeta\in\D}$ be a Borel probability kernel
on $\D^k$. There exist decreasing Borel sets $A_j\subset\D^n$
with open sections such that for every $\zeta\in\D$ and every
Borel set $B\subset\D^k$ we have
$$
 \BTcap((A_j)_\zeta,\D^k)\le2^{1-j},\qquad
 \kappa_\zeta(B\setminus(A_j)_\zeta)\le2^j\BTcap(B,\D^k)
$$
and $\kappa_\zeta(B\setminus(A_j)_\zeta)\uparrow(\kappa_\zeta)_0(B)$.
Both $(\kappa_\zeta)_0$ and $(\kappa_\zeta)_p$ are Borel kernels.
With relative extremal functions taken in $\D^k$, the series
\begin{equation}\label{eq:series}
 \varphi(\zeta,z'')=(1-2^{-1/k})\sum_{j\ge1}h_{(A_j)_\zeta}(z'')
\end{equation}
defines a Borel function. For every $\zeta$, the slice
$\varphi_\zeta\in\F(\D^k)$ has Monge--Amp\`ere mass at most one and
$(\kappa_\zeta)_p=\ind_{\{\varphi_\zeta=-\infty\}}\kappa_\zeta$.
\end{lemma}
\begin{proof}
Start with all $A_j$ empty. Enumerate the pairs $(j,V)$ with
$j\ge1$ and $V\in\R(\D^k)$. At step $(j,V)$ adjoin $V$ to
$(A_l)_\zeta$ for all $l\le j$ whenever
$$
 \kappa_\zeta(V\setminus(A_j)_\zeta)>2^j\BTcap(V,\D^k).
$$
At each finite stage all sections are constant on the cells of a
finite Borel partition of $\D$. Indeed, on each cell the next test
evaluates $\kappa_\zeta$ on a fixed Borel set and so gives a Borel
refinement. The relative extremal functions of the sections are
therefore jointly Borel in $(\zeta,z'')$.

Taking unions over the stages gives decreasing Borel sets $A_j$
with open sections. Fix $\zeta$ and $m$. The sets $V\setminus(A_m)_\zeta$
just before successful tests $(m,V)$ are disjoint. Thus the
capacities of these $V$ sum to at most $2^{-m}\kappa_\zeta(\D^k)=2^{-m}$.
Subadditivity and summation over $m\ge j$ give the first bound.

After the test $(j,V)$ the uncovered mass of $V$ is zero if the
test succeeds and at most $2^j\BTcap(V,\D^k)$ otherwise. It can
only decrease. Extend this bound to open sets by increasing unions,
to compact sets by Lemma~\ref{lem:open} and to Borel sets by
inner regularity.

For fixed $j$ and $\zeta$ the extremal functions decrease to
$h_{(A_j)_\zeta}$, since their limit dominates $h_{(A_j)_\zeta}$
and is $-1$ on the open union. Thus $\varphi$ is Borel.
By Lemmas~\ref{lem:open} and~\ref{lem:series} and~\eqref{eq:mass},
$\varphi_\zeta\in\F$ with
$$
 \left(\int_{\D^k}(\ddc\varphi_\zeta)^k\right)^{1/k}
 \le(1-2^{-1/k})\sum_{j\ge1}2^{(1-j)/k}=1.
$$
By the second bound the restrictions of $\kappa_\zeta$ to
$\D^k\setminus(A_j)_\zeta$ and their increasing limit vanish on
pluripolar sets. The remaining mass lies on
$\bigcap_j(A_j)_\zeta\subset\{\varphi_\zeta=-\infty\}$.
Thus the limit is $(\kappa_\zeta)_0$ and
$(\kappa_\zeta)_p=\ind_{\{\varphi_\zeta=-\infty\}}\kappa_\zeta$
by Lemma~\ref{lem:decomposition}. Both are Borel kernels by the
observation before Lemma~\ref{lem:diag}.
\end{proof}

\begin{proof}[Proof of Theorem~\ref{thm:cond}]
For the assertions about arbitrary measures, dilate the
zero extension of $\mu$ by $1/r$. This preserves polarity on the
base and transports the kernels by $z''\mapsto z''/r$.
By Lemma~\ref{lem:pullback} on the fibers and~\eqref{smu:push}
for $\mu_2$, it suffices to work on $\D^n$.

Take $A_j$ and $\varphi$ from Lemma~\ref{aux:kernel}. For a Borel
polar carrier $P$ of $\sigma_p$ we have $\ind_P\sigma=\sigma_p$.
Monotone convergence in the disintegration gives
$$
 \ind_{(P\times\D^k)\setminus A_j}\mu
 \uparrow\mathsf D_{\pi'}\mu
 =\ind_{(P\times\D^k)\cap\{\varphi>-\infty\}}\mu .
$$
With base measure $\sigma_p$, the restricted kernels on the left
satisfy~\eqref{eq:bounded} with $a=2^j$. By Proposition~\ref{prop:exclude}
and Theorem~\ref{thm:split}, $\mu_2$ dominates each restriction and
therefore their limit $\mathsf D_{\pi'}\mu$.

For $0\le f\in L^1(\mu)$, $f\mathsf D_{\pi'}\mu$ has both stated
properties by disintegration. Conversely, if $\nu\le f\mu$ has
these properties, its first marginal is carried by a polar set
and absolutely continuous with respect to $\sigma$, hence to
$\sigma_p$. Moreover $\nu(\{\varphi=-\infty\})=0$ since all
sections are pluripolar. Thus $\nu\le f\mathsf D_{\pi'}\mu$.
Taking $f=1$ proves maximality for arbitrary $\mu$. Applying
this to $f\mu$ gives the density formula.

If $\mu=\MA(u)$ on $\Omega$, then $\mu_2=0$ by Theorem~\ref{thm:split}.
Thus $(\kappa_\zeta)_0=0$ and $\kappa_\zeta(\Omega_\zeta)=1$ for
$\sigma_p$-almost every $\zeta$, giving the last assertion.
\end{proof}

For a nonzero complex linear form $\ell$, let $\mathsf D_\ell\mu$
be the conditional defect measure for the first coordinate in
linear coordinates $(\ell,z'')$, transported back to $\Omega$.
By Theorem~\ref{thm:cond} it depends only on $[\ell]$, since changing
$z''$ acts biholomorphically on each fiber and rescaling $\ell$
preserves polar sets.
\begin{corollary}\label{cor:prod}
Let $\mu$ be a finite positive measure on $\Omega$.
If $\ell_1$ and $\ell_2$ are nonproportional complex linear forms,
then $\mathsf D_{\ell_1}\mu\perp\mathsf D_{\ell_2}\mu$.
We have $\mathsf D_\ell\mu\ne0$ for at most countably many
directions $[\ell]$. The \emph{linear conditional defect measure}
satisfies
$$
     \mathsf D_{\rm lin}\mu:=\sum_{[\ell]}\mathsf D_\ell\mu\le\mu_2 .
$$
Let $\Omega\subset(r\D)^n$ and let $\sigma$ and $\nu$ be finite
positive measures on $r\D$ and $(r\D)^k$, respectively. Then
$$
 \mathsf D_{\pi'}\big((\sigma\otimes\nu)|_\Omega\big)
                       =(\sigma_p\otimes\nu_0)|_\Omega .
$$
In particular, if $\sigma$ is carried by a polar set and $\nu$
vanishes on pluripolar sets, then
$$
          (\sigma\otimes\nu)|_\Omega\perp\MA(u)
                         \qquad(u\in\E(\Omega)).
$$
\end{corollary}
\begin{proof}
By Theorem~\ref{thm:cond}, $\mathsf D_{\ell_2}\mu$ is carried
by $\ell_2^{-1}(P)$ for a polar Borel set $P$. This set has
pluripolar sections along $\ell_1$ since $\ell_2$ is nonconstant
on each fiber. Thus it is null for $\mathsf D_{\ell_1}\mu$.
By~\eqref{smu:push}, each term is bounded by $\mu_2$, hence so
is every finite sum by mutual singularity. Only finitely many
terms can therefore have mass above $1/j$ for each $j\ge1$.

For $\nu\ne0$ the constant kernel $\nu/\nu((r\D)^k)$ gives
$\mathsf D_{\pi'}(\sigma\otimes\nu)=\sigma_p\otimes\nu_0$,
also clear for $\nu=0$. Apply Theorem~\ref{thm:cond} with
$f=\ind_\Omega$ and then Theorem~\ref{thm:split} for the singularity.
\end{proof}

\Needspace{9\baselineskip}
For two polar factors we use the product formula
\cite[(4.2)]{Product} as in Proposition~\ref{prop:positive}.

\begin{corollary}\label{cor:bidisc}
Let $\mu$ be a finite positive measure on $\D^2$ carried by
$P\times\D$ for some Borel polar set $P\subset\D$. Denote its
first and second marginals by $\sigma$ and $\nu$, respectively.
Write $\nu=\nu_0+\nu_p$ and consider the Lebesgue decomposition
$$
   \mu=f(\sigma\otimes\nu)+\lambda,\qquad \lambda\perp\sigma\otimes\nu .
$$
Then the two parts of $\mu$ in Theorem~\ref{thm:split} satisfy
$$
       \mu_1=f(\sigma\otimes\nu_p)+\lambda_1,\qquad
       \mu_2=f(\sigma\otimes\nu_0)+\lambda_2 .
$$
Consequently, equation~\eqref{eq:MA} on $\D^2$ is solvable
if and only if both of the following conditions hold.
\begin{enumerate}
\item[\textup{(i)}] We have $f(\sigma\otimes\nu_0)=0$.
\item[\textup{(ii)}] Either $\lambda=0$ or $\lambda$ satisfies the condition
in Theorem~\ref{thm:test}\textup{(iii)} with $\lambda$ in place of
$\mu$ and $D_j=\D^2$ for all $j$.
\end{enumerate}
If $\lambda=0$, in particular if $P$ is countable, then
$(\pi'')_*\mu_2=\nu_0$ and $\mu_2(\D^2)=\nu_0(\D)$. In this case
the equation is solvable if and only if $\nu$ is carried by a polar set.
\end{corollary}
\begin{proof}
The product formula gives
$\MA(\max(-G_\sigma,-G_{\nu_p}))=\sigma\otimes\nu_p$,
while $\sigma\otimes\nu_0$ is singular to every Monge--Amp\`ere
measure in $\E$ by Corollary~\ref{cor:prod}.
Proposition~\ref{smu:functor} gives both formulas. Since
$\lambda\le\mu$ is carried by $P\times\D$, Theorem~\ref{thm:test}
identifies $\lambda_2=0$ with \textup{(ii)}, proving the criterion.

If $P$ is countable, sum the restrictions of $\mu$ to the fibers
over the atoms $\zeta$ of $\sigma$. Each is dominated by
$\delta_\zeta\otimes\nu\ll\sigma\otimes\nu$, so $\lambda=0$.
Whenever $\lambda=0$, a Borel polar carrier $Q$ of $\nu_p$
gives $\mu_2=\ind_{\D\times(\D\setminus Q)}\mu$ and hence
$(\pi'')_*\mu_2=\nu_0$.
\end{proof}

\Needspace{12\baselineskip}
For a product of two measures vanishing on polar sets we use
Josefson's theorem \cite{Josefson} and Cegrell's existence theorem
\cite[Lemma~5.14]{Ce04}.

\begin{corollary}\label{cor:products}
Let $\Omega\subset(r\D)^2$ be a bounded hyperconvex domain.
Let $\mu=(\sigma\otimes\nu)|_\Omega$, where $\sigma$ and $\nu$
are finite positive measures on $r\D$. Then the decomposition
in Theorem~\ref{thm:split} is
$$
 \begin{aligned}
  \mu_1&=(\sigma_0\otimes\nu_0+\sigma_p\otimes\nu_p)|_\Omega,\\
  \mu_2&=(\sigma_p\otimes\nu_0+\sigma_0\otimes\nu_p)|_\Omega .
 \end{aligned}
$$
Moreover, $\mathsf D_{\rm lin}\mu=\mu_2$.
If $\Omega=(r\D)^2$ and both factors are nonzero, the equation
is solvable if and only if both factors vanish on polar sets
or both are carried by polar sets.
\end{corollary}
\begin{proof}
As in Lemma~\ref{lem:diag}, pluripolar sets have polar sections
outside a polar set of parameters. Thus $\sigma_0\otimes\nu_0$
is solvable by Fubini and Cegrell's theorem, and
$\sigma_p\otimes\nu_p$ by Proposition~\ref{prop:positive}.
By Propositions~\ref{smu:functor} and~\ref{prop:local} their sum
restricted to $\Omega$ is bounded by $\mu_1$. Corollary~\ref{cor:prod}
in both coordinate orders bounds the sum of the other two terms by
$\mathsf D_{\rm lin}\mu\le\mu_2$. Since all four sum to $\mu$,
equality holds throughout. For nonzero factors on the full bidisc,
the mixed products vanish exactly when $\sigma_p=\nu_p=0$ or
$\sigma_0=\nu_0=0$.
\end{proof}

\Needspace{10\baselineskip}
\subsection{Holomorphic maps and two normal coordinates}\label{sec:graph}
We use Demailly's observation on compact unbounded loci
\cite[Remark~2.10, pp.~32--33]{Dem85} and B{\l}ocki's
characterization \cite[Theorems~1.1, 1.2 and~2.4]{Bl06}.
\begin{remark}\label{rem:compact}
Let $u\in\PSH(\D^l)$ be bounded above and locally bounded outside
a compact set $L\Subset\D^l$. Choose $a>0$ with $u-a<0$.
Then $u-a\in\E(\D^l)$, trivially so for $l=1$.
For any open $U$ with $L\subset U\Subset\D^l$,
Lemma~\ref{rem:sweep} gives $h_{U,u-a}\in\F(\D^l)$ with
$h_{U,u-a}=u-a$ on $U$ and $h_{U,u-a}\ge u-a$ everywhere.
\end{remark}

\begin{lemma}\label{aux:polarimage}
Let $\Omega,D\subset\C^n$ be bounded hyperconvex domains and
let $F:\Omega\to D$ be holomorphic of generic rank $n$.
The set of critical values of $F$ is Borel and pluripolar.
For every finite positive measure $\mu$ on $\Omega$ we have
$$
            (F_*\mu)_p=F_*\mu_p,\qquad
            (F_*\mu)_0=F_*\mu_0 .
$$
\end{lemma}
\begin{proof}
The critical locus $A=\{\det F'=0\}$ is proper analytic, so $F(A)$
is $\sigma$-compact and pluripolar by Lemma~\ref{aux:rank}.
Cover $\Omega\setminus A$ by countably many open sets on which $F$
is injective. Thus preimages of pluripolar sets are pluripolar.
If $P$ is a Borel pluripolar carrier of $\mu_p$, then
$F(P\setminus A)\cup F(A)$ is one for $F_*\mu_p$. Uniqueness of
the decomposition gives both identities.
\end{proof}

\Needspace{10\baselineskip}
We use the contact set theorem of \AA hag, Czy\.z, Lu and Rashkovskii
\cite[Definition~2.3 and Theorem~2.7, pp.~3340--3341, 3343]{ACLR25}.
\begin{lemma}\label{lem:descent}
Let $F:\Omega\to D$ be as in Lemma~\ref{aux:polarimage} and
let $u\in\F(\Omega)$. Then $P(F)u$ is the largest
$v\in\PSH^-(D)$ such that $v\circ F\le u$. Moreover, we have
$$
          P(F)u\in\F(D),\qquad
          \MA(P(F)u)\le F_*\MA(u).
$$
\end{lemma}
\begin{proof}
First let $0\not\equiv u\in\E_0(\Omega)\cap C(\Omega)$ and set
$$
 h(z)=\inf\big(\{u(w):F(w)=z\}\cup\{0\}\big),\qquad z\in D .
$$
Every negative infimum is attained since $\{u\le-\eps\}$ is compact
for $\eps>0$. Thus $\{h\le-\eps\}=F(\{u\le-\eps\})$ is compact and
$h$ is lower semicontinuous. At regular values a local inverse through
a minimizer gives upper semicontinuity, automatic where $h=0$.
The critical values form a countable union of compact pluripolar
sets by Lemma~\ref{aux:polarimage}. Lemma~\ref{lem:open} and countable
subadditivity give quasi-continuity of $h$.

The envelope of $h$ lies between $\inf_\Omega u$ and $0$ and is
at most $h$ off a pluripolar set. By the proof of
Lemma~\ref{aux:polarimage}, its composition with $F$ is at most $u$
almost everywhere, hence everywhere by the submean inequality.
Thus the envelope equals $P(F)u$ since every competitor lies below $h$.
For a continuous negative plurisubharmonic exhaustion $\rho$ of $D$,
we have $a\rho-\eps\le h$ for large $a$ by compactness of
$\{h\le-\eps\}$, giving the zero boundary limit.

By the maximum principle $P(F)u<0$. Since it is bounded,
$\MA(P(F)u)$ vanishes on pluripolar sets. By the contact set theorem
it is thus carried by regular values where $P(F)u=h$.
Partition $\{\det F'\ne0,\ (P(F)u)\circ F=u\}$ into Borel sets
$A_j$, each in a polydisc where $F$ is injective.
Lemmas~\ref{aux:contact} and~\ref{lem:pullback} give
$$
 \MA(P(F)u)|_{F(A_j)}\le F_*(\MA(u)|_{A_j}).
$$
Every regular contact value has a minimizer, so the $F(A_j)$ cover
these values. Since the $A_j$ are disjoint, summation gives the bound
and $P(F)u\in\E_0(D)$. For $u=0$ this is immediate.

Take smooth $u_j\in\E_0$ decreasing to $u\in\F$. The bound just
proved and~\eqref{eq:mass} give
$\int_D\MA(P(F)u_j)\le\int_\Omega\MA(u_j)\le\int_\Omega\MA(u)$.
By Lemma~\ref{lem:series}, $P(F)u_j$ decrease to a function in $\F(D)$.
The limit is admissible and dominates every competitor, hence equals
$P(F)u$. For $0\le f\in C_c(D)$ we have $f\circ F\in C_b(\Omega)$
even if $F$ is not proper, so Proposition~\ref{prop:basic} gives the
inequality in the limit.
\end{proof}

\Needspace{9\baselineskip}
\begin{lemma}\label{aux:descentparts}
Let $F:\Omega\to D$ be as in Lemma~\ref{lem:descent} and let
$u\in\F(\Omega)$. For every Borel set $B\subset D$ we have
$$
  (P(F)u)_B=P(F)(u_{F^{-1}(B)}),\qquad
             g_{P(F)u}=P(F)g_u .
$$
The measures $\mapol(P(F)u)$ and $F_*\mapol(u)$ are
mutually absolutely continuous.
\end{lemma}
\begin{proof}
By Lemmas~\ref{aux:polarimage} and~\ref{lem:descent},
$\mapol(P(F)v)\le F_*\mapol(v)$ for every $v\in\F(\Omega)$.
Put $A=F^{-1}(B)$ and $v=P(u-u_A,0)$. Since $u_A\ge u$ and $v\ge u$,
we have $u_A,v\in\F$. By formula~\eqref{eq:sand}, $u_A+v\le u\le u_A$
and $\mapol(v)(A)=0$. By admissibility and the preceding bound,
$$
 P(F)(u_A)+P(F)v\le P(F)u\le P(F)(u_A),\qquad
 \mapol(P(F)v)(B)=0 .
$$
Lemma~\ref{aux:zero} gives $(P(F)u)_B=(P(F)(u_A))_B$.
Since $\MA(P(F)(u_A))\le\ind_B F_*\mapol(u)$ is carried by a
pluripolar subset of $B$, Lemma~\ref{lem:part} gives
$(P(F)(u_A))_B=P(F)(u_A)$. Taking $B=D$ gives the second
identity since $u_\Omega=g_u$.

If $\mapol(P(F)u)(B)=0$, then $P(F)(u_A)=(P(F)u)_B=0$ by
Lemma~\ref{lem:part}. Hence $0\le u_A\le0$ by admissibility, so
$(F_*\mapol(u))(B)=0$. The converse follows from the initial bound.
\end{proof}

\Needspace{11\baselineskip}
For Theorem~\ref{thm:two} we lift a measure on $\D^k$ to a graph
over a compact polar set in $\D$. We use~\eqref{eq:osc} to construct
a potential for the lifted measure.
\begin{lemma}\label{lem:code}
Every nonzero finite positive measure on a compact set $L\Subset\D^k$
has the form $f_*\mu$ for a polar representation $(K,\mu,f)$
as in Definition~\ref{def:osc} with $f(K)\subset L$.
\end{lemma}
\begin{proof}
Write $\sigma$ for the measure and put $t_j=32\sigma(L)\,2^j$.
Start with $L$ at level zero. At level $j\ge1$, intersect each cell
of level $j-1$ with a fixed grid of half-open dyadic cubes of
diameter at most $e^{-12t_j}$ in the maximum norm. Keep the cells
of positive mass, distinguishing them by level.

To each cell $B$ at level $j$ assign the interval
$$
 I_B=[x_B-r_B,x_B+r_B],\qquad
 r_B=\exp\left(-\frac{t_j}{2\sigma(B)}\right).
$$
Start with $x_L=0$, $r_L=e^{-16}$. Partition $I_B$ into intervals
$J_{B'}$ of lengths $2r_B\sigma(B')/\sigma(B)$, one per child $B'$,
with midpoints $x_{B'}$. Since $e^{-x}\le 1/x$ for $x>0$,
$$
 \frac{r_{B'}}{r_B}\le\exp\left(-\frac{t_j}{2\sigma(B')}\right)
        \le\frac{2\sigma(B')}{t_j}
        \le\frac{|J_{B'}|}{16r_B}.
$$
Thus the closed discs $E_{B'}$ of center $x_{B'}$ and radius
$|J_{B'}|/4$ contain $I_{B'}$ and lie in the disc of center $x_B$
and radius $r_B$. They are disjoint for each $B$, hence at each
positive level by induction.

Let $K$ be the intersection of the unions of the $I_B$ at successive
levels. Their radii tend uniformly to zero, so points of $K$ correspond
bijectively to nested sequences of cells. Map each point to the unique
point common to the closures of its cells in $L$. The map $f$ is
continuous since $K_B=K\cap I_B$ is clopen, $f(K_B)\subset\overline B$
and the mesh tends to zero.

For $z\in L$ outside the null union of discarded cells, let $g(z)\in K$
correspond to the cells containing $z$. The map $g$ is Borel as a
limit of the centers.
Since $f(g(z))=z$ and $g(z)\in K_B$ exactly when $z\in B$, the
measure $\mu=g_*\sigma$ satisfies $f_*\mu=\sigma$ and
$\mu(K_B)=\sigma(B)$.
For $\xi\in K_B$ we have
$$
 -\varphi(\xi)\ge\int_{K_B}\log\frac2{|\xi-\eta|}\dd\mu(\eta)
                    \ge\sigma(B)\log(1/r_B)=t_j/2 .
$$
Hence $K=\{\varphi=-\infty\}$ is polar, since $\varphi$ is harmonic
off $K$.

Fix $\xi\in\C$ and a cell $B$ at level $j$. For a child $B'$ with
$\xi\notin E_{B'}$ we have $r_{B'}\le |J_{B'}|/16<|\xi-x_{B'}|/4$.
Thus for $\eta\in K_{B'}$ and $x\in J_{B'}$,
$$
      |\xi-\eta|\ge\tfrac34|\xi-x_{B'}|\ge\tfrac14|\xi-x|.
$$
Average the logarithmic bound over $J_{B'}$ and integrate over $K_{B'}$.
Using $\mu(K_{B'})/|J_{B'}|=\sigma(B)/(2r_B)$ gives
\begin{equation}\label{eq:interval}
 \begin{aligned}
 \sum_{B':\,\xi\notin E_{B'}}\int_{K_{B'}}
                   \log\frac{2}{|\xi-\eta|}\dd\mu(\eta)
 &\le \sigma(B)\log\frac8{r_B}+
      \frac{\sigma(B)}{2r_B}\int_{I_B}\log^+\frac{r_B}{|\xi-x|}\dd x\\
 &\le t_j/2+4\sigma(B).
 \end{aligned}
\end{equation}
Indeed, replacing $\xi$ by $\operatorname{Re}\xi$ bounds the
integral by $\int_{-r_B}^{r_B}\log(r_B/|y|)\dd y=2r_B$ and
$\log8+1<4$.

If $\xi$ lies outside the level $j$ discs, $j\ge1$, start at $L$
and follow the unique child whose disc contains $\xi$ until none
does. The chain stops before level $j$, and the sets $K_{B'}$
counted in~\eqref{eq:interval} along it partition $K$. Thus
$$
 -\varphi(\xi)\le\sum_{l=0}^{j-1}(t_l/2+4\sigma(L))
              \le\tfrac58\sum_{l=0}^{j-1}t_l<t_j .
$$
Each component $C$ of $\{\varphi<-t_j\}$ lies in a level $j$ disc
$E_B$. Thus $K\cap C\subset K_B$ and $f(K\cap C)\subset\overline B$,
which gives~\eqref{eq:osc} with $t_1$ as the initial level.
\end{proof}

For a polar representation $(K,\mu,f)$, the potential $\varphi$ is
continuous in the extended sense, harmonic off $K$ and tends to
$+\infty$ at infinity. Discard finitely many levels and reindex so that
$t_0\ge4$ and $\{\varphi<-t_0\}\Subset\D$. At level $j$ let $C$ range
over the components of $\{\varphi<-t_j\}$. By Lemma~\ref{aux:clopen},
the sets $K\cap C$ form a finite clopen partition of $K$.
Choose $z_C\in f(K\cap C)$ and put
\begin{equation}\label{eq:targets}
 \begin{aligned}
 \Gamma_f&=\{(\xi,f(\xi)):\xi\in K\},\\
 \psi_C(\xi,z)&=\max\left\{\varphi(\xi),\log\frac{\|z-z_C\|_\infty}{2}\right\}
                         \qquad(\xi\in C,\ z\in\D^k).
 \end{aligned}
\end{equation}
\Needspace{12\baselineskip}
We use the product formula \cite[(4.2)]{Product} for functions in $\E$
whose Monge--Amp\`ere measures are carried by pluripolar sets.
\begin{lemma}\label{lem:graph}
For some $r>1$ there exists a plurisubharmonic function $u$ on
$\D\times(r\D)^k$ which is bounded above and continuous in the
extended sense. With the notation of~\eqref{eq:targets}, we have
$\{u=-\infty\}=\Gamma_f$, $u\ge\varphi$ and
\begin{equation}\label{eq:shellH}
 \sup_{\substack{C,\ \xi\in C,\ -\varphi(\xi)\ge3t_j/2\\ z\in\D^k}}
    \big|\max(u(\xi,z),-3t_j)-\max(\psi_C(\xi,z),-3t_j)\big|\longrightarrow0 .
\end{equation}
There exists $w\in\F(\D^{k+1})$ which agrees with $u$ up to a
constant near $\Gamma_f$ and is locally bounded elsewhere.
Every such $w$ satisfies $\mapol(w)=(\id,f)_*\mu$.
\end{lemma}

\begin{proof}
Choose $1<r<2-\max_K\|f\|_\infty$. Formula~\eqref{eq:targets}
also defines $\psi_C$ on $C\times(r\D)^k$, where
$\varphi\le\psi_C\le0$. For $t=-\varphi(\xi)$ put
$$
 v_j=\psi_C+\frac{4t_j-t}{t_j^2}
              \qquad\text{on }(C\setminus K)\times(r\D)^k .
$$
The correction is harmonic and between $0$ and $3/t_j$ for
$t_j<t\le3t_j$. On $2t_j<t<3t_j$ let $C'\subset C$ be the
next component containing $\xi$. The exponentials of $\psi_C$
and $\psi_{C'}$ are at least $e^{-3t_j}$ and differ by at most
$\|z_C-z_{C'}\|_\infty/2\le e^{-12t_j}/2$ by~\eqref{eq:osc}.
Hence
\begin{equation}\label{eq:gap}
 v_{j+1}-v_j=\frac{3t-8t_j}{4t_j^2}+\psi_{C'}-\psi_C,\qquad
                   |\psi_{C'}-\psi_C|\le e^{-9t_j}.
\end{equation}
The linear term changes from $-1/(2t_j)$ to $1/(4t_j)$, and
$e^{-9t_j}<1/(4t_j)$. On the initial overlap $-t\le v_0\le3/t_0$,
so $8\varphi+9t_0$ dominates $v_0$ near $t_0$ and lies below it
near $3t_0/2$. Lemma~\ref{aux:glue} gives $\varphi\le u\le9t_0$.

As $\xi\to\xi_0\in K$ from outside $K$, the indices in the gluing
formula tend to infinity. By nesting and~\eqref{eq:osc}, the centers
tend to $f(\xi_0)$, while the corrections vanish. Thus $e^u$ extends
continuously with $e^{u(\xi_0,z)}=\|z-f(\xi_0)\|_\infty/2$.

For $\xi\in C$ with $t\ge3t_j/2$, only levels $l\ge j$ occur.
Their centers, or $f(\xi)$ on $K$, lie within $e^{-12t_j}$ of
$z_C$. The corrections are at most $3/t_j$. Since
$x\mapsto\log\max(x,e^{-3t_j})$ is $e^{3t_j}$-Lipschitz, the
supremum in~\eqref{eq:shellH} is at most $3/t_j+e^{-9t_j}$.

Take $w$ as in the statement (Remark~\ref{rem:compact}).
For large $j$ let $D_C=\{\psi_C<-2t_j\}\Subset C\times\D^k$.
Its components are the products of the level $j+1$ components
$C'\subset C$ with $\{\|z-z_C\|_\infty<2e^{-2t_j}\}$.
Since $\max_C\diam C\to0$ and $z_C\in f(K\cap C)$,
$w=u-c$ near all $\overline D_C$ for a fixed $c$.

Each $C'$ is hyperconvex by the continuous subharmonic exhaustion
$\max(\varphi+2t_j,-1)$. On the corresponding product, $\psi_C+2t_j$
is the maximum of $\varphi+2t_j$ and the Green function of the polydisc
with pole at $z_C$. Their measures $\mu|_{C'}$ and $\delta_{z_C}$ are
carried by pluripolar sets. Thus the product formula gives
$\MA(\psi_C)(D_C)=\mapol(\psi_C)(D_C)=\mu(C)$.

By~\eqref{eq:shellH}, $u<0$ on $\overline D_C$ for large $j$.
Since $u=w+c$ there, $u$ belongs to $\E$ on each component with
$\MA(u)=\MA(w)$. On $D_C$ take $v,\psi$ to be $u,\psi_C$ in either order and consider
$$
 \max\left\{v,\left(1-\frac1{t_j}\right)\max(\psi,-3t_j)-\frac52\right\}.
$$
By~\eqref{eq:shellH}, $v$ and $\psi$ equal $-2t_j+o(1)$ on
$\partial D_C$, whereas $v\le-3t_j+o(1)$ on $\{\psi\le-3t_j\}$.
Thus the first entry dominates near the boundary and the second
near $\{\psi\le-3t_j\}$, with both gaps at least $1/2-o(1)$ uniformly in $C$. Both maxima preserve total mass by
Lemma~\ref{aux:cut}\textup{(i)}. By locality the truncation preserves
the mass of $\{\psi\le-3t_j\}$. Hence
$$
 \MA(v)(D_C)\ge (1-1/t_j)^{k+1}
       \MA(\psi)(D_C\cap\{\psi\le-3t_j\})
       \ge(1-1/t_j)^{k+1}\mapol(\psi)(D_C).
$$

For clopen $A\subset K$ and large $j$, the cells $K\cap C\subset A$
partition $A$ by Lemma~\ref{aux:clopen}. The corresponding disjoint
$D_C$ cover $(\id,f)(A)$ by~\eqref{eq:osc}. Summing in both orders gives
$$
 (1-1/t_j)^{k+1}\mapol(w)((\id,f)(A))\le\mu(A)
 \le (1-1/t_j)^{-k-1}\sum_{K\cap C\subset A}\MA(w)(D_C).
$$
Each $D_C$ in the sum meets $(\id,f)(A)$. As $\max_C\diam D_C\to0$,
the indicators of the unions converge pointwise to $\ind_{(\id,f)(A)}$.
By dominated convergence the sum tends to
$\MA(w)((\id,f)(A))=\mapol(w)((\id,f)(A))$.
The cells generate the Borel sets of $K$ and $\Gamma_f$ carries
$\mapol(w)$, proving the claim.
\end{proof}

\Needspace{7\baselineskip}
\begin{proof}[Proof of Theorem~\ref{thm:two}]
Suppose $\mu_2\ne0$. Cover each submanifold by countably many
charts in which it lies in $\{z_1=z_2=0\}$. Since $\mu_2\le\mu$,
inner regularity gives such a chart $\Phi:U\to\D^n$ and a compact
$A\subset U$ with $\mu_2(A)>0$ and $\Phi(A)\subset\{z_1=z_2=0\}$.
By~\eqref{smu:push} and Theorem~\ref{thm:split},
$$
 \Phi_*(\mu_2|_A)=\big(\Phi_*(\mu|_A)\big)_2\perp\MA(v)
                    \qquad(v\in\E(\D^n)).
$$
For $n=2$ this contradicts $\MA(\log\|z\|_\infty)=\delta_0^{(2)}$.

For $n=k+2\ge3$, apply Lemma~\ref{lem:code} to the marginal of
$\Phi_*(\mu_2|_A)$ on the last $k$ coordinates. This gives a polar
representation $(K,\sigma,f)$ with
$\Phi_*(\mu_2|_A)=\delta_0^{(2)}\otimes f_*\sigma$.
For $w$ as in Lemma~\ref{lem:graph}, \eqref{eq:res} gives
$g_w\in\Fp(\D^{k+1})$ and $\MA(g_w)=\mapol(w)=(\id,f)_*\sigma\ne0$.

For $F(\zeta,\xi,z)=(\zeta,\zeta\xi,z)$ we have $\det F'=\zeta$.
Proposition~\ref{prop:positive} and Lemma~\ref{lem:descent} give
$$
 \MA\big(P(F)\max\{\log|\zeta|,g_w\}\big)
 \le F_*\big(\delta_0\otimes(\id,f)_*\sigma\big)=\Phi_*(\mu_2|_A).
$$
The two measures are mutually singular. Thus the envelope has zero
mass and vanishes by~\eqref{eq:Ln}. At $\zeta=0$ its defining inequality
gives $0\le g_w\le0$, contrary to $\MA(g_w)\ne0$.
Hence $\mu_2=0$. For the last assertion take the fibers over~$P$.
\end{proof}

Let $u,w$ be as in Lemma~\ref{lem:graph} and fix a nonempty
clopen set $A\subset K$. Put
$$
          \psi(\xi)=\int_A\log\frac{|\xi-\eta|}{2}\dd\mu(\eta).
$$
Since $K\setminus A$ is compact, $\varphi=\psi+O(1)$ near $A$.
Hence $\psi=-\infty$ on $A$ and $\mu(A)>0$. Choose an open set
$D$ with $A\subset D\Subset\D$ and $\overline D\cap K=A$.
For $c>0$ put
\begin{equation}\label{eq:psi}
 v(\xi,z)=
 \begin{cases}
     \max\{u(\xi,z)-c,2\psi(\xi)\}&\xi\in D,\\
     2\psi(\xi)&\xi\notin D .
 \end{cases}
\end{equation}
Since $\psi$ is bounded below near $\partial D$, we may choose $c$
so that $u-c\le0$ on $\D\times(r\D)^k$ and $u-c<2\psi$
near $\partial D\times(r\D)^k$.
Then $v$ is plurisubharmonic on $\C\times(r\D)^k$. In a neighborhood
of $A$, $u-c\ge\varphi-c\ge\psi-O(1)\ge2\psi$ uniformly in $z$,
so $v=u-c$. Since $|\xi-\eta|/2\le\max\{1,|\xi|\}$ for $\eta\in A$,
\begin{equation}\label{eq:growth}
         v(\xi,z)\le2\mu(A)\log^+|\xi|
                       \qquad((\xi,z)\in\C\times\D^k).
\end{equation}
On $\D^{k+1}$ we have
\begin{equation}\label{eq:weak}
 \mu^{(t)}:=\ind_{\{v\le-t\}}\MA(\max(v,-t))
 \xrightarrow[t\to\infty]{}(\id,f)_*(\mu|_A)
                  \quad\text{against }C_b(\D^{k+1}) .
\end{equation}
Indeed, $v$ is continuous in the extended sense on $\overline\D^{k+1}$
with pole set $(\id,f)(A)$. Near this graph $v$ agrees with $w$ up to
a constant, and outside that neighborhood $v$ is bounded below.
Thus $w-d\le v\le0$ on $\D^{k+1}$ for some $d>0$ independent of $t$.
Proposition~\ref{prop:basic} and locality give $v\in\E$ and
$\mapol(v)=(\id,f)_*(\mu|_A)$. Lemma~\ref{aux:cut}\textup{(ii)}
gives~\eqref{eq:weak} against $C_c$, hence against $C_b$ since
$\{v\le-t\}\cap\D^{k+1}$ lies in a fixed compact subset for large $t$.

For $m\ge1$ the $m$th iterate of $F$ is
$$
          F^{(m)}(\zeta,\xi,z)=(\zeta,\zeta^m\xi,z).
$$
Let $a,t>0$ and let $\omega_t$ be normalized arclength on
$|\zeta|=e^{-t/a}$. Put $b=a/(a+2m\mu(A))$ and define,
for $\zeta_1\ne0$,
\begin{equation}\label{eq:V}
 \phi_t(\zeta_1,\zeta_2,z)=\max\left\{-t,\ a\log|\zeta_1|,\
      (1-b)a\log|\zeta_1|+bv(\zeta_2/\zeta_1^m,z)\right\}.
\end{equation}
By estimate~\eqref{eq:growth} and $(1-b)a=2mb\mu(A)$, the last
term is at most $2b\mu(A)\log\max\{|\zeta_1|^m,|\zeta_2|\}$.
Thus $\phi_t$ extends across $\zeta_1=0$ as a plurisubharmonic
function on $\D^{k+2}$ with $-t\le\phi_t\le0$.

\begin{lemma}\label{lem:compute}
For every nonempty clopen $A\subset K$ and every $t>0$ we have
\begin{equation}\label{eq:push}
       \MA(\phi_t)\ge a b^{k+1}(F^{(m)})_*(\omega_t\otimes\mu^{(t)}).
\end{equation}
For $w$ as in Lemma~\ref{lem:graph}, we have
$$
 \mapol\big(P(F^{(m)})\max\{a\log|\zeta|,w\}\big)
       \ge a b^{k+1}\delta_0^{(2)}\otimes f_*(\mu|_A).
$$
\end{lemma}
\begin{proof}
On $\{\zeta\ne0\}$, $(1-b)a\log|\zeta|-bt\le\max(-t,a\log|\zeta|)$,
so~\eqref{eq:V} gives
$$
 \phi_t\circ F^{(m)}
 =\max\big\{\max(-t,a\log|\zeta|),\
       (1-b)a\log|\zeta|+b\max(v,-t)\big\}.
$$
Both terms equal $-t$ on $\{|\zeta|=e^{-t/a},\,v\le-t\}$.
Taking one factor from the first and $k+1$ from the second
in Lemma~\ref{aux:contact}, we obtain
\begin{equation}\label{eq:mixedcontact}
 \MA(\phi_t\circ F^{(m)})\ge
                 a b^{k+1}\omega_t\otimes\mu^{(t)}
                      \quad\text{on }\{\zeta\ne0\},
\end{equation}
since $\ddc\max(-t,a\log|\zeta|)=a\omega_t$ and $\log|\zeta|$ is
harmonic there. On $\{\zeta\ne0\}$ the map $F^{(m)}$ is injective
and locally biholomorphic. Apply Lemma~\ref{lem:pullback} on a
countable cover of this set by polydiscs. Since $\omega_t(\{0\})=0$,
we obtain inequality~\eqref{eq:push}.

Since both factors have fixed compact carriers for large $t$,
convergence~\eqref{eq:weak} and $\omega_t\to\delta_0$ imply that the right
side of~\eqref{eq:push} tends to $ab^{k+1}\delta_0^{(2)}\otimes f_*(\mu|_A)$.

By Proposition~\ref{prop:positive} and Lemma~\ref{lem:descent}, the
envelope belongs to $\F$. On $\{|\zeta|=e^{-t/a},\,v\le-t\}$ its
composition with $F^{(m)}$ is at most $\max\{-t,w\}\le-t+d$.
Thus the measure on the right of~\eqref{eq:push} is carried by the set
where the envelope is at most $-t+d$. Lemma~\ref{lem:upper}\textup{(ii)}
applies since $-t\le\phi_t\le0$ and $(t-d)/t\to1$.
\end{proof}

\Needspace{15\baselineskip}
To treat an atom we need an estimate even when its fiber is not
open in $K$. For general mass estimates in terms of growth at
infinity, see Rashkovskii \cite{Rash01}.

\begin{lemma}\label{aux:atommodel}
Let $\mu$ be a nonzero finite positive measure on a compact
polar set $A\Subset\D$. For $z^0\in\D^k$ and $a>0$ we set
$$
 \begin{aligned}
 v(\xi,z)&=\max\left\{-G_\mu(\xi),\max_{1\le l\le k}\log\left|
              \frac{z_l-z_l^0}{1-\overline{z_l^0}z_l}\right|\right\},\\
 u(\zeta,\xi,z)&=\max\{a\log|\zeta|,v(\xi,z)\}.
 \end{aligned}
$$
For every integer $m\ge1$ we have $P(F^{(m)})u\in\Fp(\D^{k+2})$ and
$$
          \MA(P(F^{(m)})u)=\frac{a^2\mu(A)}{a+m\mu(A)}
                                      \,\delta_{(0,0,z^0)} .
$$
\end{lemma}
\begin{proof}
The automorphisms in the $z$ variables commute with $F^{(m)}$,
so Lemma~\ref{lem:pullback} reduces the proof to $z^0=0$.
By Proposition~\ref{prop:positive},
$\MA(u)=a\delta_0\otimes\mu\otimes\delta_0^{(k)}$.
Thus $P(F^{(m)})u\in\F$ and its measure is carried by the origin
by Lemma~\ref{lem:descent}.

Put $\psi(\xi)=\int_A\log(|\xi-\eta|/2)\dd\mu(\eta)$.
Since $A\Subset\D$, formula~\eqref{eq:pot} gives
$\psi\le-G_\mu\le\psi+c$ on $\D$ for some $c>0$.
For $b=a/(a+m\mu(A))$ we set
$$
 \phi(\zeta_1,\zeta_2,z)=\max\left\{a\log|\zeta_1|,\
 b\int_A\log\frac{|\zeta_2-\zeta_1^m\eta|}{2}\dd\mu(\eta),\
 \log\|z\|_\infty\right\}.
$$
The integrand is locally bounded above uniformly in $\eta$ and
bounded below near each point with $\zeta_1=0$, $\zeta_2\ne0$.
Thus $\phi$ is plurisubharmonic on $\C^{k+2}$ and locally bounded
off the origin. Since $mb\mu(A)=(1-b)a$, the middle term composed
with $F^{(m)}$ is $(1-b)a\log|\zeta|+b\psi(\xi)$. Hence
$\phi\circ F^{(m)}\le u$.

Set $h=\max\{a\log|\zeta_1|,b\mu(A)\log|\zeta_2|,\log\|z\|_\infty\}$.
Since $|\zeta_2-\zeta_1^m\eta|/2\le\max\{|\zeta_2|,|\zeta_1|^m\}$
and $mb\mu(A)<a$, we have $\phi\le\max(h,0)$.
For $t>0$, on the polydisc $\{h<t^2\}$ we obtain
$$
 (1+1/t)(h-t^2)\le\max\{\phi,-t,(1+1/t)h-t\}-t^2\le0.
$$
Here $h-t^2$ is the maximum of the weighted Green functions of
the coordinate discs. By Propositions~\ref{prop:basic}
and~\ref{prop:positive}, the middle function has mass at most
$(1+1/t)^{k+2}ab\mu(A)$. On $\D^{k+2}$ it equals $\max(\phi,-t)-t^2$.
By Remark~\ref{rem:compact} and Proposition~\ref{prop:basic},
$\phi\in\E(\D^{k+2})$. Since $\phi\le P(F^{(m)})u$ and $\max(\phi,-t)=\phi$
near $\partial\D^{k+2}$ for large $t$, inequality~\eqref{eq:ord}
and Lemma~\ref{aux:cut}\textup{(i)} give
$$
 \MA(P(F^{(m)})u)(\{0\})\le\int_{\D^{k+2}}\MA(\phi)
 =\int_{\D^{k+2}}\MA(\max(\phi,-t))\le (1+1/t)^{k+2}ab\mu(A).
$$
Let $t\to\infty$.

For the reverse bound, take $t$ large and put
$$
 \sigma^{(t)}=\omega_t\otimes\ddc\max(\psi,-t)
       \otimes\MA(\max\{\log\|z\|_\infty,-t\}).
$$
The truncations agree with $\psi$ and $\log\|z\|_\infty$ near the
respective boundaries, so the last two factors have masses $\mu(A)$
and one by Lemma~\ref{aux:cut}\textup{(i)}. Since $\max(\psi,-t)$ is
locally bounded, the second factor gives no mass to $A$. Thus it is
carried by $\{\psi=-t\}$ by harmonicity off $A$. By locality and
Proposition~\ref{prop:positive}, the last is carried by $\{\|z\|_\infty=e^{-t}\}$.

On $\{\zeta\ne0\}$ the function $\max(\phi\circ F^{(m)},-t)$
is the maximum of
$$
 \max(-t,a\log|\zeta|),\qquad
 (1-b)a\log|\zeta|+b\max(\psi,-t),\qquad
 \max(-t,\log\|z\|_\infty).
$$
All three equal $-t$ almost everywhere for $\sigma^{(t)}$.
As in inequality~\eqref{eq:mixedcontact}, we take $1,1,k$ factors,
respectively, in Lemma~\ref{aux:contact}. Applying Lemma~\ref{lem:pullback}
locally as in Lemma~\ref{lem:compute}, we obtain
$$
       ab(F^{(m)})_*\sigma^{(t)}\le\MA(\max(\phi,-t)).
$$
This lower bound has mass $ab\mu(A)$ and tends to
$ab\mu(A)\delta_0^{(k+2)}$ since $|\zeta|=e^{-t/a}$,
$|\zeta^m\xi|\le e^{-mt/a}$ and $\|z\|_\infty=e^{-t}$ almost
everywhere for $\sigma^{(t)}$. There $\psi=-t$, so
$(P(F^{(m)})u)\circ F^{(m)}\le u\le-t+c$.
Lemma~\ref{lem:upper}\textup{(ii)} with $(t-c)/t\to1$ gives the reverse bound.
\end{proof}

\Needspace{16\baselineskip}
\begin{theorem}\label{prop:both}
Let $(K,\mu,f)$ be a polar representation of $\sigma=f_*\mu$
and let $w$ be as in Lemma~\ref{lem:graph}. For $a>0$ we set
$$
            u(\zeta,\xi,z)=\max\{a\log|\zeta|,g_w(\xi,z)\}.
$$
For every integer $m\ge1$ we have $u,P(F^{(m)})u\in\Fp(\D^{k+2})$ and
\begin{equation}\label{eq:domgraph}
 \begin{aligned}
 \MA(u)&=a\delta_0\otimes(\id,f)_*\mu,\\
 \MA(P(F^{(m)})u)&=\delta_0^{(2)}\otimes\nu,\qquad
       \dd\nu(z)=\frac{a^2}{a+m\,\sigma(\{z\})}\dd\sigma(z).
 \end{aligned}
\end{equation}
If $\sigma$ has no atoms, then $\MA(P(F^{(m)})u)=(F^{(m)})_*\MA(u)$.
Fix $a$ and $m$ and let the polar representation vary.
A nonzero finite positive measure $\nu$ with compact support in
$\D^k$ occurs in formula~\eqref{eq:domgraph} if and only if
$$
                    m\sup_{z\in\D^k}\nu(\{z\})<a^2 .
$$
\end{theorem}
\begin{proof}
By Proposition~\ref{prop:positive} and identity~\eqref{eq:res},
$u=g_{\max\{a\log|\zeta|,w\}}\in\Fp$ with
$\MA(u)=a\delta_0\otimes(\id,f)_*\mu$.
By Lemmas~\ref{lem:descent} and~\ref{aux:descentparts},
$$
 \MA(P(F^{(m)})u)
 =\mapol\big(P(F^{(m)})\max\{a\log|\zeta|,w\}\big)
 \le a\delta_0^{(2)}\otimes\sigma .
$$
Thus $P(F^{(m)})u\in\Fp$ with measure $\delta_0^{(2)}\otimes\nu$
for some $\nu\le a\sigma$.

Let $\eps>0$. For $z\in f(K)$ with $\sigma(\{z\})=0$, the fiber
$f^{-1}(\{z\})$ is compact and $\mu$-null. By Lemma~\ref{aux:clopen}, the unions
of level $j$ cells meeting the fiber decrease to it. Choose such a
union $A$ with $\mu(A)<\eps$.
The open set $U=\D^k\setminus f(K\setminus A)$ contains $z$ and
satisfies $f^{-1}(U)\subset A$. Thus Lemma~\ref{lem:compute} gives
$$
 a\left(\frac{a}{a+2m\eps}\right)^{k+1}\sigma|_U\le\nu|_U\le a\sigma|_U .
$$
Taking a countable subcover of $\{z\in f(K):\sigma(\{z\})=0\}$ and
letting $\eps\downarrow0$ gives $\nu=a\sigma$ off the atoms.

For an atom $z^0$, put $A=f^{-1}(\{z^0\})$ and take $v$ from
Lemma~\ref{aux:atommodel} for $\mu|_A$. We claim that $w\le v+O(1)$.
Since $w=-\infty$ on $A\times\{z^0\}\subset\Gamma_f$ and $v$ is bounded
below outside every neighborhood of this set, it suffices to consider
$-v$ large and finite.

Choose $j$ with $3t_j/2\le-v(\xi,z)<3t_j$. By formula~\eqref{eq:pot},
$\varphi\le-G_{\mu|_A}\le v$. The component $C$ of
$\{\varphi<-t_j\}$ containing $\xi$ meets $A$.
Otherwise $\overline C\cap A=\varnothing$ since $\varphi=-t_j$
on $\partial C$. Then $-G_{\mu|_A}$ would be harmonic near
$\overline C$ and at least $-t_j$ on $\partial C$, contrary to
the minimum principle.
By condition~\eqref{eq:osc}, $\|z_C-z^0\|_\infty\le e^{-12t_j}$.
Since $\|z-z^0\|_\infty/2\le e^v$ and $v>-3t_j$, we have
$$
 \max\{e^{\psi_C},e^{-3t_j}\}\le e^v+\tfrac12 e^{-12t_j}\le 2e^v .
$$
By~\eqref{eq:shellH}, the potential in Lemma~\ref{lem:graph} is at most
$v+\log2+o(1)$ as $-v\to\infty$. It differs from $w$ by a constant
near $A\times\{z^0\}$, proving the claim.

\Needspace{7\baselineskip}
By the comparison following identity~\eqref{eq:res}, $g_w\le g_v=v$.
Thus $\max\{a\log|\zeta|,v\}$ dominates $u$ and has measure
$a\delta_0\otimes(\mu|_A)\otimes\delta_{z^0}$, the restriction of
$\MA(u)$ to the fiber over $(0,0,z^0)$. By uniqueness in
Lemma~\ref{lem:part} and by Lemma~\ref{aux:descentparts},
$$
 (P(F^{(m)})u)_{\{(0,0,z^0)\}}
       =P(F^{(m)})\max\{a\log|\zeta|,v\}.
$$
By Lemma~\ref{aux:atommodel},
$\nu(\{z^0\})=a^2\mu(A)/(a+m\mu(A))$. Since $\mu(A)=\sigma(\{z^0\})$,
this proves formula~\eqref{eq:domgraph}.

Hence $m\sup_z\nu(\{z\})\le a^2m\sigma(\D^k)/(a+m\sigma(\D^k))<a^2$.
Conversely, suppose $m\sup_z\nu(\{z\})<a^2$ and put
$$
               \dd\sigma(z)=\frac{a}{a^2-m\nu(\{z\})}\dd\nu(z).
$$
The strict inequality bounds the density, which is constant off
the countable set of atoms. Thus $\sigma$ is finite with compact
support. Apply Lemma~\ref{lem:code} to $\sigma$. Since
$a+m\sigma(\{z\})=a^3/(a^2-m\nu(\{z\}))$, formula~\eqref{eq:domgraph}
recovers $\nu$.
\end{proof}

\Needspace{15\baselineskip}
\section{Measures on analytic sets and holomorphic images}\label{sec:an}
\subsection{The dimension criterion and measures on curves}\label{sec:log}

\begin{proof}[Proof of Theorem~\ref{thm:analytic}]
The components of $E_{\mathrm{Reg}}$ of dimension at most $n-2$ and the
regular strata of $E_{\mathrm{Sing}}$ cover $E\setminus E^{(1)}$
by countably many submanifolds of codimension at least two. Thus $\gamma_2=0$ by Theorem~\ref{thm:two}.

By Theorem~\ref{thm:hypersurface}, $\MA(v)|_{E^{(1)}}$ has a
pluripolar carrier in $E^{(1)}$ for each $v\in\E(\Omega)$.
Since $\alpha$ vanishes on this carrier, $\alpha\perp\MA(v)$.
In particular, $\alpha_1=0$ since $\alpha_1\le\alpha$ is solvable.
By additivity in Proposition~\ref{smu:functor}, we obtain
identities~\eqref{eq:analytic} and hence equivalence~\eqref{eq:reduction}.

Applying identity~\eqref{smu:push} to formula~\eqref{eq:charts}, we obtain
\begin{equation}\label{eq:betaj}
 (\Phi_j)_*(\beta_2|_{\Omega_j})=(\delta_0\otimes\sigma^{(j)})_2,\qquad
 \beta_2(\Omega_j)=r_{\F(\D^n)}(\delta_0\otimes\sigma^{(j)}).
\end{equation}
Since $\beta_2\le\beta$ and the $\Omega_j$ cover $E^{(1)}$,
$\beta_2(\Omega)\le\sum_j\beta_2(\Omega_j)$. Thus $\beta_2=0$
if and only if $\beta_2(\Omega_j)=0$ for all $j$.
For $\sigma^{(j)}\ne0$ this last equality is equivalent to
condition~\eqref{eq:fibertest} by Proposition~\ref{prop:fibertest}.

If $n=2$, each $\sigma^{(j)}$ has a polar carrier by
formula~\eqref{eq:cegchart}, so $-G_{\sigma^{(j)}}\in\Fp(\D)$.
By formula~\eqref{eq:pot} and Proposition~\ref{prop:positive},
$\max\{\log|z_1|,-G_{\sigma^{(j)}}(z_2)\}\in\F(\delta_0\otimes\sigma^{(j)})$.
\end{proof}

If $\dim E\le n-2$, every finite positive measure supported on $E$
is solvable by Theorem~\ref{thm:analytic}\textup{(i)}. If $\dim E=n-1$,
let $\mu$ be the induced volume on a relatively compact coordinate ball
in $E^{(1)}$. It vanishes on pluripolar sets there, so $\alpha=\mu\ne0$
and Theorem~\ref{thm:analytic}\textup{(ii)} rules out solvability.

\begin{proof}[Proof of Corollary~\ref{cor:fiber}]
The fiber has codimension $m$. For $m\ge2$ we apply
Theorem~\ref{thm:analytic}\textup{(i)}. For $m=1$ we apply
Theorem~\ref{thm:analytic}\textup{(ii)--(iii)} and
identities~\eqref{eq:analytic} with $\gamma=0$,
$\alpha=\delta_{z_0}\otimes\sigma_0$ and $\beta=\delta_{z_0}\otimes\sigma_p$.
\end{proof}

\begin{proposition}\label{prop:log}
Let $\mu$ be a finite positive measure on $\Omega$, $n\ge2$.
Then $\mu_2\le\ind_{F_\mu}\mu$. Equivalently, there exists
$u\in\F(\Omega)$ such that
$$
               (\ddc u)^n=\ind_{\{I_\mu=\infty\}}\mu .
$$
In particular, $\mu$ is solvable if a Borel set of zero logarithmic
capacity carries $\mu$.
\end{proposition}

\begin{proof}
By identity~\eqref{eq:locald}, the first two assertions amount to
$\mu_2(\{I_\mu=\infty\})=0$. By Lemma~\ref{aux:logsplit} and inner
regularity it suffices to prove $\mu_2(B)=0$ for each nonempty compact
$B\subset\Omega$ of zero logarithmic capacity.
By identity~\eqref{smu:push} we may dilate $\Omega$ into the ball
$|z|<1/2$ and work on $\D^n$.

By Ninomiya's theorem \cite[p.~56]{Nino} for the kernel of
Lemma~\ref{aux:log}, there is a probability $\sigma$ on $B$ with
$I_\sigma=\infty$ on $B$. Adding $\mu|_B$ and normalizing, we may
assume $\mu|_B\ll\sigma$.
By the proof of Lemma~\ref{aux:logproj} we can choose unitary
coordinates so that
$$
 L(z,\eta)=\log\frac{|z-\eta|}{|z_1-\eta_1|}\quad(z\ne\eta),
 \qquad L(z,z)=0
$$
is $\sigma\otimes\sigma$-integrable. Normalizing the form and
changing norms add only bounded terms off the diagonal.
For $a>0$ let $A$ consist of the $z\in B$ with
$\int_B L(z,\eta)\dd\sigma(\eta)\le a$.
Since $L\ge0$ is lower semicontinuous, $A$ is compact by Fatou's
lemma. By Fubini's theorem and $\mu|_B\ll\sigma$,
$\mu(B\setminus A)\to0$ as $a\to\infty$. It suffices to prove $\mu_2(A)=0$.

Let $\pi'(z)=z_1$ and let $\varphi$ be the potential of
$(\pi')_*\sigma/16$ in Definition~\ref{def:osc}.
We have $-16\varphi(z_1)\ge I_\sigma(z)=\infty$ on $B$ and
$\varphi$ is harmonic off $K=\pi'(B)$. Hence $K=\{\varphi=-\infty\}$.

If $z,\widetilde z\in A$ project into the same component of
$\{\varphi<-t\}$, we claim that
\begin{equation}\label{eq:project}
             |z-\widetilde z|\le 4\exp(1+2a-16t).
\end{equation}
Assume $z\ne\widetilde z$ and put $r_\eta=|z_1-\eta_1|$ and
$s_\eta=|\widetilde z_1-\eta_1|$. For $\sigma$-almost every $\eta$
both values of $L$ are finite, so by the triangle inequality
$$
 0<|z-\widetilde z|\le(r_\eta+s_\eta)e^{L(z,\eta)+L(\widetilde z,\eta)} .
$$
For $x\in[0,1]$ the function
$\xi\mapsto(1-x)|\xi-z_1|-x|\xi-\widetilde z_1|$
is $1$-Lipschitz and vanishes at some $\xi$ in the component
by connectedness. Hence $|(1-x)r_\eta-xs_\eta|\le|\xi-\eta_1|$ and
$$
 16t<-16\varphi(\xi)\le
 \int_B\log\frac{2}{|(1-x)r_\eta-xs_\eta|}\dd\sigma(\eta).
$$
For $r,s\ge0$ with $r+s>0$, centering the interval at zero gives
\begin{equation}\label{eq:average}
 \int_0^1\log\frac{2}{|(1-x)r-xs|}\dd x
 =\frac1{r+s}\int_{-s}^{r}\log\frac2{|y|}\dd y
 \le 1+\log\frac4{r+s}.
\end{equation}
The integrand in the bound for $16t$ is nonnegative as
$r_\eta+s_\eta<2$. By integrating in $x$ and using Tonelli's
theorem and inequality~\eqref{eq:average}, we obtain
$$
 16t\le 1+\int_B\log\frac4{r_\eta+s_\eta}\dd\sigma(\eta)
      \le 1+\log\frac4{|z-\widetilde z|}+2a ,
$$
which proves estimate~\eqref{eq:project}.

If $z_1=\widetilde z_1$, estimate~\eqref{eq:project} holds for every
$t>0$, so $z=\widetilde z$. Thus $\pi'|_A$ is a homeomorphism onto
$\pi'(A)$ and $A$ is the graph of a continuous map $f$ on $\pi'(A)$.
For $t\ge a+1$ the right side of estimate~\eqref{eq:project} is at
most $e^{-12t}$. Since $-\varphi\le(\log4)/16$ outside $\D$,
we can extend $f$ to $K$ by Lemma~\ref{aux:clopen} so that
condition~\eqref{eq:osc} holds for $t_j=2^j(a+1)$. By Lemma~\ref{lem:graph},
there exists $u\in\F(\D^n)$ with
$$
 \ind_A\mu=(\id,f)_*(\pi')_*(\mu|_A)
       \ll(\id,f)_*((\pi')_*\sigma/16)=\mapol(u).
$$
It follows from Lemma~\ref{lem:ac} and identity~\eqref{eq:locald}
that $\mu_2(A)=0$.
\end{proof}

By Proposition~\ref{prop:log} and Lemma~\ref{aux:logproj}, we have
$$
 r_\F(\mu)=\mu_2(\Omega)\le\mu(F_\mu)
    =\max_{\ell\ne0}(\ell_*\mu)_0(\C).
$$
Thus $\mu(F_\mu)=0$ if and only if every $\ell_*\mu$ has a polar
carrier. Testing a nonpluripolar family of forms suffices, since
it meets the complement of the exceptional cone. For $\mu$ carried
by countably many local analytic curves in $\C^2$, we have
$\mu_2=\ind_{F_\mu}\mu$ by Proposition~\ref{smu:curve}. Hence
$r_\F(\mu)=\mu(F_\mu)$ and $(\ell_*\mu)_0=\ell_*\mu_2$ outside that cone.

For $\mu$ carried by the graph of a H\"older map $f:K\to\D^{n-1}$
on a compact polar set $K\Subset\D$, we apply Lemma~\ref{aux:logsplit}
to $(\id,f)$ and the first marginal. Thus $\mu(F_\mu)=0$ and $\mu$ is solvable.

Let $M$ be a second countable complex manifold of dimension $k\ge1$.
For a finite positive measure $\mu$ on $M$, we compare its
\emph{intrinsic defect measure} $\mathsf I_M\mu$ with its defect
measure $\mathsf N_M\mu$ after adjoining one normal coordinate.
In a chart $\chi:D\to\D^k$ we define them by
$$
 \begin{aligned}
 \chi_*((\mathsf I_M\mu)|_D)&=\big(\chi_*(\mu|_D)\big)_2
                                                &&(k\ge2),\\
 \delta_0\otimes\chi_*((\mathsf N_M\mu)|_D)
       &=\big(\delta_0\otimes\chi_*(\mu|_D)\big)_2 &&(k\ge1).
 \end{aligned}
$$
For $k=1$ we set $\mathsf I_M\mu=0$ by the Green potential
formula~\eqref{eq:pot}.
\begin{lemma}\label{aux:chartdef}
Both measures are independent of the charts and are Borel
restrictions of $\mu$. Both operations commute with restriction
to open sets, multiplication by nonnegative integrable densities
and sums of finite total mass.

Suppose $M$ is holomorphically embedded in a bounded
hyperconvex domain $\Omega\subset\C^n$, $n\ge2$. We identify $M$
with its image and extend $\mu$ by zero to $\Omega$. Then
$$
    \mu_2|_M=
    \begin{cases}
     \mathsf I_M\mu & n=k,\\
     \mathsf N_M\mu & n=k+1,\\
     0 & n\ge k+2.
    \end{cases}
$$
\end{lemma}
\begin{proof}
On overlaps we apply identity~\eqref{smu:push} to the transition
map $\Phi$ for $k\ge2$ and to $(\zeta,z)\mapsto(\zeta,\Phi(z))$
for all $k$. Thus the restrictions agree on a countable atlas.
The commutation properties follow from Proposition~\ref{smu:functor}
and the subsequent sum formula. For $n=k$ or $k+1$ we straighten
$M$ locally and apply identity~\eqref{smu:push}. For $n\ge k+2$
we apply Theorem~\ref{thm:two}.
\end{proof}

\Needspace{10\baselineskip}
We compare the two defects using the product formula \cite[(4.2)]{Product}.
\begin{lemma}\label{aux:normal}
Let $\mu=\mu_0+\mu_p$ be the decomposition of a finite positive
measure on $M$ described after Proposition~\ref{prop:intrinsic}.
Then
$$
 \mathsf N_M\mu=\mu_0+\mathsf N_M\mu_p,\qquad
 \mathsf N_M\mu_p\le\mathsf I_M\mu\le\mu_p .
$$
Moreover, $\mathsf I_M\mathsf N_M\mu=\mathsf N_M\mathsf I_M\mu
=\mathsf N_M\mu_p$.
\end{lemma}
\begin{proof}
By Corollary~\ref{cor:fiber}, $\mathsf N_M\mu_0=\mu_0$ for every $k$
and $\mathsf N_M\mu_p=0$ for $k=1$. For $k\ge2$,
$\mathsf I_M\mu=\mathsf I_M\mu_p\le\mu_p$ by Section~\ref{sec:introsplit}.
In a chart put $\sigma=\chi_*(\mu_p|_D)$. Since $\sigma_1$ is
solvable and has a pluripolar carrier, $\delta_0\otimes\sigma_1$
is solvable by Proposition~\ref{prop:positive}. By maximality,
$(\delta_0\otimes\sigma)_2\le\delta_0\otimes\sigma_2$.
Hence $\mathsf N_M\mu_p\le\mathsf I_M\mu$.

By Lemma~\ref{aux:chartdef}, composition amounts to restriction to
the intersection of the two defining sets. Thus the operations
commute and are idempotent. Applying $\mathsf N_M$ to
$\mathsf N_M\mu_p\le\mathsf I_M\mu\le\mu_p$ proves the last assertion.
\end{proof}

\Needspace{10\baselineskip}
We use the charts $\chi_j:H_j\to\D^{n-1}$ of
Proposition~\ref{prop:intrinsic}. Condition \textup{(ii)} below
replaces the intrinsic equality in \cite[Theorem~3.3]{ACH}
by absolute continuity in each chart.
\begin{proposition}\label{prop:beta}
Let $n\ge3$, $M=E^{(1)}$ and $\mu|_M=\alpha+\beta$ as
in decomposition~\eqref{eq:intrinsic}. Then
$$
 \beta_2|_M=\mathsf N_M\beta\le\mathsf I_M\beta,\qquad
 (\chi_j)_*((\mathsf I_M\beta)|_{H_j})=(\sigma^{(j)})_2 .
$$
For every Borel partition $M=\bigcup_j B_j$ with $B_j\subset H_j$
we have
\begin{equation}\label{eq:ubeta}
 \begin{aligned}
 r_{\F(\Omega)}(\beta)
 &=\sum_j(\delta_0\otimes\sigma^{(j)})_2(\Phi_j(B_j))\\
 &\le\sum_j(\sigma^{(j)})_2(\chi_j(B_j))=(\mathsf I_M\beta)(M).
 \end{aligned}
\end{equation}
\Needspace{5\baselineskip}
Each of the following conditions implies $\beta=\MA(u)$ for some
$u\in\F(\Omega)$.
\begin{enumerate}
\item[\textup{(i)}] In each chart $H_j$, the restriction of $\beta$
is carried by a countable union of proper analytic subsets of $H_j$.
\item[\textup{(ii)}] For each $j$ there exists $v_j\in\E(\D^{n-1})$
such that $\sigma^{(j)}\ll(\ddc v_j)^{n-1}$.
\item[\textup{(iii)}] For each $j$, $\sigma^{(j)}$ is carried by a set of
zero logarithmic capacity in $\mathbb C^{n-1}$.
\end{enumerate}
\end{proposition}
\begin{proof}
Since $\beta=\beta_p$ on $M$, the first two relations follow from
Lemmas~\ref{aux:chartdef} and~\ref{aux:normal} and formula~\eqref{eq:cegchart}.
To prove estimate~\eqref{eq:ubeta}, we evaluate the measure
identity in formula~\eqref{eq:betaj} on $\Phi_j(B_j)$ and sum
$\beta_2(B_j)\le(\mathsf I_M\beta)(B_j)$ over the partition of $M$.

In \textup{(i)} we stratify the analytic sets of dimension at most
$n-2$ and apply Theorem~\ref{thm:two}. In \textup{(ii)} and \textup{(iii)},
$(\sigma^{(j)})_2=0$ by Lemma~\ref{lem:ac} and Proposition~\ref{prop:log},
respectively. Hence $r_\F(\beta)=0$ by estimate~\eqref{eq:ubeta}.
\end{proof}

\Needspace{5\baselineskip}
Inequality~\eqref{eq:ubeta} can be strict. For $E=\{0\}\times\D^{n-1}$ in
$\D^n$, $n\ge3$, take $\beta=\delta_0^{(2)}\otimes dV_{2n-4}$.
Its support has codimension one in $E$ and two in $\D^n$.
By Corollary~\ref{cor:fiber},
$$
             r_{\F(\D^n)}(\beta)=0<(\mathsf I_E\beta)(E)=\beta(\D^n).
$$

\Needspace{6\baselineskip}
\begin{example}\label{ex:two}
Let $2\le m<n$ and $k=n-m$. We construct a solvable probability
$\mu$ on $\D^m\times\D^k$ with the same support and marginals as
normalized volume $\sigma$ on $\{z'_1=0\}$.

Set $z'_1=0$ and choose $z'_2,\ldots,z'_m,z''_2,\ldots,z''_k$
independently and uniformly on $\D$. Independently choose a discrete
random variable $\zeta$ with atoms dense in $2\D$. Let $\mu$ be
the law of $(z',z'')$ with
$$
 z''_1=\begin{cases}
       \zeta-z'_2 & \zeta-z'_2\in\D,\\
       z'_2 & \text{otherwise}.
      \end{cases}
$$
For fixed $\zeta$ the map $z'_2\mapsto z''_1$ is a half-turn on
$\D\cap(\zeta-\D)$ and the identity elsewhere. It preserves area,
so $\mu$ has the required marginals and is atomless.
To see that every point of $\{z'_1=0\}$ lies in the support,
choose an atom near $z'_2+z''_1$ and vary the independent
coordinates in small discs.

The measure $\mu$ is carried by countably many affine planes
of codimension two, given by $z'_1=0$ and either $z''_1=z'_2$
or $z'_2+z''_1$ equal to an atom. Thus $\mu_2=0$ by
Theorem~\ref{thm:two}, while $\sigma_2=\sigma$ by
Corollary~\ref{cor:fiber}. For $0\le t\le1$,
Proposition~\ref{smu:functor} gives $\big((1-t)\mu+t\sigma\big)_2=t\sigma$.
These probabilities have the same support and marginals and their
mass defects fill $[0,1]$.
\end{example}

\Needspace{10\baselineskip}
\begin{proof}[Proof of Proposition~\ref{smu:curve}]
Let $M$ be the smooth one-dimensional locus of any of the curves.
By Theorem~\ref{thm:split}, $\mu_2|_M$ is the restriction to $M$ of
$(\ind_M\mu)_2$. For $n\ge3$ it vanishes by Lemma~\ref{aux:chartdef}.
For $n=2$, by Lemmas~\ref{aux:chartdef} and~\ref{aux:normal},
\begin{equation}\label{smu:line}
 \mu_2|_M=\mathsf N_M(\mu|_M)=(\mu|_M)_0
                         =(\ind_{F_\mu}\mu)|_M .
\end{equation}
Here $(\mu|_M)_0$ is taken on $M$. The last equality follows from
Lemma~\ref{aux:logsplit} by restriction to $M$ and passage to
locally bi-Lipschitz coordinates on $M$.

This proves identity~\eqref{smu:oncurve} on each $A\cap M$.
Neither side charges the countably many singular or isolated points,
since point masses are solvable and $I_\mu$ is infinite at atoms.
The last assertion follows from identity~\eqref{eq:locald} on $\Omega\setminus A$.
\end{proof}

\Needspace{5\baselineskip}
\begin{corollary}\label{smu:realize}
Let $\Omega\subset\C^2$ be a bounded hyperconvex domain,
$\varnothing\ne K\Subset\Omega$ compact and $L\subset K$ closed.
Assume $L$ is contained in a countable union of local analytic
curves. There exists a probability measure $\mu$ with $\supp\mu=K$
and $\supp\mu_2=L$ if and only if every nonempty relatively open
subset of $L$ has positive logarithmic capacity.

\Needspace{5\baselineskip}
When this condition holds, the possible values of $r_\F(\mu)$ are
$$
 \begin{cases}
 \{0\}&L=\varnothing,\\
 (0,1)&\varnothing\ne L\subsetneq K,\\
 (0,1]&L=K .
 \end{cases}
$$
For each positive value $t$ above, a measure of mass $t$ with support $L$
occurs as $\mu_2$ if and only if it vanishes on Borel sets of
zero logarithmic capacity. For every admissible choice of $\mu_2$,
including zero when $L=\varnothing$, we can take $\mu$ atomless
if and only if $K$ has no isolated points.
\end{corollary}
\begin{proof}
By Proposition~\ref{prop:log} and Lemma~\ref{aux:logsplit}, $\mu_2$
vanishes on sets of zero logarithmic capacity. Thus every nonempty
relatively open subset of $L$ has positive capacity.
If $\mu_2=0$ then $L=\varnothing$, and if $\mu_2(\Omega)=1$
then $\mu_2=\mu$, so $L=K$. Isolated points of $K$ are atoms of $\mu$.

Conversely, fix an admissible $t$. If $t=0$, take $\nu=0$.
If $t>0$, choose a probability of finite logarithmic energy on
each member of a countable base of nonempty open sets in $L$.
Each probability vanishes on sets of zero logarithmic capacity by
restriction and normalization. Their sum with positive weights
totaling $t$ has this property and support $L$.

For every measure $\nu$ of mass $t$ with this property and support
$L$, we have $\nu_2=\ind_{F_\nu}\nu=\nu$ by Lemma~\ref{aux:logsplit}
and identity~\eqref{smu:oncurve}.
Choose a solvable probability $\sigma$ with support $K$.
A discrete one suffices by Theorem~\ref{thm:two}. If $K$ has no
isolated points, we can take $\sigma$ atomless by Lemma~\ref{aux:cantor}
and Proposition~\ref{prop:log}. Then $\mu=(1-t)\sigma+\nu$ has
support $K$ since $t=1$ requires $L=K$, and $\mu_2=\nu$ by
Proposition~\ref{smu:functor}. It is atomless whenever $\sigma$ is,
since $\nu$ vanishes on singletons.
\end{proof}

\subsection{Conditional defect measures and holomorphic maps}\label{sec:localcond}
For a chart $(U,F)$ as in Section~\ref{sec:introcap},
Theorem~\ref{thm:cond} identifies $\mathsf D_{U,F}\mu$ as the
largest $\sigma\le\ind_U\mu$ satisfying two conditions.
\begin{enumerate}
\item[\textup{(i)}] $F_*\sigma$ is carried by a polar set.
\item[\textup{(ii)}] We have $\sigma(B)=0$ for every Borel set $B\subset U$
such that $B\cap F^{-1}(\zeta)$ is pluripolar in $F^{-1}(\zeta)$
for every $\zeta\in\D$.
\end{enumerate}
By Theorem~\ref{thm:cond} and identity~\eqref{smu:push}, $\mathsf D_{U,F}\mu$
is a Borel restriction of $\ind_U\mu_2$ and
$$
   \mathsf D_{U,F}(f\mu)=f\mathsf D_{U,F}\mu
                             \quad(0\le f\in L^1(\mu)).
$$
If $(V,G)$ is a chart with $V\subset U$ and $G=\chi\circ F$ on $V$
for a biholomorphism $\chi:F(V)\to\D$, then
\begin{equation}\label{eq:sliceres}
              \mathsf D_{V,G}\mu=\ind_V\mathsf D_{U,F}\mu .
\end{equation}
Indeed, for $\zeta\in F(V)$ we have
$G^{-1}(\chi(\zeta))=V\cap F^{-1}(\zeta)$. Since $\chi$ preserves
polarity and pluripolarity is local, conditions \textup{(i)--(ii)}
agree for measures carried by $V$. Applying the density formula
with $f=\ind_V$, we see that each side of identity~\eqref{eq:sliceres}
is the largest such measure below $\ind_V\mu$.
Likewise, $\mathsf D_{U,F}\mu=\ind_U\mathsf D_\ell\mu$ if $F$
is a linear form $\ell$ up to translation and rescaling.

\Needspace{8\baselineskip}
\begin{lemma}\label{aux:union}
For each $\mu$ there are charts $(U_j,F_j)$ and disjoint Borel
sets $B_j\subset U_j$ such that, for every $\sigma\ll\mu$,
$$
 \mathsf D_{\rm loc}\sigma=\sum_j\ind_{B_j}\sigma,\qquad
 \ind_{B_j}\sigma=\ind_{B_j}\mathsf D_{U_j,F_j}\sigma .
$$
In particular, $\mathsf D_{\rm loc}$ is idempotent and commutes
with multiplication by nonnegative integrable densities and with
countable sums of finite total mass.
\end{lemma}
\begin{proof}
For each chart choose a Borel set $A\subset U$ with
$\mathsf D_{U,F}\mu=\ind_A\mu$. By the density formula,
$\mathsf D_{U,F}\sigma=\ind_A\sigma$ for every $\sigma\ll\mu$.
Among countable unions of such sets, choose one of maximal
$\mu$-mass by taking the union of a maximizing sequence.
Write it as $\bigcup_j A_j$, with corresponding charts $(U_j,F_j)$.

Put $B_j=A_j\setminus\bigcup_{k<j}A_k$. For every chart,
$A\setminus\bigcup_j B_j$ is $\mu$-null by maximality, hence
$\sigma$-null. Thus $\sum_j\ind_{B_j}\sigma$ dominates every chart
measure. Conversely, any common upper bound dominates this sum
since the $B_j$ are disjoint and
$\ind_{B_j}\sigma=\ind_{B_j}\mathsf D_{U_j,F_j}\sigma$.
The same sets work for $\mathsf D_{\rm loc}\mu$, $f\mu$ and each
summand of $\mu$, proving the remaining assertions.
\end{proof}

The chart definition applies on any open $V\subset\Omega$, and
$\mathsf D_{\rm loc}(\mu|_V)=(\mathsf D_{\rm loc}\mu)|_V$.
Indeed, every chart in $V$ is a chart in $\Omega$. Conversely, cover
each $U\cap V$ by countably many polydiscs in the coordinates of
$(U,F)$ and apply identity~\eqref{eq:sliceres} after rescaling $F$.
Biholomorphic invariance follows by composition of charts.
In Proposition~\ref{prop:local} we can therefore apply
Lemma~\ref{aux:union} to the images of the pieces, even when they
overlap, to obtain
$$
       \mathsf D_{\rm loc}\big(F_*(\mu|_B)\big)
                   =F_*\big((\mathsf D_{\rm loc}\mu)|_B\big).
$$
A countable cover by charts adapted to $\ell$ gives
$\mathsf D_\ell\mu\le\mathsf D_{\rm loc}\mu$.
By mutual singularity in Corollary~\ref{cor:prod} and the bound
on each chart, $\mathsf D_{\rm lin}\mu\le\mathsf D_{\rm loc}\mu\le\mu_2$.

\Needspace{12\baselineskip}
In part \textup{(ii)} we use Federer's coarea formula
\cite[Theorem~3.1]{Federer}.
\begin{lemma}\label{aux:leaves}
Let $D=D_1\times D_2$, where $D_1\subset\C$ and $D_2\subset\C^{n-1}$
are domains. Let $\mu$ and $\sigma$ be measures on $D$ and $D_1$,
respectively.
\begin{enumerate}
\item[\textup{(i)}] For a proper analytic subset $E$ of $D$, the
set of $\zeta$ with $E_\zeta=D_2$ is discrete. If $\mu$ vanishes
on Borel sets whose sections are all pluripolar, then $\ind_E\mu$
is carried by these full slices. In particular, $\mu(E)=0$
if, in addition, the first marginal is atomless.
\item[\textup{(ii)}] Suppose $\mu\ll\sigma\otimes dV_{2n-2}$.
Let $G:D\to\C^m$ be holomorphic, $1\le m<n$.
If $G(\zeta,\cdot)$ has rank $m$ somewhere in $D_2$ for
$\sigma$-almost every $\zeta$, then $G_*\mu\ll dV_{2m}$.
\end{enumerate}
\end{lemma}
\begin{proof}
If the parameters of the full slices accumulated in $D_1$, the
identity theorem on each $D_1\times\{z''\}$ would give $E=D$.
After removing these countably many slices, all sections of $E$
are pluripolar. This proves \textup{(i)}.

For $\sigma$-almost every $\zeta$, the map $G(\zeta,\cdot)$ has
a proper analytic critical set and hence positive real
$2m$-Jacobian almost everywhere. On each relatively compact ball in $D_2$
the map is Lipschitz. By the coarea formula the integral of this
Jacobian over the inverse image of a Borel null set is zero on
each such ball. A countable cover of $D_2$ and Fubini's theorem
now give \textup{(ii)}.
\end{proof}

\Needspace{7\baselineskip}
\begin{lemma}\label{aux:criterion}
Let $(U,F)$ and $(V,G)$ be charts and let $P$ be a Borel polar
set carrying $F_*(\mathsf D_{U,F}\mu)$. For
$A=\{z\in U\cap V:dF_z\wedge dG_z=0\}$ we have
$$
  \ind_{F^{-1}(P)}\mathsf D_{V,G}\mu
     =\ind_A\mathsf D_{V,G}\mu
     =\ind_A\mathsf D_{U,F}\mu .
$$
\end{lemma}
\begin{proof}
At each point of $A$, $dF$ is a nonzero multiple of $dG$.
Choose product coordinates $(\zeta,z'')$ on a polydisc
$D\subset U\cap V$ about this point with $\zeta=G$ and $z''=0$
at the point. Shrinking $D$, we may assume that
$\zeta\mapsto F(\zeta,0)$ is biholomorphic onto its image.

By Lemma~\ref{aux:leaves}\textup{(i)},
$\ind_{A\cap D}\mathsf D_{V,G}\mu$ is carried by the $G$-slices
in $D$ contained in $A$. This is immediate if $D\subset A$.
On each such slice $F$ is constant, equal to $F(\zeta,0)$.
Hence the $F$-marginal of this restriction has a polar carrier.
Each such slice is open in its $F$-fiber. Intersecting a set with
pluripolar $F$-sections with the union of these slices therefore
gives a set with pluripolar $G$-sections. Thus the
restriction satisfies condition \textup{(ii)} for $F$.
By maximality,
$\ind_{A\cap D}\mathsf D_{V,G}\mu\le\ind_{A\cap D}\mathsf D_{U,F}\mu$.

A countable cover and symmetry give equality on $A$. The common
restriction is carried by $F^{-1}(P)$. Off $A$, the restriction
of $F$ to each $G$-fiber is a submersion.
Thus $V\cap F^{-1}(P)\setminus A$ has pluripolar $G$-sections
and is $\mathsf D_{V,G}\mu$-null by \textup{(ii)}.
\end{proof}

\Needspace{10\baselineskip}
\begin{lemma}\label{aux:field}
Let $\mu$ be a finite positive measure on $\Omega$ and write
$\sigma=\mathsf D_{\rm loc}\mu$. There exists a Borel field
of complex hyperplanes $\mathcal H_\mu$, unique up to
$\sigma$-null sets, such that for every chart $(U,F)$ and
every $P$ as in Lemma~\ref{aux:criterion} we have
$$
  \mathsf D_{U,F}\mu=\ind_{F^{-1}(P)}\sigma
   =\ind_{\{z\in U:\,\mathcal H_\mu(z)=\ker dF_z\}}\sigma .
$$
If $\nu\ll\mu$, then $\mathcal H_\nu=\mathcal H_\mu$ almost
everywhere with respect to $\mathsf D_{\rm loc}\nu$.
\end{lemma}
\begin{proof}
Set $\mathcal H_\mu=\ker dF_j$ on the sets $B_j$ of
Lemma~\ref{aux:union} and choose a fixed hyperplane elsewhere.
This field is Borel. On $B_j$ the measures $\sigma$ and
$\mathsf D_{U_j,F_j}\mu$ agree. Since $dF\wedge dF_j=0$ precisely
when the kernels agree, by Lemma~\ref{aux:criterion} we have
$$
 \ind_{B_j\cap F^{-1}(P)}\sigma
 =\ind_{\{z\in B_j\cap U:\,\mathcal H_\mu(z)=\ker dF_z\}}\sigma
 \le\ind_{B_j}\mathsf D_{U,F}\mu .
$$
Summing over $j$ proves the assertion since
$\mathsf D_{U,F}\mu\le\ind_{F^{-1}(P)}\sigma$.

Taking $(U,F)=(U_j,F_j)$ determines the field $\sigma$-almost
everywhere on $B_j$. The same sets work for $\nu\ll\mu$
by Lemma~\ref{aux:union}.
\end{proof}

With $\sigma=\mathsf D_{\rm loc}\mu$, we have
$\mathsf D_{U,F}\mu=\ind_U\sigma$ if $F_*(\mu|_U)$ has a polar
carrier. In charts adapted to linear
forms, Lemma~\ref{aux:field} and Corollary~\ref{cor:prod} give
$$
  \mathsf D_\ell\mu=\ind_{\{\mathcal H_\mu=\ker\ell\}}\sigma,\qquad
  \mathsf D_{\rm lin}\mu=\ind_{\{\mathcal H_\mu\in A\}}\sigma,
$$
where $A$ is the set of atoms of $(\mathcal H_\mu)_*\sigma$.

\Needspace{14\baselineskip}
\begin{theorem}\label{thm:localcond}
Let $\mu$ be a finite positive measure on $\Omega$ and $E$ a
proper analytic subset of $\Omega$. We write
$\mu|_{E^{(1)}}=\alpha+\beta$ as in~\eqref{eq:intrinsic}
and extend both measures by zero to $\Omega$. Then
$$
          \ind_E\mathsf D_{\rm loc}\mu=\alpha,\qquad
          \ind_E(\mu_2-\mathsf D_{\rm loc}\mu)=\beta_2 .
$$
Moreover, $\mathcal H_\mu(z)=T_zE^{(1)}$ for $\alpha$-almost
every $z$. If $n=2$, then $\ind_E\mathsf D_{\rm loc}\mu=\ind_E\mu_2$.
If $m,k\ge1$, $m+k=n$ and $P\subset\C^m$, $Q\subset\C^k$
are Borel pluripolar sets, then
$$
             (\mathsf D_{\rm loc}\mu)(\Omega\cap(P\times Q))=0 .
$$
\end{theorem}
\begin{proof}
By Theorem~\ref{thm:split} and~\eqref{eq:analytic} for $\ind_E\mu$,
$\ind_E\mathsf D_{\rm loc}\mu\le\ind_E\mu_2=\alpha+\beta_2$,
with $\beta_2=0$ for $n=2$. In each chart $(U,F)$ of~\eqref{eq:charts},
$E\cap U=F^{-1}(0)$. Adding $0$ to the polar carrier in
Lemma~\ref{aux:field} gives
$$
 \ind_{E\cap U}\mathsf D_{\rm loc}\mu
 =\ind_{E\cap U}\mathsf D_{U,F}\mu
 =\mathsf D_{U,F}(\ind_{E\cap U}\mu)=\ind_U\alpha ,
$$
where the last two equalities follow from Theorem~\ref{thm:cond}
and~\eqref{eq:cegchart}. These charts cover $E^{(1)}$, and
Lemma~\ref{aux:field} gives $\mathcal H_\mu(z)=\ker dF_z=T_zE^{(1)}$
$\alpha$-almost everywhere in each chart.

On a chart fiber the two projections have joint rank $m+k-1$,
so at each point at least one is a submersion. Locally the section
of $P\times Q$ lies in the preimage of $P$ or $Q$ under that
submersion, hence is pluripolar. Apply \textup{(ii)}
before~\eqref{eq:sliceres} and Lemma~\ref{aux:union}.
\end{proof}

\Needspace{6\baselineskip}
\begin{example}\label{ex:parabolic}
Let $\mu$ be the image of normalized area on $\{|z|\le1/2\}$
under $z\mapsto(z,z^2)$ in $\D^2$. It vanishes on polar subsets
of the parabola, so Theorem~\ref{thm:localcond} gives
$\mathsf D_{\rm loc}\mu=\mu_2=\mu$ and
$\mathcal H_\mu(z,z^2)=\C(1,2z)$ almost everywhere.
Since the tangent direction determines $z$,
$(\mathcal H_\mu)_*\mu$ is atomless and $\mathsf D_{\rm lin}\mu=0$.
\end{example}

\Needspace{7\baselineskip}
\begin{proposition}\label{prop:nolist}
Given a sequence of charts $(U_j,F_j)$ in $\Omega$, there is a
nonzero complex linear form $\ell$ with the following property.
For every nonempty open $V\Subset\Omega$ there exists a probability
measure $\mu$ with $\supp\mu=\overline V$ which vanishes on all
proper analytic subsets of $\Omega$ and satisfies
$$
     \mathsf D_\ell\mu=\mu_2=\mu,\qquad
                  (F_j)_*(\mu|_{U_j})\ll dV_2\quad(j\ge1).
$$
Thus $\mathsf D_{U_j,F_j}\mu=0$ for every $j$. The displayed
relations also hold for normalized volume on a suitable compact
piece of a fiber of $\ell$.
\end{proposition}
\begin{proof}
Choose $z_j\in U_j$ and $\ell\notin\bigcup_j\C\,dF_j(z_j)$.
Cover each $U_j$ by countably many polydiscs in linear coordinates
$(\ell,z'')$. In each polydisc the slices on which $F_j$ is constant
lie in the proper analytic set $\{d\ell\wedge dF_j=0\}$.
By Lemma~\ref{aux:leaves}\textup{(i)} the exceptional $\ell$-values
form a countable set even after taking the union over all polydiscs
and all $j$.

Let $\sigma$ be a probability carried by a polar set disjoint from
these values. By Corollary~\ref{cor:prod} and Lemma~\ref{aux:leaves}\textup{(ii)}
both relations hold for any normalized restriction of
$\sigma\otimes dV_{2n-2}$ in $\Omega$.

Lemmas~\ref{aux:logsplit} and~\ref{aux:cantor} give such a $\sigma$
with no atoms and support $\overline{\ell(V)}$, since we can
remove the exceptional values from its polar carrier. The normalized
restriction $\mu$ to $V$ has support $\overline V$ and vanishes
on proper analytic subsets of $\Omega$ by Lemma~\ref{aux:leaves}\textup{(i)}
applied locally. For the last assertion take $\sigma=\delta_\zeta$
with $\zeta\in\ell(V)$ nonexceptional and restrict to a closed
polydisc in $V\cap\{\ell=\zeta\}$.
\end{proof}

\Needspace{18\baselineskip}
Let $F:\Omega\to D$ be holomorphic of generic rank $n$ between
bounded hyperconvex domains in $\C^n$. For the reduced critical
set $A=\{\det F'=0\}$ put
$$
 E_F=A_{\mathrm{Sing}}\cup
       \{z\in A_{\mathrm{Reg}}:\operatorname{rank}d(F|_{A_{\mathrm{Reg}}})_z<n-1\}.
$$

\begin{theorem}\label{thm:mapdef}
For every finite positive measure $\mu$ on $\Omega$ we have
$$
 \begin{aligned}
 (F_*\mu)_1&=F_*\mu_1+F_*(\mu_2|_{E_F}),\\
 (F_*\mu)_2&=F_*(\mu_2|_{E_F^c}),\\
 \mathsf D_{\rm loc}(F_*\mu)
             &=F_*\big((\mathsf D_{\rm loc}\mu)|_{E_F^c}\big).
 \end{aligned}
$$
Consequently,
$$
 \|F_*\mu\|_{\F(D)}=\|\mu\|_{\F(\Omega)}+\mu_2(E_F),\qquad
 r_{\F(D)}(F_*\mu)=r_{\F(\Omega)}(\mu)-\mu_2(E_F).
$$
Moreover, $F$ preserves the mass defect of every $\mu$ if and
only if $F|_{A_{\mathrm{Reg}}}$ has rank $n-1$ somewhere on each
connected component of $A_{\mathrm{Reg}}$.
\end{theorem}
\begin{proof}
Apply Lemma~\ref{aux:rank} to $A_{\rm Sing}$, of dimension at most
$n-2$, and in charts to $E_F\cap A_{\rm Reg}$. Then $F(E_F)$ is
covered by countably many submanifolds of dimension at most $n-2$,
so $F_*(\mu|_{E_F})$ is solvable by Theorem~\ref{thm:two}.

Off $A$, $F$ is locally biholomorphic, and $F|_{A\setminus E_F}$
locally extends to an ambient biholomorphism by Lemma~\ref{aux:rank}.
Thus on $E_F^c$ we can apply identity~\eqref{smu:push} and its
analogue after Lemma~\ref{aux:union}, giving both defect formulas.
The first identity follows by subtraction and the mass formulas
by~\eqref{eq:locald}.

Under the rank condition, $E_F$ has codimension at least two in
$\Omega$, so $\mu_2(E_F)=0$ by Theorem~\ref{thm:two}. Otherwise
take normalized volume $\mu$ on a closed coordinate ball in a
component of $A_{\rm Reg}$ contained in $E_F$. Then $\mu_2(E_F)=1$
by Theorem~\ref{thm:hypersurface}.
\end{proof}

\Needspace{11\baselineskip}
\begin{theorem}\label{thm:param}
Let $M$ be a second countable complex manifold of dimension
$n-1$ and let $f:M\to\Omega$ be holomorphic. We set
$U=\{z\in M:\operatorname{rank}df_z=n-1\}$. For a finite positive
measure $\mu$ on $M$ we write $\mu=\mu_0+\mu_p$
with respect to intrinsic pluripolarity. Then
$$
 (f_*\mu)_2=f_*\big((\mathsf N_M\mu)|_U\big),\qquad
        \mathsf D_{\rm loc}(f_*\mu)=f_*(\mu_0|_U).
$$
For $\mu_0$-almost every $z\in U$ we have
$\mathcal H_{f_*\mu}(f(z))=df_z(T_zM)$.
If $f$ has rank $n-1$ somewhere on each connected component of
$M$, both restrictions to $U$ may be omitted. In particular,
if $M$ is a connected Riemann surface and $f:M\to\Omega\subset\C^2$
is nonconstant, then
$$
                (f_*\mu)_2=f_*\mu_0,\qquad
                (f_*\mu)_1=f_*\mu_p .
$$
\end{theorem}
\begin{proof}
By Lemma~\ref{aux:rank} in charts and Theorem~\ref{thm:two},
$f_*(\mu|_{M\setminus U})$ is solvable. Partition $U$ into countably
many Borel sets $B$ in charts with $f(z)=(0,z)$. On the target
hyperplane, Lemma~\ref{aux:chartdef} and Theorem~\ref{thm:localcond}
give the defects of $f_*(\mu|_B)$ as $f_*((\mathsf N_M\mu)|_B)$
and $f_*(\mu_0|_B)$, respectively.
By Proposition~\ref{smu:functor} and Lemma~\ref{aux:union},
we can sum over $B$ even when the images overlap.
Since $f_*(\mu|_B)\le f_*\mu$, the field identity on $B$ follows
from Lemma~\ref{aux:field}.

If $U$ meets every component, $\{0\}\times(M\setminus U)$ has
codimension at least two, so $(\mathsf N_M\mu)(M\setminus U)=0$ by
Theorem~\ref{thm:two} in charts. By Lemma~\ref{aux:normal},
$\mu_0\le\mathsf N_M\mu$, with equality for $n=2$.
\end{proof}

\Needspace{17\baselineskip}
\begin{theorem}\label{thm:tangentrank}
Let $\mu$ be a finite positive measure on $\Omega$ and let
$G:\Omega\to D\subset\C^m$ be holomorphic, where $D$ is bounded
hyperconvex and $2\le m\le n$. We set $\sigma=\mathsf D_{\rm loc}\mu$
and $\nu=G_*\sigma$. The \emph{tangential rank} of $G$ with respect
to $\mu$,
$r_G(z)=\operatorname{rank}(dG_z|_{\mathcal H_\mu(z)})$,
is Borel and determined $\sigma$-almost everywhere. We have
$$
 \begin{aligned}
   \nu_0&=G_*(\sigma|_{\{r_G=m\}}),\\
   \mathsf D_{\rm loc}\nu&=G_*(\sigma|_{\{r_G=m-1\}}),\\
   \nu_2-\mathsf D_{\rm loc}\nu&=\big(G_*(\sigma|_{\{r_G=m-2\}})\big)_2 .
 \end{aligned}
$$
For $\sigma$-almost every $z$ with $r_G(z)=m-1$ we have
$\mathcal H_\nu(G(z))=dG_z(\mathcal H_\mu(z))$.

If the generic rank of $G$ differs from $m-1$, then
$$
   \nu_2=\mathsf D_{\rm loc}\nu,\qquad
   (\nu_1)_p=G_*(\sigma|_{\{r_G\le m-2\}}),
$$
and $(\nu_1)_p$ is carried by a countable union of complex submanifolds
of dimension at most $m-2$. For $m=2$ both identities in the last
display hold for every $G$.
\end{theorem}
\begin{proof}
By Lemmas~\ref{aux:union} and~\ref{aux:field}, $r_G$ is Borel
and agrees $\sigma$-almost everywhere on $B_j$ with the rank of
$G$ on the $F_j$-slices. Each $\sigma|_{B_j}$ satisfies
\textup{(i)--(ii)} before~\eqref{eq:sliceres}. On each slice of
positive mass the rank attains its maximum on that slice almost
everywhere by \textup{(ii)}. Removing these countably many slices
leaves an atomless first marginal, so the rank drop loci of $dG$
and $d_{z''}G$ in the chart are null by Lemma~\ref{aux:leaves}\textup{(i)}.

Up to a null set, partition $B_j$ into countably many Borel pieces
in neighborhoods open in a slice or in $\Omega$. By the constant
rank theorem we may take the slice rank constant and $G$ a submersion
onto a submanifold $M\subset D$. For $\dim M\le m-2$ the image
measure is solvable by Theorem~\ref{thm:two}.

Suppose $\dim M\ge m-1$. If the slices map submersively into $M$,
preimages of pluripolar sets in $M$ have pluripolar sections.
By \textup{(ii)} the image measure vanishes on such sets.
For $M$ open this gives a contribution to $\nu_0$. For $M$ a
hypersurface, Theorem~\ref{thm:param} applied to the inclusion
gives the entire image measure as local conditional defect with
hyperplanes $T_{G(z)}M=dG_z(\mathcal H_\mu(z))$.

Otherwise the neighborhood is open in $\Omega$ and the slice rank
is $\dim M-1$. Thus $\ker dG\subset\ker dF_j$, so in local product
coordinates for $G$ we have $F_j=h\circ G$ for a submersion $h$
on $M$. The polar carrier in \textup{(i)} pulls back under $h$ to
a pluripolar carrier in $M$ for the image measure.

For $M$ open take $h$ as first coordinate after rescaling.
Since $dG(\ker dF_j)=\ker dh$, the slices map submersively into
$h$-fibers. Thus \textup{(i)--(ii)} hold for $h$, and the image
measure equals its local conditional defect with hyperplanes
$\ker dh$ by Lemma~\ref{aux:field}.

If $\dim M=m-1$ and $r_G=m-2$, then $G$ has rank $m-1$ on an open
set, hence generically. The local conditional defect vanishes by
Theorem~\ref{thm:param}, which also gives solvability for $m=2$.

Since $M$ is pluripolar for $\dim M<m$, summing by
Lemmas~\ref{lem:decomposition} and~\ref{aux:union} proves the first
two identities. Each image measure is dominated by $\nu$, so
Lemma~\ref{aux:field} identifies the fields on overlaps.
As $\nu_1=\nu_0+(\nu_1)_p$ by Section~\ref{sec:introsplit},
$$
 G_*(\sigma|_{\{r_G\le m-2\}})
    =(\nu_1)_p+\big(\nu_2-\mathsf D_{\rm loc}\nu\big).
$$
By Theorem~\ref{thm:split} these are its solvable part and defect measure.
Pieces with $r_G<m-2$ have $\dim M\le m-2$ and contribute no defect,
proving the third identity. For generic rank other than $m-1$, this
bound on $\dim M$ holds also at $r_G=m-2$, giving the asserted cover.
In this case or if $m=2$, the left side is solvable, as claimed.
\end{proof}

\Needspace{6\baselineskip}
For a nonzero solvable measure $\mu$ we have $\mathsf D_{\rm loc}\mu\le\mu_2=0$.
Replacing $\sigma$ by $\mu$ in Theorem~\ref{thm:tangentrank}
would give $\mathsf D_{\rm loc}\mu=\mu$ for $G=\id_\Omega$,
since $r_G=n-1$ for every hyperplane field.

For $m=2$ the countable cover can fail at generic rank one.
Take $\ell$ and a probability $\mu$ vanishing on proper analytic
subsets as in Proposition~\ref{prop:nolist}. Rescale $\ell$ so that
$G=(\ell,0):\Omega\to\D^2$. As $\mathsf D_\ell\mu=\mu$,
the formula after Lemma~\ref{aux:field} gives $\sigma=\mu$ and
$r_G=0$ almost everywhere. Thus $(\nu_1)_p=\nu$ is atomless since
each fiber of $\ell$ is $\mu$-null.

Now let $G:U\to\C$ be holomorphic on an open set $U\subset\Omega$.
With $\sigma=\mathsf D_{\rm loc}\mu$ and $r_G$ defined on $U$
as above, we have
$$
 (G_*(\sigma|_U))_0=G_*(\sigma|_{\{r_G=1\}}),\qquad
 (G_*(\sigma|_U))_p=G_*(\sigma|_{\{r_G=0\}}).
$$
Use the countable partition from the proof of
Theorem~\ref{thm:tangentrank} locally in $U$. On pieces of slice rank one, preimages of polar
sets have pluripolar sections, hence zero mass by \textup{(ii)}
before~\eqref{eq:sliceres}. On each remaining piece $G$ is constant
or $F_j=h\circ G$ with $h$ locally biholomorphic. In the latter
case \textup{(i)} gives a polar carrier for the image measure.

\Needspace{7\baselineskip}

\section*{Acknowledgments}
\small
Thai Duong Do thanks the Department of Mathematics at the National
University of Singapore for its hospitality during his stay as a
Visiting Senior Research Fellow. He acknowledges financial support
from the Singapore National Academy of Science (SNAS) and the
National Research Foundation (NRF), Singapore, through the SG
Academies South-East Asia Fellowship (SASEAF) Programme for the project
``Math, Sobolev Space'' (Grant No.~E-146-00-0039-01).

\medskip
\noindent\begin{minipage}{\textwidth}
\small\raggedright
\noindent\makebox[1em][l]{\textsuperscript{1}}%
Institute for Artificial Intelligence, VNU University of Engineering and Technology,\\
\hspace*{1em}Vietnam National University, Hanoi, Vietnam\par
\smallskip
\noindent\makebox[1em][l]{\textsuperscript{2}}%
Department of Mathematics, National University of Singapore,\\
\hspace*{1em}10 Lower Kent Ridge Road, Singapore 119076\par
\smallskip
\noindent\textit{Thai Duong Do}\textsuperscript{1,2}\quad
\href{mailto:dtduong@vnu.edu.vn}{\nolinkurl{dtduong@vnu.edu.vn}},
\href{mailto:dtduong@nus.edu.sg}{\nolinkurl{dtduong@nus.edu.sg}}\par
\smallskip
\noindent\textit{Hoang Hiep Pham}\textsuperscript{1}\quad
\href{mailto:phhiepvn@gmail.com}{\nolinkurl{phhiepvn@gmail.com}}
\end{minipage}
\end{document}